\documentclass[11pt]{article}
\usepackage[T1]{fontenc}
\usepackage{lmodern,amsmath,amssymb,amsthm,mathtools,mathrsfs,xcolor,comment}
\providecolor{arrayrevision}{RGB}{112,48,160}
\usepackage[margin=1in]{geometry}
\usepackage{enumitem}
\usepackage[colorlinks=true,linkcolor=blue,citecolor=blue,urlcolor=blue]{hyperref}
\setlist{itemsep=3pt,topsep=5pt}
\numberwithin{equation}{section}
\newtheorem{theorem}{Theorem}[section]
\newtheorem{proposition}[theorem]{Proposition}
\newtheorem{lemma}[theorem]{Lemma}
\newtheorem{corollary}[theorem]{Corollary}
\theoremstyle{definition}
\newtheorem{definition}[theorem]{Definition}

\theoremstyle{remark}
\newtheorem{remark}[theorem]{Remark}
\newcommand{\U}{\mathcal U}
\newcommand{\F}{\mathcal F}
\newcommand{\I}{\mathcal I}
\newcommand{\Hh}{\mathcal H}
\newcommand{\Kk}{\mathcal K}
\newcommand{\B}{\mathbb B}
\newcommand{\C}{\mathbb C}
\newcommand{\N}{\mathbb N}
\newcommand{\R}{\mathbb R}

\newcommand{\op}{\mathrm{op}}
\newcommand{\vN}{\mathrm L}
\newcommand{\spancl}{\overline{\operatorname{span}}}
\DeclareMathOperator{\Tr}{Tr}

\DeclareMathOperator{\Stab}{Stab}

\DeclareMathOperator{\pr}{pr}
\DeclareMathOperator{\Ad}{Ad}
\DeclareMathOperator{\Prob}{Prob}
\newcommand{\J}{\mathcal J}
\newcommand{\FF}{\mathbb F}
\newcommand{\id}{\operatorname{id}}
\newcommand{\Probfin}{\operatorname{Prob}_{\mathrm{fin}}}
\title{Structural results for von Neumann algebras arising from some classes of acylindrically hyperbolic groups}
\author{Ionu\c{t} Chifan\thanks{The author was partially supported by NSF grants DMS-2154637 and DMS-2452247.}\\[4pt]
\small Department of Mathematics, University of Iowa, Iowa City, IA 52242, USA}
\date{17 November 2026}
\begin{document}
\maketitle
\begin{abstract}

We introduce the notion of a separating filtration of a countable
group and study its connections with relative biexactness and
the localization of commuting subalgebras in von Neumann
algebras. Combining these filtrations with the deformation/rigidity
techniques for arrays developed in \cite{CS}, we establish
relative solidity results for crossed products arising from
actions of mapping class groups, relatively hyperbolic groups
and their finite direct products. We also provide a direct
geometric construction of arrays on relatively hyperbolic groups
that are proper relative to their peripheral subgroups, yielding
an alternative proof of the relative biexactness result
from \cite{CTY} in the exact case.

In particular, let $S_g$ be a closed orientable surface of genus
$g\geq3$ and let $\Gamma\leqslant\operatorname{Mod}(S_g)$
be any subgroup. We show that every diffuse von Neumann
subalgebra of $\vN(\Gamma)$ with nonamenable relative commutant
intertwines, in the sense of Popa, into the von Neumann algebra
of the stabilizer of a simple closed curve.

As applications, we establish a unique prime factorization
theorem for tensor products of group von Neumann algebras
associated with icc subgroups of mapping class groups acting
nonelementarily on the curve graph and finitely generated
non-elementary icc groups hyperbolic relative to a nonempty
finite family of proper exact subgroups. In particular, the
individual group factors are prime.

Finally, for groups in either of these two classes containing
two commuting nonamenable subgroups, we show that every free
ergodic probability measure preserving action gives rise to
a crossed product with a unique group measure space Cartan
subalgebra up to unitary conjugacy. Combining this with the
orbit equivalence rigidity results from \cite{KidaOE,CKactions},
we obtain stable $W^*$-superrigidity for all free ergodic
probability measure preserving actions of
$\operatorname{Mod}(S_g)$ and its finite-index subgroups,
as well as of the Torelli group and the Johnson kernel.

\end{abstract}
\setcounter{tocdepth}{1}
\tableofcontents

\section*{Introduction}
\addcontentsline{toc}{section}{Introduction}
\theoremstyle{plain}
\newtheorem{introtheorem}{Theorem}
\renewcommand{\theintrotheorem}{\Alph{introtheorem}}
\newtheorem{introcorollary}[introtheorem]{Corollary}

\newtheorem{introconjecture}[introtheorem]{Conjecture}
\newtheorem{introconsequence}{Corollary}[introtheorem]
\renewcommand{\theintroconsequence}{\theintrotheorem.\arabic{introconsequence}}

\subsection*{Group von Neumann algebras and crossed products}

Since their introduction by Murray and von Neumann in the
1930s and 1940s, the study of von Neumann algebras arising
from countable groups and their measure preserving actions
has been a central theme in the theory of operator algebras
\cite{MvN36,MvN43}.

Recall that to every countable discrete group $G$ one can
associate its group von Neumann algebra $\vN(G)$, i.e., the
von Neumann algebra generated by the left regular
representation of $G$ on $\ell^2(G)$. Whenever $G$ is icc,
i.e., all its nontrivial conjugacy classes are infinite,
$\vN(G)$ is a $\mathrm{II}_1$ factor.

Similarly, to every free ergodic probability measure
preserving (p.m.p.) action $G\curvearrowright(X,\mu)$ of
a countably infinite group $G$ on a standard probability
space $(X,\mu)$, one can associate, via the group measure
space construction, a $\mathrm{II}_1$ factor
$M=L^\infty(X)\rtimes G$. This is the von Neumann algebra
generated by $L^\infty(X)$ and the canonical group unitaries
$u_g$, $g\in G$, satisfying $u_gfu_g^*=f\circ g^{-1}$ for
all $f\in L^\infty(X)$ and $g\in G$.

One of the main problems in the structural theory of these
von Neumann algebras is to determine to what extent the
algebraic and geometric properties of the underlying groups,
as well as the dynamical properties of their actions, can be
recovered from the associated von Neumann algebras.

\medskip

In this paper we are interested in two instances of this
general problem. The first concerns tensor product
decompositions of group von Neumann algebras. Recall that
a $\mathrm{II}_1$ factor is called \emph{prime} if it cannot
be decomposed as a tensor product of two diffuse von Neumann
algebras. Since for every pair of countable groups $G_1$
and $G_2$ we have
$\vN(G_1\times G_2)=\vN(G_1)\bar\otimes\vN(G_2)$,
a natural problem is to identify classes of indecomposable
groups $G$ for which the corresponding von Neumann algebras
$\vN(G)$ are prime.

The second concerns the uniqueness of Cartan subalgebras
in group measure space von Neumann algebras. Recall that a
maximal abelian von Neumann subalgebra $A\subseteq M$ is
called a \emph{Cartan subalgebra} if its normalizing unitaries
generate $M$ as a von Neumann algebra. A prototypical example
is the inclusion $L^\infty(X)\subseteq L^\infty(X)\rtimes G$
arising from a free ergodic p.m.p.\ action
$G\curvearrowright(X,\mu)$.

By a classical result of Singer \cite{Singer55}, two free
ergodic p.m.p.\ actions $G\curvearrowright(X,\mu)$ and
$K\curvearrowright(Y,\eta)$ are orbit equivalent if and only
if one can find a $\ast$-isomorphism
$\theta:L^\infty(X)\rtimes G\to L^\infty(Y)\rtimes K$
such that $\theta(L^\infty(X))=L^\infty(Y)$. Thus, in the
presence of uniqueness of the group measure space Cartan
subalgebra up to unitary conjugacy, the classification of
these von Neumann algebras reduces to the classification
of the underlying actions up to orbit equivalence.

\medskip

Over the past two decades remarkable progress has been made
on both problems, particularly for von Neumann algebras
arising from groups exhibiting various forms of negative
curvature. A major breakthrough in this direction was obtained
by Ozawa in \cite{OzSolid}, who showed that for every
hyperbolic group $G$ the von Neumann algebra $\vN(G)$ is
\emph{solid}, i.e., for every diffuse von Neumann subalgebra
$P\subseteq\vN(G)$ its relative commutant
$P'\cap\vN(G)$ is amenable. In particular, this implies
that $\vN(G)$ is prime whenever $G$ is an icc non-elementary
hyperbolic group.

Subsequently, Ozawa and Popa established in \cite{OPfactor}
a unique prime factorization theorem for tensor products
of von Neumann algebras associated with such groups.

As for the second problem, the first examples of $\mathrm{II}_1$
factors admitting a unique Cartan subalgebra up to unitary
conjugacy were obtained in \cite{OPCartan} by considering free
ergodic profinite actions of nonabelian free groups and their
finite direct products (see also \cite{OPCartanII}). Subsequently,
Peterson \cite{Peterson} established uniqueness of the group
measure space Cartan subalgebra for free ergodic profinite
actions of nontrivial free products in which at least one of
the factors fails to have the Haagerup property. Shortly
thereafter, Popa and Vaes \cite{PV09} obtained such a uniqueness
result for \emph{arbitrary} free ergodic p.m.p.\ actions of a
large class of amalgamated free products.

Within the framework of Popa's deformation/rigidity theory,
various authors subsequently established uniqueness of (group measure space) Cartan
subalgebras in a
variety of settings (see, for instance,
\cite{CIK,CP,CS,CSU,FV,HPV,Ioana,IoanaAFP,PVFree,Vaes,VaesAFP},
just to enumerate a few).

In view of Singer's theorem, if a free ergodic p.m.p.\ action
is orbit equivalence superrigid and the associated factor admits
a unique group measure space Cartan subalgebra up to unitary
conjugacy, then the action is $W^*$-superrigid, i.e., the
associated factor determines both the group and the action up
to conjugacy. Some of the above uniqueness results, combined
with orbit equivalence rigidity theorems obtained earlier or
in parallel (see \cite{IoanaOE,KidaAFP,PopaOE,PopaSG}), led
to the first examples of virtually $W^*$-superrigid actions
\cite{Peterson} and the first concrete families of
$W^*$-superrigid actions \cite{PV09}. For further examples
of $W^*$-superrigid and stably $W^*$-superrigid actions we refer
to \cite{CIK,CKactions,CP,DrimbeCoinduced,FV,GITD,HPV,IoanaBernoulli}.

Of particular relevance to the present paper is the result of
Popa and Vaes \cite{PVHyperbolic} showing that for every free
ergodic p.m.p.\ action $G\curvearrowright(X,\mu)$ of a
non-elementary hyperbolic group $G$, the associated von Neumann
algebra $L^\infty(X)\rtimes G$ admits a unique Cartan subalgebra
up to unitary conjugacy.

\medskip

In view of these results, it is natural to investigate
to what extent the above rigidity phenomena persist for
larger classes of groups arising in geometric group theory.
Of particular interest in this direction is the class of
\emph{acylindrically hyperbolic groups}, introduced and
systematically studied by Osin in \cite{Osin}. Recall that
a group is acylindrically hyperbolic if it admits a
nonelementary acylindrical action on a hyperbolic space.
This class encompasses a large variety of groups, including
non-elementary relatively hyperbolic groups, mapping class
groups of surfaces of sufficiently high complexity, outer
automorphism groups of nonabelian free groups and many
graph products of groups.

There is, however, a significant difference between
hyperbolic and acylindrically hyperbolic groups from the
perspective of the structural theory of their von Neumann
algebras. Indeed, many acylindrically hyperbolic groups
contain pairs of commuting nonamenable subgroups and hence
their von Neumann algebras are not solid. For instance,
in the case of mapping class groups such subgroups arise
naturally by considering mapping classes supported on
disjoint subsurfaces. Similarly, in the case of relatively
hyperbolic groups, the peripheral subgroups can contain
arbitrary direct products of groups.

Nevertheless, it is expected that several of the rigidity
phenomena discussed above persist in this generality.
In particular, we are interested in the following two
conjectures.

\begin{introconjecture}\label{intro:conj-prime}
Let $G$ be an icc acylindrically hyperbolic group.
Then $\vN(G)$ is a prime $\mathrm{II}_1$ factor.
\end{introconjecture}

The author's interest in this problem goes back to around
2011 during his time at Vanderbilt University. A closely
related question was raised in \cite[Question~1.2]{CSU16}
and subsequently a stronger conjecture was formulated in
\cite[Conjecture~8.2]{CKP}. More precisely, it was conjectured
there that for every group $G$ belonging to the class
$\mathcal{NC}_1$, every nonzero projection $p\in\vN(G)$
and every pair of commuting diffuse von Neumann subalgebras
$P,Q\subseteq p\vN(G)p$, the inclusion
$P\vee Q\subseteq p\vN(G)p$ has infinite Pimsner--Popa
index. Recall that the class $\mathcal{NC}_1$ contains all
acylindrically hyperbolic groups \cite[Section~4]{CKP}.

In a recent paper \cite{ChPrime}, using a different approach
based on quasi-cocycles, the author established this stronger
conjecture for all exact groups in the class
$\mathcal{NC}_1$. In particular, this settles
Conjecture~\ref{intro:conj-prime} for all exact groups.

\begin{introconjecture}\label{intro:conj-cartan}
Let $G$ be an acylindrically hyperbolic group. Then for
every free ergodic p.m.p.\ action
$G\curvearrowright(X,\mu)$, the associated von Neumann
algebra $L^\infty(X)\rtimes G$ admits a unique Cartan
subalgebra up to unitary conjugacy.
\end{introconjecture}

The corresponding problem for relatively hyperbolic groups
was already raised in the discussion following
\cite[Theorem~C]{CIK}.
For the groups considered in Theorem~\ref{intro:e} below,
we establish the conclusion of Conjecture~\ref{intro:conj-cartan}
within the class of group measure space Cartan subalgebras.

\medskip

In this paper we develop a new approach to these problems
based on the study of commuting von Neumann subalgebras.
Our main structural results provide a precise description,
in terms of Popa's intertwining techniques, of the location
of commuting subalgebras inside von Neumann algebras arising
from relatively hyperbolic groups and mapping class groups,
as well as their direct products.

As applications, we obtain primeness and unique prime
factorization results for the corresponding group von Neumann
algebras and establish uniqueness of group measure space
Cartan subalgebras for arbitrary free ergodic p.m.p.\
actions of large classes of such groups. In particular,
combining our results with the orbit equivalence rigidity
theorems from \cite{KidaOE,CKactions}, we obtain several
new $W^*$-superrigidity results for actions of mapping
class groups, Torelli groups and Johnson kernels.

\subsection*{Main results}

Let $S_g$ be a closed connected orientable surface of genus $g\geq3$
and let $G=\operatorname{Mod}(S_g)$. For every vertex $c$ of the
curve graph $\mathcal C(S_g)$, denote by $\Sigma_c=\Stab_G(c)$
its stabilizer in $G$ and by $T_c$ the Dehn twist about $c$.

We observe that $\vN(\langle T_c\rangle)'\cap\vN(G)=\vN(\Sigma_c)$. Indeed, basic Fourier analysis shows any $x\in \vN(\langle T_c\rangle)'\cap\vN(G)$ is supported on elements $h\in G$  whose orbits of conjugation by $T_c$ are finite. Moreover, such an orbit of $h$
is finite precisely when $h$ commutes with a nonzero power of $T_c$.
By \cite[\S3.3]{FM}, this is equivalent to $h\in\Sigma_c$, in
which case $h$ commutes with $T_c$.

Thus $\vN(\langle T_c\rangle)$ is a diffuse abelian subalgebra
of $\vN(G)$ with nonamenable relative commutant, since $\Sigma_c$
contains nonabelian free subgroups supported on the complement of $c$.
It is therefore natural to ask whether, given an arbitrary diffuse
von Neumann subalgebra $P\subseteq\vN(G)$ with nonamenable relative
commutant, one can always find a curve $d\in\mathcal C(S_g)$ such
that a nonzero corner of $P$ embeds into $\vN(\Sigma_d)$ inside
$\vN(G)$.

Our first result answers this question affirmatively. More
generally, we establish the following relative solidity theorem
for crossed products arising from actions of finite direct products
of subgroups of mapping class groups and relatively hyperbolic groups.

\begin{introtheorem}\label{intro:c}
Let $G=G_1\times\cdots\times G_r$, $r\geq1$, and let
$\widehat G_i=\prod_{j\ne i}G_j$. For every $1\leq i\leq r$,
assume that one of the following holds.
\begin{enumerate}[label=\textup{(\roman*)}]
\item $G_i\leqslant\operatorname{Mod}(S_{g_i})$ for some $g_i\geq3$.
In this case let
$\mathcal P_i=\{\Stab_{G_i}(c)\,|\,c\in\mathcal C(S_{g_i})\}$.
\item $G_i$ is finitely generated and hyperbolic relative to a
nonempty finite family $\mathcal P_i$ of exact subgroups.
\end{enumerate}
Let $\alpha:G\curvearrowright(B,\tau_B)$ be a trace-preserving
action on a finite amenable von Neumann algebra with separable
predual. Let $M=B\rtimes_\alpha G$ and assume that
$B\rtimes_{\alpha,r}G$ is locally reflexive.

If $p\in M$ is a nonzero projection and $P\subseteq pMp$ is a
diffuse von Neumann subalgebra such that $P'\cap pMp$ is nonamenable,
then one can find $1\leq i\leq r$ and $H\in\mathcal P_i$ such that
\[
 P\prec_M B\rtimes_\alpha(\widehat G_i\times H).
\]
\end{introtheorem}

\noindent Here and throughout the paper, $\prec_M$ denotes Popa's
intertwining relation \cite{Popa} (see Theorem~\ref{corner}).
Notice that the local reflexivity assumption is automatically
satisfied whenever $B$ is abelian, since all the groups $G_i$
are exact. For $r=1$ we use the convention $\widehat G_1=\{e\}$.

In the case of a single non-elementary relatively hyperbolic group
with proper exact peripheral subgroups, the conclusion of
Theorem~\ref{intro:c} also follows from the recent joint work of K.~Toyosawa and Z.~Yang and the author \cite[Corollary~B]{CTY}.
We refer to Theorem~\ref{thm:mcg-relative-five} for the mapping
class group case and to Corollary~\ref{cor:mixed-products-five}
for the general statement.

\medskip

When $B=\mathbb C$, Theorem~\ref{intro:c} yields the following
unique prime factorization result in the spirit of Ozawa and Popa
\cite{OPfactor}. For every nonempty subset $I\subseteq\{1,\ldots,r\}$,
let $G_I=\prod_{i\in I}G_i$. For a $\mathrm{II}_1$ factor $M$ and
$t>0$, denote by $M^t$ its amplification by $t$.

\begin{introconsequence}\label{intro:factorization}
Let $r\geq2$ and let $G_1,\ldots,G_r$ be icc groups as in
Theorem~\ref{intro:c}. In case \textup{(i)} assume in addition
that $G_i$ acts nonelementarily on $\mathcal C(S_{g_i})$. In
case \textup{(ii)} assume that $G_i$ is non-elementary and that
all the subgroups in $\mathcal P_i$ are proper.

If $M=\vN(G_1\times\cdots\times G_r)=P_1\bar\otimes P_2$,
where $P_1$ and $P_2$ are diffuse factors, then one can find
a partition $\{1,\ldots,r\}=I\sqcup J$ into nonempty sets,
a scalar $t>0$ and a unitary $u\in M$ such that
\[
 uP_1u^*=\vN(G_I)^t
 \qquad\text{and}\qquad
 uP_2u^*=\vN(G_J)^{1/t}.
\]
\end{introconsequence}

\noindent Here the amplifications are taken with respect to the
decomposition $M=\vN(G_I)\bar\otimes\vN(G_J)$.
We refer to Corollary~\ref{cor:mixed-factorization-five} for
the proof.

For a single group we obtain primeness. Recall that in
\cite[Theorem~A and \S5]{CKP}, Y.~Kida, S.~Pant and the author 
established primeness for the von Neumann algebras of mapping
class groups of surfaces of genus at most two. The next corollary
extends this result to closed surfaces of higher genus and to
their icc subgroups acting nonelementarily on the curve graph.

\begin{introcorollary}\label{intro:d}
Let $G$ be an icc group satisfying one of the following conditions.
\begin{enumerate}[label=\textup{(\roman*)}]
\item $G\leqslant\operatorname{Mod}(S_g)$ for some $g\geq3$ and
the action of $G$ on $\mathcal C(S_g)$ is nonelementary.
\item $G$ is finitely generated, non-elementary and hyperbolic
relative to a nonempty finite family of proper exact subgroups.
\end{enumerate}
Then $\vN(G)$ is a prime $\mathrm{II}_1$ factor. In particular,
$\vN(\operatorname{Mod}(S_g))$ is prime for every $g\geq3$.
\end{introcorollary}

\noindent Part \textup{(ii)} recovers the primeness conclusion
of \cite[Corollary~4.6]{CTY}. We refer to
Theorem~\ref{thm:mcg-prime-five} and
Corollary~\ref{cor:rh-prime-five} for the proofs.

\medskip

We now turn to the uniqueness of group measure space Cartan
subalgebras. In \cite[Theorem~C]{CIK} A.~Ioana, 
Y.~Kida and the author showed that whenever $G$ is hyperbolic relative to a
finite family of proper, infinite, finitely generated, residually
finite subgroups, the von Neumann algebra associated with any
free ergodic p.m.p.\ action of $G$ admits a unique Cartan
subalgebra up to unitary conjugacy. More recently, in
\cite[Theorem~5.2]{CTY} the canonical Cartan subalgebras were
shown to be unitarily conjugate when both group measure space
decompositions arise from finitely generated groups hyperbolic
relative to an icc nonamenable direct product of two infinite groups.

For mapping class groups, the results of Boutonnet, Ioana and
Peterson \cite{BIP} and Horbez, Huang and L\'ecureux \cite{HHL}
give uniqueness among weakly compact Cartan subalgebras for
weakly compact actions. In particular, Horbez, Huang and
L\'ecureux obtained in \cite[Theorem~4.3]{HHL} a stable
conjugacy result for actions of mapping class groups when the
action giving rise to the second decomposition is weakly compact.

Our next result imposes no weak compactness assumption on either
action and no restriction on the second group beyond countability.

\begin{introtheorem}\label{intro:e}
Let $G$ be a countable group containing two commuting nonamenable
subgroups. Assume that one of the following holds.
\begin{enumerate}[label=\textup{(\roman*)}]
\item $G\leqslant\operatorname{Mod}(S_g)$ for some $g\geq3$ and
the action of $G$ on $\mathcal C(S_g)$ is nonelementary.
\item $G$ is non-elementary and hyperbolic relative to a finite
family of proper exact subgroups.
\end{enumerate}
Then for every free ergodic p.m.p.\ action
$G\curvearrowright(X,\mu)$ the associated $\mathrm{II}_1$ factor
$M=L^\infty(X)\rtimes G$ admits a unique group measure space
Cartan subalgebra up to unitary conjugacy.

More precisely, for every free ergodic p.m.p.\ action
$K\curvearrowright(Y,\eta)$ of a countable group $K$ and every
$\ast$-isomorphism $\theta:L^\infty(Y)\rtimes K\to M$,
one can find a unitary $u\in\mathscr U(M)$ such that
$uL^\infty(X)u^*=\theta(L^\infty(Y))$.
\end{introtheorem}

\noindent In the relatively hyperbolic case we impose no residual
finiteness assumption on the peripheral subgroups. In particular,
Theorem~\ref{intro:e} applies whenever one of the peripheral
subgroups contains a direct product of two nonamenable groups.

If $G$ is countable, infinitely generated and hyperbolic relative
to a finite family of proper subgroups, Proposition~\ref{rh7:prop:afp}
gives uniqueness among all Cartan subalgebras. In this case we
require neither exactness of the peripheral subgroups nor the
presence of commuting nonamenable subgroups.

The same commuting nonamenable subgroups that prevent $\vN(G)$
from being solid play a key role in the proof of
Theorem~\ref{intro:e}. To illustrate this, consider the mapping
class group case and let $J_1,J_2\leqslant G$ be two such subgroups.
Let $\Delta:M\to M\bar\otimes M$ be the comultiplication associated
with the second decomposition of $M$. Since
$\Delta(\vN(J_1))'\cap(M\bar\otimes M)$ contains $\Delta(\vN(J_2))$,
it is nonamenable. Applying Theorem~\ref{intro:c} to $G\times G$,
one can find $c\in\mathcal C(S_g)$ such that, letting
$P_c=L^\infty(X)\rtimes\Stab_G(c)$, we have
\[
 \Delta(\vN(J_1))\prec_{M\bar\otimes M}P_c\bar\otimes M
 \quad\text{or}\quad
 \Delta(\vN(J_1))\prec_{M\bar\otimes M}M\bar\otimes P_c.
\]
The main difficulty is to use the fact that $\Delta(u_j)$,
$j\in J_1$, normalizes $\Delta(L^\infty(X))$ to obtain a similar
intertwining relation for the latter algebra. In the relatively
hyperbolic case we exploit the almost malnormality of the peripheral
subgroups. Curve stabilizers, however, can have infinite height.
Here we use an estimate for alternating words in which each
connecting element moves the curve sufficiently far
(Lemma~\ref{mcg8:word}). To conclude, we analyze amenable
subrelations using the Bowditch boundary in the relatively
hyperbolic case and Kida's results \cite{Kida,Kidasurvey} in
the mapping class group case. We refer to
Sections~\ref{sec:cartan-transfer}, \ref{sec:rh-cartan-seven}
and~\ref{sec:mcg-cartan-eight} for the proofs.

\medskip

Our last application concerns the recovery of the action itself
from its group measure space von Neumann algebra. In the
discussion following \cite[Corollary~4.4]{CIK},
A.~Ioana, Y.~Kida and the author conjectured that their $W^*$-superrigidity
results for actions of mapping class groups of low genus extend
to higher genus. A similar conjecture for actions of Torelli
groups and Johnson kernels was formulated by
Y.~Kida and the author after \cite[Corollary~7.3]{CKactions}.

Recall that the Torelli group $\mathcal I(S_g)$ is the kernel
of the action of $\operatorname{Mod}(S_g)$ on
$H_1(S_g,\mathbb Z)$ and that the Johnson kernel
$\mathcal K(S_g)$ is generated by the Dehn twists about
separating curves. In Lemma~\ref{mcg8:lem:subsurfaces} we show
that $\mathcal K(S_g)$ acts nonelementarily on $\mathcal C(S_g)$
and contains two commuting nonabelian free subgroups supported
on disjoint subsurfaces of $S_g$. Thus Theorem~\ref{intro:e}
applies to every subgroup $G\leqslant\operatorname{Mod}(S_g)$
satisfying $[\mathcal K(S_g):G\cap\mathcal K(S_g)]<\infty$.

Combining this with Singer's theorem \cite{Singer55} and the
orbit equivalence rigidity results of Kida \cite{KidaOE} and
of Kida and the author \cite{CKactions}, we obtain the following
result, settling the single-group cases of the above conjectures
for closed surfaces.

\begin{introcorollary}\label{intro:f}
Let $g\geq3$. Suppose that $G$ is a finite-index subgroup of
$\operatorname{Mod}(S_g)$ or that $G$ is equal to the Torelli
group $\mathcal I(S_g)$ or the Johnson kernel $\mathcal K(S_g)$.
Then every free ergodic p.m.p.\ action $G\curvearrowright(X,\mu)$
is stably $W^*$-superrigid. If the action is aperiodic, then it is
$W^*$-superrigid.

Moreover, two free ergodic p.m.p.\ actions of
$\operatorname{Mod}(S_g)$ give rise to isomorphic crossed
products if and only if the actions are conjugate.
\end{introcorollary}

\noindent Here stable $W^*$-superrigidity means that any free
ergodic p.m.p.\ action of a countable group giving rise to an
isomorphic crossed product is stably conjugate to the original
action. More precisely, both actions are induced from actions of
finite-index subgroups and these inducing actions become conjugate
after passing to quotients by finite normal subgroups. If the
original action is \emph{aperiodic}, i.e., its restriction to every
finite-index subgroup is ergodic, the crossed product determines
the group and its action up to conjugacy.
The last assertion of Corollary~\ref{intro:f} holds more generally
for two actions of the same finite-index subgroup of
$\operatorname{Mod}(S_g)$ which is normal in the extended mapping
class group $\operatorname{Mod}^{\pm}(S_g)$
(see Corollary~\ref{mcg8:cor:superrigidity}).

\subsection*{Methods of proof}

This paper was mainly inspired by the recent joint work of K.~Toyosawa, Z.~Yang and the author \cite{CTY} on relatively hyperbolic groups. In that work we located commuting subalgebras using a geometric property of alternating products of hyperbolically embedded subgroups. More precisely, if
$T$ and $U$ are two such products with the same number of peripheral
factors, then either $T=U$ or $T\cap U$ is contained in a finite
union of products with fewer peripheral factors.

In this paper we introduce the notion of a \emph{separating
filtration} of a countable group $G$, which generalizes the above
property. We use such a filtration to locate a von Neumann
subalgebra $A\subseteq M=B\rtimes G$ whenever one can find an
asymptotically $A$-central sequence whose individual Fourier
coefficients tend to zero in $\|\cdot\|_2$, but which retains
positive Fourier mass on a set in the filtration. When $A'\cap M$ is nonamenable,
we use the deformation/rigidity techniques for arrays to obtain
the required Fourier concentration. As we will see below, the
filtration and the array may arise from different geometric
properties of $G$.

A separating filtration of $G$ is a collection
$(\F_\alpha)_{\alpha<\kappa}$ of families of subsets of $G$,
indexed by a nonzero countable ordinal $\kappa$, such that
$\F_0=\{\{g\}\,|\,g\in G\}$ and each $\F_\alpha$ is invariant
under left and right translations. For every $0<\alpha<\kappa$,
let $\I_{<\alpha}$ be the ideal generated by
$\bigcup_{\beta<\alpha}\F_\beta$ under taking subsets and finite
unions. Similarly, let $\I_\infty$ be the ideal generated by
$\bigcup_{\alpha<\kappa}\F_\alpha$. The main requirement is that
for every $0<\alpha<\kappa$ and $T,U\in\F_\alpha$ we have either
$T\cap U\in\I_{<\alpha}$ or $T\triangle U\in\I_{<\alpha}$
(see Definition~\ref{def:filtration}).

For every $0<\alpha<\kappa$ and $T\in\F_\alpha\setminus\I_{<\alpha}$,
let $K_{\alpha,T}=\{(s,t)\in G\times G\,|\,
sTt^{-1}\triangle T\in\I_{<\alpha}\}$ and let
$\Lambda_{\alpha,T}=\pr_1(K_{\alpha,T})$.

As above, let $M=B\rtimes G$ be the crossed product associated with a
trace-preserving action $G\curvearrowright(B,\tau_B)$ on a finite
tracial von Neumann algebra with separable predual. For
$S\subseteq G$, denote by $p_S$ the orthogonal projection of
$L^2(M)$ onto $\bigoplus_{g\in S}L^2(B)u_g$. Thus we have the following localization of commutation in such algebras. 

\begin{introtheorem}\label{intro:a}
Suppose that $G$ admits a separating filtration
$(\F_\alpha)_{\alpha<\kappa}$. Let $p\in M$ be a nonzero projection
and let $A\subseteq pMp$ be a von Neumann subalgebra. Assume that
one can find a uniformly bounded sequence $(x_n)_n\subseteq pMp$
such that $\|ax_n-x_na\|_2\to0$ for every $a\in A$ and
$\|E_B(x_nu_g^*)\|_2\to0$ for every $g\in G$.

If $\limsup_n\|p_S\widehat{x_n}\|_2>0$ for some $S\in\I_\infty$,
then one can find $0<\alpha<\kappa$ and
$T\in\F_\alpha\setminus\I_{<\alpha}$ such that
\[
 A\prec_M B\rtimes\Lambda_{\alpha,T}.
\]
\end{introtheorem}

\noindent Notice that Theorem~\ref{intro:a} only requires positive
Fourier mass on a single set $S\in\I_\infty$. In the proof we
consider a weak$^*$ cluster point $\varphi$ of the vector
functionals associated with $\widehat{x_n}$ such that
$\varphi(p_S)>0$. Let $\alpha$ be the least ordinal for which
one can find $T\in\F_\alpha$ with $\varphi(p_T)>0$. In the GNS
representation of $\varphi$, we restrict to the orthogonal
complement of the subspace corresponding to the preceding levels.
By the separation property, the distinct $(G\times G)$-translates
of the resulting projection $e_T$ are mutually orthogonal and
$\Stab_{G\times G}(e_T)=K_{\alpha,T}$. Using this, we obtain
a nonzero projection of finite trace in
$A'\cap p\langle M,e_{B\rtimes\Lambda_{\alpha,T}}\rangle p$
(see Theorem~\ref{thm:central}).

A similar argument applies to conjugation-invariant states.
In particular, using an atomless conjugation-invariant mean, we
obtain an analogous localization result for embeddings of group
von Neumann algebras of inner amenable groups
(see Corollary~\ref{cor:innermeanlocalization}).

We now explain how arrays enter our approach. Recall that
the notion of an array was introduced in the author's joint
work with T.~Sinclair \cite{CS}. Given an orthogonal
representation $\pi:G\to\mathscr O(\Hh_\pi)$, a map
$q:G\to\Hh_\pi$ is called a \emph{two-sided array} if
\[
 \sup_{g\in G}\|q(sgt^{-1})-\pi(s)q(g)\|<\infty
 \qquad\text{for all }s,t\in G.
\]
Moreover, $q$ is called \emph{symmetric} if
$q(g)=\pi(g)q(g^{-1})$ for every $g\in G$.
We say that $q$ is \emph{compatible} with the separating
filtration if $B_R^q=\{g\in G\,|\,\|q(g)\|\leq R\}\in\I_\infty$
for every $R\geq0$.

In \cite{CS}, building upon the Gaussian deformation
associated with $1$-cocycles introduced by T.~Sinclair
in \cite{Si11}, we developed deformation/rigidity techniques
for arrays.

Suppose now that $G$ is exact, $B$ is amenable and
$B\rtimes_r G$ is locally reflexive. Let $q$ be a symmetric
two-sided array of $G$ into a weakly-$\ell^2$ representation
$\pi$, i.e., the complexification of $\pi$ is weakly
contained in the left regular representation of $G$.

Let $A\subseteq pMp$ be a diffuse von Neumann subalgebra
such that $Q=A'\cap pMp$ is nonamenable. Using the Gaussian
deformation associated with $q$ and the spectral gap argument
from \cite{CS} (see also \cite[Theorem~4.2 and
Proposition~4.1(3)]{AACK25}), one can find a nonzero
projection $z\in\mathcal Z(Q)$ such that
\[
 \lim_{R\to\infty}\sup_{a\in(Az)_1}
 \|(1-p_{B_R^q})\widehat a\|_2=0.
\]
Thus, if $q$ is compatible with the filtration and either $A$ is
amenable or the family of subgroups $\Lambda_{\alpha,T}$ is
countable, then $A\prec_M B$ or
$A\prec_M B\rtimes\Lambda_{\alpha,T}$ for some $\alpha$ and $T$
as above (see Corollary~\ref{cor:solidity}). When the family of
subgroups is countable, we use \cite[Proposition~5.2.4]{Isono}
to reduce the problem to the abelian case simultaneously for
all these subgroups.

Similarly, suppose that $B=\mathbb C$ and that $q$ is compatible
with the filtration. Let $\Lambda$ be a nonamenable group
admitting an atomless conjugation-invariant mean. Then for every
normal embedding $\theta:\vN(\Lambda)\to p\vN(G)p$ we have
$\theta(\vN(\Lambda))\prec_{\vN(G)}\vN(\Lambda_{\alpha,T})$
for some $\alpha$ and $T$ as above
(see Corollary~\ref{cor:innerarraylocalization}).

Our next result shows that, under additional assumptions, the
filtration itself gives rise to an array. Here we consider
strong separating filtrations $(\F_k)_{k\geq0}$ in the sense of
Definition~\ref{def:admissible} and let $\J=\I_1$.

\begin{introtheorem}\label{intro:b}
Let $G$ be a countable group admitting a strong separating
filtration $(\F_k)_{k\geq0}$. Then one can find a symmetric
two-sided array $r_{\F}:G\to\ell^2_{\mathbb R}(G)^{\oplus\mathbb N}$
into a countable direct sum of copies of the real left regular
representation of $G$ such that $r_{\F}$ is bounded on every
$S\in\J$ and
\[
 W\cap B_R^{r_{\F}}\in\J
 \qquad\text{for every }W\in\I_\infty\text{ and }R\geq0.
\]
\end{introtheorem}

\noindent Notice that Theorem~\ref{intro:b} only gives control
of the balls of $r_{\F}$ inside each $W\in\I_\infty$. If, in
addition, one can find an array $q_0$ compatible with the
filtration, then taking $W=B_R^{q_0}$ we obtain
\[
 B_R^{q_0\oplus r_{\F}}\subseteq B_R^{q_0}\cap B_R^{r_{\F}}\in\J
 \qquad\text{for every }R\geq0.
\]
We conclude by briefly describing the constructions of the
filtrations and the arrays in our two classes of examples.

For a nonempty countable family of hyperbolically embedded
subgroups of $G$, the
alternating products considered in \cite{CTY} give rise to a strong
separating filtration. At level $k\geq1$ we consider products with
$k$ peripheral factors. Thus $\J$ consists of all subsets of
finite unions of double translates of peripheral subgroups.
When $G$ is finitely generated and hyperbolic relative to a
finite family of subgroups, Oyakawa's array $q_0$ associated
with the coned-off Cayley graph \cite{Oya} is compatible with this
filtration. Thus $q_0\oplus r_{\F}$ is proper relative to the
family of peripheral subgroups. When the peripheral subgroups
are exact, we recover the relative solidity result of \cite{CTY}.

Finally, let $G\leqslant\operatorname{Mod}(S_g)$, $g\geq3$, and fix a vertex
$o\in\mathcal C(S_g)$. For every $R\geq0$, let
$E_R(o)=\{h\in G\,|\,d(o,ho)\leq R\}$. Using the
$\omega$-stability theorem of Disarlo, Koberda and
de la Nuez Gonz\'alez \cite{DKN}, we show that the Stone space
of the Boolean algebra generated by the two-sided translates
of the sets $E_R(o)$ and the singletons in $G$ is countable.
The Cantor--Bendixson ranks of the points of this space give
rise to an ordinal separating filtration for which
$\I_\infty=\{S\subseteq G\,|\,S\subseteq E_R(o)
\text{ for some }R\geq0\}$. Moreover, every infinite subgroup
$\Lambda_{\alpha,T}$ has a finite-index subgroup fixing a curve.

In this case we construct the array independently of the
filtration, using Bowditch's estimates for tight geodesics
\cite{Bow}. The main idea is to consider pairs of sufficiently
distant vertices on the same tight geodesic. By acylindricity,
the stabilizer of each such pair is finite. Thus the corresponding
permutation representation embeds into a direct sum of copies of
the regular representation of $G$. The resulting array
$q_{\mathcal C}$ satisfies $\|q_{\mathcal C}(h)\|\to\infty$ as
$d(o,ho)\to\infty$ and hence is compatible with the filtration.
Consequently, under the above assumptions, one can find a curve
$c\in\mathcal C(S_g)$ such that $A\prec_M B\rtimes\Stab_G(c)$.

\medskip
\noindent\textbf{Statement on the use of AI.}
The main strategy of this paper, including the introduction and the use of separating filtrations, was developed by the author
and was motivated by his earlier joint work with K.~Toyosawa
and Z.~Yang \cite{CTY}. In the course of this project, the
author used ChatGPT to help identify relevant results in the
literature on mapping class groups and develop their applications
to the construction of separating filtrations. ChatGPT also
assisted in developing the construction of arrays from strong
separating filtrations and from tight geodesics in the curve
graph, in working out details of several proofs, and in revising
the exposition. The author takes full responsibility for the
mathematical content of the paper.

\section{Preliminaries on von Neumann algebras}

\subsection{Popa intertwining techniques}

\begin{theorem}[\cite{Popa}]\label{corner} Let $(M,\tau)$ be a tracial von Neumann algebra and $P\subset pM p,Q\subset qM q$  be von Neumann subalgebras. 
Then the following  are equivalent:

\begin{enumerate}

\item There exist projections $p_0\in P, q_0\in Q$, a $*$-homomorphism $\theta:p_0P p_0\rightarrow q_0Q q_0$  and a non-zero partial isometry $v\in q_0M p_0$ such that $\theta(x)v=vx$, for all $x\in p_0P p_0$.

\item There exists a non-zero element $a\in P'\cap p\langle M,e_Q\rangle p$ such that $a\geq 0$ and $\text{Tr}(a)<\infty$.

\item There is no net $(u_n)_{n}\subset\mathscr U(P)$ satisfying $\|E_Q(x^*u_ny)\|_2\rightarrow 0$, for all $x,y\in pM$.
\end{enumerate}

If one of these equivalent conditions holds true,  we write $P\prec_{M}Q$, and say that {\it a corner of $P$ embeds into $Q$ inside $M$.}
Moreover, if $ Pp'\prec_{M}Q$ for any non-zero projection $p'\in P'\cap pM p$, then we write $P\prec^{s}_{M}Q$.
\end{theorem}

\noindent For further use we also recall the following intertwining result from \cite[Corollary F.14]{BO06}.
\begin{lemma}[\cite{BO06}]\label{lem:abelian}
Let $(M,\tau)$ be a tracial von Neumann algebra with separable predual. Let $A\subset pMp$ be diffuse, and let $(Q_j)_{j\ge1}$ be a countable family of unital von Neumann subalgebras of $M$. If $A\nprec_M Q_j$ for every $j$, there is a diffuse abelian $D\subset A$, with unit $p$, such that $D\nprec_M Q_j$ for every $j$.
\end{lemma}

\noindent For further use we also record the following elementary representation extension criterion.
\begin{lemma}\label{lem:normal}
Let $(P,\tau_P)$ be a finite von Neumann algebra, let $C\subset P$ be a unital weakly dense C$^*$-subalgebra, and let $\sigma_0:C\to\B(\Kk)$ be a unital representation. Suppose there is a dense linear subspace $\mathcal D\subset\Kk$ so that for each $\zeta\in\mathcal D$ there is $c_\zeta<\infty$ satisfying
\begin{equation}\label{eq:normalbound}
 \|\sigma_0(c)\zeta\|\le c_\zeta\|c\|_{2,\tau_P}\text{ for all }c\in C.
\end{equation}
Then $\sigma_0$ extends uniquely to a normal unital representation of $\sigma : P \to \mathbb B(\mathcal K) $.
\end{lemma}

\begin{proof}
By Kaplansky density, for $a\in P$ pick a net $(c_i)_i\subset C$
with $\|c_i\|\le \|a\|$ so that  $c_i \rightarrow a$, strongly*. In particular,
$\|c_i-a\|_2\to0$. Let $m=\sup_i\|c_i\|$. For $\eta\in\mathcal K$
and $\zeta\in\mathcal D$, contractivity of $\sigma_0$ and
\eqref{eq:normalbound} yield
\begin{equation}\label{ineq1}
 \|\sigma_0(c_i-c_j)\eta\|
 \le 2m\|\eta-\zeta\|+c_\zeta\|c_i-c_j\|_2.
\end{equation}
First choosing $\zeta$ close to $\eta$, and then taking $i,j$
sufficiently large, \eqref{ineq1} shows that $(\sigma_0(c_i)\eta)_i$ is Cauchy.
Therefore we can define $\sigma(a): \mathcal K \to\mathcal K$
by \begin{equation}\label{def1}\sigma(a)\eta=\lim_i\sigma_0(c_i)\eta.\end{equation} Note that $\sigma(a)$ is linear and $\|\sigma(a)\|\le\|a\|$.
The same estimate \eqref{ineq1}, with $c_j$ replaced by another uniformly bounded approximating net $d_j$ and $m$ enlarged, showss the limit in \eqref{def1} is independent of the choice of the net $(c_i)_i$, because $\|c_i-d_j\|_2\le\|c_i-a\|_2+\|d_j-a\|_2\to 0$.
\vskip 0.03in
\noindent Linearity, preservation of adjoints, and unitality of the map $\sigma\,:\, P \to \mathbb B(\mathcal K)$ now follow by using the corresponding approximants.
\vskip 0.03in
\noindent To see multiplicativity, pick uniformly bounded nets $c_i\to a$
and $d_j\to b$ strongly*. Then $c_i d_j\to ab$ strongly*, and
\begin{align*}
 &\|\sigma_0(c_i)\sigma_0(d_j)\eta-\sigma(a)\sigma(b)\eta\|\le
 m\|\sigma_0(d_j)\eta-\sigma(b)\eta\|
 +\|(\sigma_0(c_i)-\sigma(a))\sigma(b)\eta\|
 \to0.
\end{align*}
Since $\sigma_0(c_id_j)=\sigma_0(c_i)\sigma_0(d_j)$ and $\|\sigma_0(c_id_j)\eta - \sigma(ab)\eta\|\to 0$ we conclude that $\sigma(ab)=\sigma(a)\sigma(b)$. Thus $\sigma$ is a unital
$*$-representation extending $\sigma_0$.

\noindent  Passing to the limit in \eqref{eq:normalbound} gives
$\|\sigma(a)\zeta\|\le c_\zeta\|a\|_2$ for $a\in P$ and
$\zeta\in\mathcal D$. If $0\le a_j\nearrow a$, then
\[
 \|a-a_j\|_2^2\le\|a\|\tau_P(a-a_j)\to0,
\]
and consequently $\sigma(a_j)\zeta\to\sigma(a)\zeta$ for
$\zeta\in\mathcal D$. Uniform boundedness and density give strong
convergence on all of $\mathcal K$. Thus $\sigma$ preserves
bounded increasing suprema and is normal. Finally,  normality and weak
density of $C$ yield uniqueness of the extension.
\end{proof}

\begin{lemma}\label{lem:amenablecentral}
Let $(M,\tau)$ be a finite von Neumann algebra with separable predual, let $B\subset M$ and $A\subset pMp$ be  von Neumann subalgebras with $A$ diffuse, amenable. If $A\nprec_M B$, there are unitarties $(u_n)_n\subset A$ such that $u_n\to 0$ weakly, $\|[u_n,a]\|_2\to0$ for every $a\in A$, and $\|E_B(xu_ny)\|_2\to0$ for every $x,y\in M$.
\end{lemma}
\begin{proof} Since $A$ is amenable, there is an increasing sequence of finite dimensional subalgebras $(D_n)_n \subset A$ with $\overline {\cup_nD_n}^{\|\cdot\|_2}=A$. Writing $D_n$ as matrix blocks we can see $D_n'\cap A$ is a finite direct sum of diffuse corners of $A$; hence, $D_n'\cap A$ is diffuse for all $n$. Moreover, we have $D_n'\cap A\nprec_M B$ for all $n$. Indeed, since $D'_n\cap A$ is a finite direct sum of amplified corners of $A$, $D_n'\cap A \prec_M B$ would give $A\prec_M B$, a contradiction. Fix $(y_j)_j\subset (M)_1$, an $L^2$-dense sequence containing $1$. By Theorem~\ref{corner}, there is $u_n\in\mathscr U(D_n'\cap A)$ such that $\|E_B(y_i u_n y_j)\|_2<1/n$ for $i,j\le n$. Density and $\|u_n\|_\infty \leq 1$ give $\|E_B(xu_ny)\|_2\to0$ for all $x,y\in M$. In particular, $u_n\to0$ weakly. Finally, $\overline{\cup_n D_n}^{\|\cdot\|_2}= A$ implies that $\|[u_n,a]\|_2\to 0$, for every $a\in A$. 
\end{proof}

We record the following standard consequence of Popa's
intertwining criterion. See also \cite[Lemma~3.9]{VaesComm} for the
corresponding result for inclusions of von Neumann algebras.

\begin{lemma}\label{lem:finite-index-intertwining}
Let $\Gamma\curvearrowright(B,\tau_B)$ be a trace-preserving action
of a countable group on a tracial von Neumann algebra and let
$M=B\rtimes\Gamma$. Let $p\in M$ be a nonzero projection and let
$P\subset pMp$ be a von Neumann subalgebra. If $J,K\leq\Gamma$
satisfy $[J:J\cap K]<\infty$ and $P\prec_M B\rtimes J$, then
$P\prec_M B\rtimes K$.
\end{lemma}

\begin{proof}
Suppose that $P\nprec_M B\rtimes K$ and let $(v_i)_i\subset\mathscr U(P)$
be a net of unitaries as in Theorem~\ref{corner}(3).
Let $J_0=J\cap K$ and write $J=\bigsqcup_{j=1}^k t_jJ_0$.
By orthogonality of the corresponding Fourier supports and since
$J_0\leq K$, for all $x,y\in pM$ we have
\begin{equation*}
 \|E_{B\rtimes J}(x^*v_i y)\|_2^2
 =\sum_{j=1}^k\|E_{B\rtimes J_0}((xu_{t_j})^*v_i y)\|_2^2 \leq\sum_{j=1}^k\|E_{B\rtimes K}((xu_{t_j})^*v_i y)\|_2^2
 \to 0,
\end{equation*}
since $xu_{t_j}\in pM$ for every $j$. Thus Theorem~\ref{corner}(3)
gives $P\nprec_M B\rtimes J$, a contradiction.
\end{proof}

For further use we also recall the following intertwining result from \cite{HPV}. We will recycle all notations used teher.

\begin{lemma}[\cite{HPV}]\label{lem:mcg-regular-five}
Let $G\curvearrowright(B,\tau_B)$ be a trace-preserving action of a
countable group on a tracial von Neumann algebra and let $M=B\rtimes G$.
Let $p\in M$ be a nonzero projection and let $A\subset pMp$ be a regular 
von Neumann subalgebra.
Suppose that $A\prec_M B\rtimes J$ for some subgroup $J\leqslant G$.
For every sequence $(g_i)_{i\geq1}$ in $G$, there exist $i\ne j$
such that $A\prec_M B\rtimes(g_iJg_i^{-1}\cap g_jJg_j^{-1})$.

\noindent In particular, suppose $G=G_0\times G_1$ and $J=G_0\times H$
for some $H\leqslant G_1$. If there exist $(b_i)_{i\geq 1}\subset G_1$ such that $|b_iHb_i^{-1}\cap b_jHb_j^{-1}|<\infty$ for all $i\ne j$, then $A\prec_M B\rtimes G_0$.
\end{lemma}

\begin{proof}
Since $A$ is regular, it is quasi-regular in $pMp$. 

For every
$\Sigma\leqslant G$, let $z(\Sigma)\in M\cap(B\rtimes\Sigma)'$ be the
projection defined just before \cite[Proposition~6]{HPV}. Thus
$z(\Sigma)$ is dominated by the central support of $p$ in $M$ and
$pL^2(M)z(\Sigma)$ is the closed linear span of all
$A$--$(B\rtimes\Sigma)$-subbimodules of $pL^2(M)$ which are finitely
generated as right Hilbert modules. In particular,
$z(\Sigma)\ne0$ if and only if $A\prec_M B\rtimes\Sigma$.
By the same proposition and the discussion preceding it, we have $z(g\Sigma g^{-1})=u_gz(\Sigma)u_g^*$ and
$z(\Sigma_1\cap\Sigma_2)=z(\Sigma_1)z(\Sigma_2)$.

Let $J_i=g_iJg_i^{-1}$. If $A\nprec_M B\rtimes(J_i\cap J_j)$
for all $i\ne j$, then the projections $z(J_i)$ are pairwise
orthogonal. Hence, for every $n\geq1$, we have $1\geq\tau\left(\sum_{i=1}^n z(J_i)\right)=n\tau(z(J))$, contradicting $z(J)\ne0$.

For the last assertion take $g_i=(e,b_i)$. Then, for $i\ne j$, we have
$J_i\cap J_j=G_0\times(b_iHb_i^{-1}\cap b_jHb_j^{-1})$ where $
 [J_i\cap J_j:G_0]<\infty$.
The conclusion then follows from Lemma~\ref{lem:finite-index-intertwining}.
\end{proof}

\section{Localization of commutation relation via separating filtration}

Throughout this section all groups are countable unless specified otherwise. Let $\alpha:G\curvearrowright(B,\tau_B)$ be a trace-preserving action on a finite von Neumann algebra with separable predual, and put $M=B\rtimes_\alpha G$, with its canonical trace $\tau$. Identify $L^2(M)$ with $\bigoplus_{g\in G}L^2(B)u_g$. For any subset $S\subset G$, denote by $p_S$ the orthogonal projection onto $\bigoplus_{g\in S}L^2(B)u_g$. Write $L_a\widehat x=\widehat{ax}$ and $R_a\widehat x=\widehat{xa}$. Thus $a\mapsto R_a$ is a representation of $M^{\op}$, and
\[
 U_0(s,t)=L_{u_s}R_{u_t^*},\qquad
 U_0(s,t)p_SU_0(s,t)^*=p_{sSt^{-1}}.
\]
Every $p_S$ commutes with $L_b$ and $R_b$ for $b\in B$. Write $C=C^*(B,\{u_g\,|\,g\in G\})\subset M$ and $C_\Lambda=C^*(B,\{u_\lambda\,|\,\lambda\in\Lambda\})$ for $\Lambda\leqslant G$.

\begin{definition}\label{def:filtration}
\definecolor{revisionpurple}{RGB}{112,48,160}
A \emph{separating filtration} is a collection
$(\F_\alpha)_{\alpha<\kappa}$ of families
$\F_\alpha\subset\mathscr P(G)$, indexed by a nonzero countable ordinal $\kappa$,
satisfying the following properties:
\begin{enumerate}[label=(F\arabic*)]
\item $\F_0=\{\{g\}\,|\,g\in G\}$.
\item Each $\F_\alpha$ is invariant under the action $(s,t)\cdot T=sTt^{-1}$.
\item Let $\I_\alpha$ be the hereditary finite-union ideal generated by
$\bigcup_{\beta\le\alpha}\F_\beta$.
For $0<\alpha<\kappa$, let $\I_{<\alpha}$ be the hereditary finite-union ideal generated by $\bigcup_{\beta<\alpha}\F_\beta$.
For every $0<\alpha<\kappa$ and
$T,U\in\F_\alpha$, we have either
\begin{equation}\label{eq:separation}
 T\cap U\in\I_{<\alpha}\quad\text{or}\quad
 T\triangle U\in\I_{<\alpha}.
\end{equation}
\end{enumerate}
Notice the families need not themselves be nested.
At a successor level $\alpha=\beta+1$ we have $\I_{<\alpha}=\I_\beta$, and at a nonzero limit level $\lambda$ we have $\I_{<\lambda}=\bigcup_{\beta<\lambda}\I_\beta$.
Denote by $\I_\infty=\bigcup_{\alpha<\kappa}\I_\alpha$.
For $0<\alpha<\kappa$ and $T\in\F_\alpha\setminus\I_{<\alpha}$, define
\begin{align}
K_{\alpha,T}&=\{(s,t)\in G\times G\,|\,sTt^{-1}\triangle T\in\I_{<\alpha}\} \text{ and }\label{eq:K}\\
\Lambda_{\alpha,T}&={\rm pr}_1(K_{\alpha,T})\leqslant G.\label{eq:Lambda}
\end{align}
Translation invariance of the lower ideal implies that $K_{\alpha,T}$ is a subgroup. Let $\mathcal L$ be the collection of all groups in \eqref{eq:Lambda}.
\end{definition}
\noindent Now we prove the following localization of central sequences in the presence of a separating filtration.

\begin{theorem}\label{thm:central}
Assume Definition~\ref{def:filtration}. Let $0\neq p\in M$ be a projection and $A\subset pMp$ a von Neumann subalgebra. Suppose $(x_n)_n\subset pMp$ satisfies
\begin{enumerate}[label=(\roman*)]
\item $\sup_n\|x_n\|_\infty<\infty$;
\item $\|E_B(x_nu_g^*)\|_2\to0$ for every $g\in G$;
\item $\|ax_n-x_na\|_2\to0$ for every $a\in A$.
\end{enumerate}
If $S\in\I_d$ for some ordinal $d<\kappa$ and
\begin{equation}\label{eq:mass}
 \limsup_n\|p_S\widehat{x_n}\|_2>0,
\end{equation}
then $d\ge1$ and $A\prec_MB\rtimes\Lambda_{k,T}$ for some rdinal $1\le k\le d$ and $T\in\F_k\setminus\I_{<k}$.
\end{theorem}

\begin{proof}
Let $c=\sup_n\|x_n\|_\infty$. Pass to a subsequence on which the mass in \eqref{eq:mass} is still bounded from below.

\noindent Let $\varphi_n: \mathbb B(L^2(M))\to\mathbb C$ be the positive functionals given by $\varphi_n (x)= \langle x \hat{x}_n,\hat{x}_n \rangle$ for all $x\in \mathbb B(L^2(M))$.   Let $\varphi$ be a weak* cluster point of $(\varphi_n)_n$ and let $(\pi,\Hh,\xi)$ be its GNS representation. 

\noindent Thus
\begin{equation}\label{eq:GNSmass}
 \|\pi(p_S)\xi\|^2=\varphi(p_S)>0.
\end{equation}
 By $(ii)$, for every $g\in G$ we have $\varphi(p_{\{g\}})=\lim_n\|E_B(x_nu_g^*)\|_2^2=0$, and hence $\pi(p_{\{g\}})\xi=0$.

\noindent Denote by $U(s,t)=\pi(U_0(s,t))$. Using the uniform boundedness $(i)$, for every $a\in M$ we have 
\begin{equation}\label{eq:marginals}
 \|\pi(L_a)U(s,t)\xi\|\le c\|a\|_2\,
 \text{ and }\,
 \|\pi(R_a)U(s,t)\xi\|\le c\|a\|_2.
\end{equation}
For instance, the first inequality follows from $\|a u_s x_n u_t^*\|_2\le c\|a\|_2$; the second one is identical. Since $(x_n)_n$ is a central sequence, for every $a\in A$ we have 
\begin{equation}\label{eq:centralxi}
 \pi(L_a)\xi=\pi(R_a)\xi\, \text{ and }\,
 \pi(L_p)\xi=\pi(R_p)\xi=\xi.
\end{equation}
No normality of $\pi$ on the original copies of $M$ in all of $\Hh$ is asserted.

\medskip

\noindent Let $P_k$ be the projection onto the closed span of the ranges of $\pi(p_T)$, for $T\in\F_j$ and $j\le k\textcolor[RGB]{112,48,160}{<\kappa}$. These are increasing projections which commute with all $U(s,t)$ and also with every diagonal projection $\pi(p_V)$, as well as with $\pi(L_b)$ and $\pi(R_b)$ for $b\in B$. Moreover $P_0\xi=0$, because each $\pi(p_{\{g\}})$ annihilates $\xi$. If $V\in\I_k$, then $\pi(p_V)\le P_k$. Relation \eqref{eq:GNSmass} implies that  $P_d\xi\ne0$. Let $k\le d$ be the least ordinal for which $P_k\xi\ne0$. Since $P_0\xi=0$, we have $k\ge1$. Let $P_{<k}=\bigvee_{j<k}P_j$, where the join is taken in $\B(\Hh)$. If $k=j+1$ is a successor ordinal, then $P_{<k}=P_j$ and $P_j\xi=0$ by the choice of $k$. If $k$ is a limit ordinal, the range of $P_{<k}$ is the closed span of the ranges of the $P_j$ with $j<k$. Since $P_j\xi=0$ for every $j<k$, the vector $\xi$ is orthogonal to this closed span, and hence $P_{<k}\xi=0$ in this case as well. Thus, setting $F=P_k-P_{<k}$, we have $F\xi=P_k\xi\ne0$.

\noindent If $V\in\I_{<k}$, then $V$ is contained in a finite union of sets from levels $j<k$, so $\pi(p_V)\le P_{<k}$ and $F\pi(p_V)=0$.

\noindent For $T\in\F_k$, denote by $e_T=F\pi(p_T)$. Condition \eqref{eq:separation} says that two such projections are either equal or orthogonal. Notice that $P_k=P_{<k}\vee\bigvee_{T\in\F_k}\pi(p_T)$, so their join satisfies $\vee_{T\in \mathcal F_k}e_T=F$. If $e_T\ne0$, then $T\notin\I_{\textcolor[RGB]{112,48,160}{<k}}$, and its stabilizer under $U$ is exactly $K_{k,T}$. Indeed, equality of nonzero translated projections rules out the lower-intersection alternative in \eqref{eq:separation}, and the remaining alternative is precisely \eqref{eq:K}.

\noindent Since $\bigvee_{T\in\F_k}e_T=F$ and $F\xi\ne0$,
choose $T\in\F_k$ such that $e_T\xi\ne0$. Denote by $K=K_{k,T}$
and $\Lambda=\operatorname{pr}_1(K)$. As $K$ is the stabilizer
of $e_T$, the projections $e_{\gamma K}:=U(\gamma)e_TU(\gamma)^*$,
indexed by $\gamma K\in(G\times G)/K$, are well defined and
pairwise orthogonal. Let $E=\sum_{\gamma K\in(G\times G)/K}e_{\gamma K}$,
where the sum converges strongly, and denote by $\eta=E\xi$.
Conjugation by $U(h)$ permutes the summands, so
$U(h)EU(h)^*=E$ for every $h\in G\times G$. Moreover, we have
$\|\eta\|^2=\sum_{\gamma K}\|e_{\gamma K}\xi\|^2
\ge\|e_T\xi\|^2>0$.
The projection $E$ also commutes with both copies of $B$, hence with $\pi(L_x)$ and $\pi(R_x)$ for every $x\in C$.

\medskip

\noindent Since $\operatorname{pr}_1(K)=\Lambda$, the map
\begin{equation}\label{eq:orbitmap}
 \vartheta:(G\times G)/K\to G/\Lambda,
 \qquad(s,t)K\mapsto s\Lambda
\end{equation}
is well defined. For $c\in G/\Lambda$, set
$q_c:=\sum_{\gamma K\in\vartheta^{-1}(c)}e_{\gamma K}$,
where the sum converges strongly. Then
$q_cq_d=\delta_{c,d}q_c$ and $\sum_{c\in G/\Lambda}q_c=E$.
Since $U(s,t)e_{\gamma K}U(s,t)^*=e_{(s,t)\gamma K}$, we obtain
\begin{equation}\label{eq:fibercov}
 U(s,t)q_cU(s,t)^*=q_{sc}.
\end{equation}
In particular, $q:=q_\Lambda$ commutes with $U(\lambda,h)$
for every $\lambda\in\Lambda$ and $h\in G$.
Since $q$ also commutes with both copies of $B$, it commutes with the left $C_\Lambda$-action and the right $C$-action.

\noindent Let
$\Kk_0:=\spancl\{q\pi(L_xR_y)\eta\,|\,x,y\in C\}$.
The preceding commutation relations show that $\Kk_0$ reduces
the left $C_\Lambda$ and right $C$ representations. Using
$\eta=E\xi$, $qE=q$, and \eqref{eq:marginals}, for $x,y\in C$,
$a\in C_\Lambda$ and $b\in C$ we obtain
\begin{align}
 \|\pi(L_a)q\pi(L_xR_y)\eta\|
 &=\|q\pi(L_{ax}R_y)\xi\|
 \le c\|x\|_\infty\|y\|_\infty\|a\|_2,
 \label{eq:normalleft}\\
 \|\pi(R_b)q\pi(L_xR_y)\eta\|
 &=\|q\pi(L_xR_{yb})\xi\|
 \le c\|x\|_\infty\|y\|_\infty\|b\|_2.
 \label{eq:normalright}
\end{align}
For $\zeta=\sum_{j=1}^m\alpha_jq\pi(L_{x_j}R_{y_j})\eta$,
the triangle inequality gives the corresponding bounds with constant
$c_\zeta=c\sum_{j=1}^m|\alpha_j|\|x_j\|_\infty\|y_j\|_\infty$.
Lemma~\ref{lem:normal} therefore gives normal unital representations
$\sigma:B\rtimes\Lambda\to\B(\Kk_0)$ and
$r_0:M^{\op}\to\B(\Kk_0)$.
Their ranges commute, since the original left and right $C$-actions commute and both extensions are normal. 

\medskip

\noindent Pick representatives $s_c\in G$ for $c\in G/\Lambda$, with
$s_\Lambda=e$, and put
$\mathcal V:=\bigoplus_{c\in G/\Lambda}U(s_c,e)\Kk_0$.
Since $U(s_c,e)qU(s_c,e)^*=q_c$, the summands are orthogonal,
and $W(\delta_c\otimes\zeta):=U(s_c,e)\zeta$ defines a unitary
from $\ell^2(G/\Lambda)\otimes\Kk_0$ onto $\mathcal V$.
Moreover,
$q_c\eta=U(s_c,e)qU(s_c^{-1},e)\eta\in U(s_c,e)\Kk_0$,
so $\eta=\sum_cq_c\eta\in\mathcal V$.

\noindent For $g\in G$ and $c\in G/\Lambda$, we have
$s_{gc}^{-1}gs_c\in\Lambda$, and hence
\begin{equation}\label{eq:induced}
 W^*U(g,e)W(\delta_c\otimes\zeta)
 =\delta_{gc}\otimes\sigma(u_{s_{gc}^{-1}gs_c})\zeta.
\end{equation}
For $b\in B$, we also have $W^*\pi(L_b)W(\delta_c\otimes\zeta)=\delta_c\otimes\sigma(\alpha_{s_c^{-1}}(b))\zeta$.
Since left group and right $C$-operators commute, the right $C$-
action extends to the normal representation
$b^{\op}\mapsto W(1\otimes r_0(b^{\op}))W^*$ of $M^{\op}$.

\noindent Under the identification
$\ell^2(G/\Lambda)\otimes L^2(B\rtimes\Lambda)\to L^2(M)$ given by
$\delta_c\otimes\widehat z\mapsto\widehat{u_{s_c}z}$ for $z\in B\rtimes\Lambda$, right multiplication
by $B\rtimes\Lambda$ acts on the second tensor factor. Thus
\begin{equation*}\label{eq:basicmatrix}
 \langle M,e_{B\rtimes\Lambda}\rangle
 =(R(B\rtimes\Lambda))'
 \cong\B(\ell^2(G/\Lambda))\,\bar\otimes\,(B\rtimes\Lambda).
\end{equation*}
In this identification, the $(gc,c)$ entry of $u_g$ is
$u_{s_{gc}^{-1}gs_c}$, and all other entries in column $c$ vanish.
For $b\in B$, its matrix is diagonal with $(c,c)$ entry $\alpha_{s_c^{-1}}(b)$.
Consequently, the formula
$\Theta(x):=W(\operatorname{id}\bar\otimes\sigma)(x)W^*$
defines a normal unital representation of
$\langle M,e_{B\rtimes\Lambda}\rangle$ on $\mathcal V$ satisfying
$\Theta(u_g)=U(g,e)|_{\mathcal V}$ and $\Theta(b)=\pi(L_b)|_{\mathcal V}$ for $b\in B$, hence $\Theta(x)=\pi(L_x)|_{\mathcal V}$ for all $x\in C$.
Its image commutes with the normal right $M$-action, since
$\sigma(B\rtimes\Lambda)\subset r_0(M^{\op})'$.

\medskip

\noindent Fix $a\in A$ and choose uniformly bounded $a_j\in C$
with $\|a_j-a\|_2\to0$. Normality gives
$\Theta(a_j)\eta\to\Theta(a)\eta$, while \eqref{eq:marginals}
gives $\|\pi(L_{a_j-a})\xi\|\le c\|a_j-a\|_2\to0$.
Since $E$ commutes with $\pi(L_{a_j})$, we obtain
\begin{equation}\label{eq:passcentral}
 \Theta(a)\eta
 =\lim_j\pi(L_{a_j})E\xi
 =\lim_j E\pi(L_{a_j})\xi
 =E\pi(L_a)\xi.
\end{equation}
The same argument for the normal right action gives
$\eta a=E\pi(R_a)\xi$. Thus \eqref{eq:centralxi} implies
$\Theta(a)\eta=\eta a$. Applying these calculations to $p$
also gives $\Theta(p)\eta=\eta p=\eta$.

\vskip 0.03in
\noindent Define $\Phi(x):=\langle\Theta(x)\eta,\eta\rangle$
for $x\in p\langle M,e_{B\rtimes\Lambda}\rangle p$.
This is a normal positive functional with
$\Phi(p)=\|\eta\|^2>0$. Since the image of $\Theta$ commutes
with the right action, for every $u\in\mathcal U(A)$ we have
$\Phi(uxu^*)=\langle\Theta(x)\eta u^*,\eta u^*\rangle=\Phi(x)$.
Hence $\Phi$ is $A$-central.

\noindent Let $h\ge0$ be its $L^1$-density with respect to the canonical
semifinite trace $\Tr$, so that $\Phi(x)=\Tr(hx)$.
Centrality gives $uhu^*=h$ for every $u\in\mathscr  U(A)$.
Since $h\ne0$, pick $\varepsilon>0$ such that
$f:=1_{[\varepsilon,\infty)}(h)\ne0$. Then
$f\in A'\cap p\langle M,e_{B\rtimes\Lambda}\rangle p$ and
$\Tr(f)\le\varepsilon^{-1}\Tr(h)
=\varepsilon^{-1}\Phi(p)<\infty$.
Theorem~\ref{corner} yields $A\prec_MB\rtimes\Lambda$.\end{proof}

\vskip 0.03in

Next we record a version of the previous result which provides similar control for conjugation invariant states. This will be very effective to locate von Neumann subalgebras generated by inner amenable groups. We include a proof very similar in nature with the proof of Theorem \ref{thm:central} recycling some of the steps used there and focusing mostly on the novel aspects.

\begin{proposition}\label{prop:invariantstate}
Assume Definition~\ref{def:filtration}, let $A\subset pMp$, and let
$\mathscr V\subset\mathscr U(A)$ generate $A$. Suppose a state $\varphi\,:\, \B(L^2(M))\to \mathbb C$ satisfies the following properties:  
\begin{enumerate}[label=(\roman*)]
\item there is $c>0$ such that $\varphi(L_{a^*a})\le c^2\|a\|_2^2$ and
$\varphi(R_a^*R_a)\le c^2\|a\|_2^2$, for every $a\in M$;
\item $\varphi(L_p)=\varphi(R_p)=1$ and $\varphi(p_{\{g\}})=0$ for every $g\in G$;
\item $\varphi\circ\Ad(L_wR_{w^*})=\varphi$ for every
$v\in\mathscr V$, where $w=v+1-p$.
\end{enumerate}
If $\varphi(p_S)>0$ for some $S\in\I_d$ with $d<\kappa$, then
$A\prec_M B\rtimes\Lambda_{k,T}$ for some ordinal $1\le k\le d$ and
$T\in\F_k\setminus\I_{\textcolor[RGB]{112,48,160}{<k}}$.
\end{proposition}

\begin{proof}
Let $(\pi,\Hh,\xi)$ be the GNS representation of $\varphi$.
Condition~(i) gives \eqref{eq:marginals}; indeed, conjugating either marginal
by $U_0(s,t)$ only conjugates its argument by a group unitary.
Repeat the proof of Theorem~\ref{thm:central} through the construction
of $E$, $\eta=E\xi\ne0$, $\mathcal V$, and the commuting normal
representations $\Theta:\langle M,e_{B\rtimes\Lambda}\rangle\to
\B(\mathcal V)$ and $r:M^{\op}\to\B(\mathcal V)$, writing
$r(b)\zeta=\zeta b$. These steps use (i), (ii), and positive mass,
but not centrality. In particular, take the least ordinal $k\le d$ with $P_k\xi\ne0$ as in the proof of Theorem~\ref{thm:central}. Even if $k$ is a limit ordinal, $\xi$ is orthogonal to the range of every $P_j$ with $j<k$, so $P_{<k}\xi=0$ for $P_{<k}=\bigvee_{j<k}P_j$. Thus $(P_k-P_{<k})\xi=P_k\xi\ne0$.
The argument in \eqref{eq:passcentral} also shows that for all $a,b \in M$ we have 
\begin{equation}\label{eq:statejointnormal}
 \Theta(a)r(b)\eta=E\pi(L_aR_b)\xi.
\end{equation}
Indeed, use uniformly bounded $C$-approximants to $a,b$; the error
on $\xi$ is bounded by
$c\|b_j\|_\infty\|a_j-a\|_2+c\|a\|_\infty\|b_j-b\|_2$.
Normality handles the limit on $\eta$. In particular,
$\Theta(p)\eta=r(p)\eta=\eta$.

Fix $v\in\mathscr V$ and put $w=v+1-p$ and $U_v=L_wR_{w^*}$.
By (iii), there is a unitary $W_v$ on $\Hh$ with $W_v\xi=\xi$ and
$W_v\pi(T)W_v^*=\pi(U_vTU_v^*)$. Thus
$C_v:=\pi(U_v)^*W_v\in\pi(\B(L^2(M)))'$, and
\begin{equation}\label{eq:commutantimplementer}
 C_v\eta=E\pi(U_v)^*\xi=\Theta(w^*)r(w)\eta.
\end{equation}
The same identity for the inverse gives $C_v^*\eta\in\mathcal V$.
Since $\mathcal V$ is generated from $\eta$ by the original left and
right $C$-operators and the coset projections, all of which commute
with $C_v$, it reduces $C_v$. By normality its restriction commutes
with $\Theta(M)$, and it also commutes with
$\Theta(e_{B\rtimes\Lambda})=q|_{\mathcal V}$. Hence it commutes
with the entire image of $\Theta$.

Equation~\eqref{eq:commutantimplementer} shows that
$Z_v:=\Theta(w)r(w^*)C_v|_{\mathcal V}$ fixes $\eta$ and satisfies
$Z_v\Theta(x)Z_v^*=\Theta(wxw^*)$.
Consequently $\Phi(x)=\langle\Theta(x)\eta,\eta\rangle$ is a
nonzero normal positive functional on
$p\langle M,e_{B\rtimes\Lambda}\rangle p$ invariant under
$\Ad(v)$ for every $v\in\mathscr V$. It is therefore $A$-central,
by normality and the generating assumption. The final spectral-projection
argument in Theorem~\ref{thm:central} proves the conclusion.
\end{proof}

\begin{corollary}\label{cor:innermeanlocalization}Assume that $G$ is equipped with a separating filtration as in
Definition~\ref{def:filtration}, and take $B=\C$, so that $M=\vN(G)$.
 Let $\theta:\vN(\Lambda)\to pMp$ be a normal
embedding with $p=\theta(1)$, let $m$ be an atomless conjugation-invariant mean on
$\Lambda$, and put $v_\lambda=\theta(u_\lambda)$. If
\begin{equation}\label{eq:innermeanmass}
 \nu(S):=m_\lambda\bigl(\|p_S\widehat{v_\lambda}\|_2^2\bigr)>0
 \quad\text{for some }S\in\I_\infty,
\end{equation}
then $\theta(\vN(\Lambda))\prec_M\vN(\Sigma)$ for some
$\Sigma\in\mathcal L$.

\noindent Here, for $f\in\ell^\infty(\Lambda)$, we write $m_\lambda(f(\lambda))$
for the value of $m$ on $f$.
\end{corollary}

\begin{proof} 
This follows by applying  Proposition~\ref{prop:invariantstate} to
$\varphi(T)=\tau(p)^{-1}m_\lambda
\langle T\widehat{v_\lambda},\widehat{v_\lambda}\rangle$.
Indeed its left and right marginals are $a\mapsto\tau(pa)/\tau(p)$,
so (i) holds with $c=\tau(p)^{-1/2}$. Conjugation by
$v_\kappa+1-p$ sends $v_\lambda$ to
$v_{\kappa\lambda\kappa^{-1}}$, giving (iii).
For (ii), by normality of $\theta$, the unitaries
$v_\lambda=\theta(u_\lambda)$ converge ultraweakly to $0$ as $\lambda$
escapes finite subsets of $\Lambda$. Hence, for every $g\in G$, the
function $\lambda\mapsto|\tau(u_g^*v_\lambda)|^2$ belongs to
$c_0(\Lambda)$ and is therefore annihilated by the atomless mean $m$.  Finally,
$\varphi(p_S)=\nu(S)/\tau(p)>0$.
\end{proof}

\begin{remark}\label{rem:twistedinnermean}
Corollary~\ref{cor:innermeanlocalization} also holds for a normal
embedding of a twisted group algebra $\vN_\omega(\Lambda)$.
Conjugation permutes its canonical unitaries up to scalar phases,
which disappear in the vector states. This conditional localization
uses neither exactness nor nonamenability, and does not require
$\Lambda$ to be a subgroup of $G$ or the embedding to preserve the
canonical trace.

More generally, let$A=\theta(\vN_\omega(\Lambda))$ and suppose additional normalizing unitaries send the
canonical $v_\lambda$ to scalar multiples of $v_{\alpha(\lambda)}$,
where each $\alpha$ preserves $m$. The same state is invariant under
these conjugations, so Proposition~\ref{prop:invariantstate}
localizes the algebra generated by $A$ and those normalizers whenever
\eqref{eq:innermeanmass} holds.
\end{remark}

\begin{theorem}\label{thm:concentration}
Assume Definition~\ref{def:filtration}, and let $A\subset pMp$ be diffuse. Suppose there exist $S\in\I_\infty$ and $\delta>0$ such that
\begin{equation}\label{eq:unitarymass}
 \inf_{u\in\mathscr U(A)}\|p_S\widehat u\|_2\ge\delta.
\end{equation}
If either $A$ is amenable or $\mathcal L$ is countable, then  $A\prec_MB\rtimes\Lambda$ for some $\Lambda\in\mathcal L\textcolor[RGB]{112,48,160}{^{+}:=\mathcal L\cup\{\{e\}\}}$.

\noindent In particular this holds for every diffuse $A$ when the families $\F_k$ are countable. A sufficient form of \eqref{eq:unitarymass} is
\begin{equation}\label{eq:tail}
 \sup_{a\in(A)_1}\|(1-p_S)\widehat a\|_2<\tau(p)^{1/2}.
\end{equation}
\end{theorem}

\begin{proof}
Choose $\textcolor[RGB]{112,48,160}{d<\kappa}$ such that $S\in\I_d$. If $A\prec_M B$, \textcolor[RGB]{112,48,160}{the conclusion holds with $\Lambda=\{e\}$}, so we assume that $A\nprec_M B$. Suppose first that $A$
is amenable. By Lemma~\ref{lem:amenablecentral}, there exist
$u_n\in\U(A)$ such that $\|E_B(u_nu_g^*)\|_2\to0$ for every $g\in G$
and $\|au_n-u_na\|_2\to0$ for every $a\in A$.
Moreover, $\|u_n\|_\infty=1$ and, by \eqref{eq:unitarymass},
$\|p_S\widehat{u_n}\|_2\ge\delta$ for all $n$.
Theorem~\ref{thm:central} therefore gives
$A\prec_MB\rtimes\Lambda$ for some $\Lambda\in\mathcal L$.

\noindent Now suppose that $\mathcal L$ is countable and, towards a
contradiction, that $A\nprec_M B\rtimes\Lambda$ for every
$\Lambda\in\mathcal L\textcolor[RGB]{112,48,160}{^{+}}$. Lemma~\ref{lem:abelian}, applied with $B$ included among the targets, provides a
diffuse abelian subalgebra $D\subset A$, with unit $p$, such
that $D\nprec_M B$ and $D\nprec_MB\rtimes\Lambda$ for every $\Lambda\in\mathcal L$.
Since $\mathscr U(D)\subset\mathscr U(A)$, condition \eqref{eq:unitarymass}
also holds for $D$. Applying the amenable case to $D$ gives
a contradiction. The assertion for countable families $\F_k$
follows because their associated collection $\mathcal L$
is countable.

\noindent Finally, assume \eqref{eq:tail} and let
$\varepsilon:=\sup_{a\in(A)_1}\|(1-p_S)\widehat a\|_2
<\tau(p)^{1/2}$. For every $u\in\mathscr U(A)$, orthogonality gives
$\|p_S\widehat u\|_2^2
=\tau(p)-\|(1-p_S)\widehat u\|_2^2
\ge\tau(p)-\varepsilon^2>0$; thus \eqref{eq:unitarymass} holds with
$\delta=(\tau(p)-\varepsilon^2)^{1/2}$.
\end{proof}

\begin{corollary}\label{cor:ultrapowerescape}Assume Definition~\ref{def:filtration} and
$B=\C$. Let $P\subset pMp$ satisfy $P\nprec_M\vN(\Sigma)$ for every
$\Sigma\in\mathcal L$. If $x=(x_n)\in P'\cap(pMp)^\omega$
and $y=E_{pMp}(x)$, then for every $S\in\I_\infty$ we have 
\begin{equation}\label{eq:lim0}
 \lim_{n\to\omega}\|p_S(\widehat{x_n-y})\|_2=0.
\end{equation}
Consequently, if for every such $x$ and every $\varepsilon>0$
there is $S\in\I_\infty$ with
$\lim_{n\to\omega}\|(1-p_S)(\widehat{x_n-y})\|_2<\varepsilon$,
then $P'\cap(pMp)^\omega=P'\cap pMp$.
\end{corollary}

\begin{proof}
The bounded sequence $(x_n-y)_n$ converges weakly to zero along $\omega$ and \textcolor[RGB]{112,48,160}{is} $P$-central along
$\omega$. If \eqref{eq:lim0} does not hold, a diagonal subsequence
would satisfy the hypotheses of Theorem~\ref{thm:central} and
retain positive mass on $S$, a contradiction. Separability of $M$
allows one to impose weak nullity and centrality on countable dense
test sets. The final assertion follows by combining the vanishing
mass on $S$ with the assumed tail estimate.
\end{proof}

\medskip
\noindent We also record the corresponding statement for finite products.
Let $G=G_1\times\cdots\times G_r$, let $\rho_i:G\to G_i$ be the
coordinate maps, and let $\widehat G_i=\prod_{j\ne i}G_j$.
Suppose each $G_i$ has a separating filtration, with associated ideal
$\I_\infty^{(i)}$ and target collection $\mathcal L_i$.
Write $\mathcal L_i^+=\mathcal L_i\cup\{\{e\}\}$ and
$N_i=B\rtimes\widehat G_i$, so that $M=N_i\rtimes G_i$.

\begin{proposition}\label{prop:productconcentration}
Let $A\subset pMp$ be a von Neumann subalgebra. Fix
$S_i\in\I_\infty^{(i)}$ for each $1\le i\le r$ and denote by
$S=\bigcup_{i=1}^r\rho_i^{-1}(S_i)$.
\begin{enumerate}[label=(\roman*),font={\normalfont\color[RGB]{112,48,160}}]
\item Suppose $(x_n)_n\subset pMp$ is uniformly bounded in the operatorial norm,
asymptotically $A$-central, and satisfies
$\|E_{N_i}(x_nu_g^*)\|_2\to0$ for every $i$ and every $g\in G_i$.
If $\limsup_n\|p_S\widehat{x_n}\|_2>0$, then
$A\prec_M B\rtimes(\widehat G_i\times\Lambda)$ for some
$1\le i\le r$ and $\Lambda\in\mathcal L_i$.
\item Suppose $A$ is diffuse and we have that 
\begin{equation}\label{eq:productunitarymass}
 \inf_{u\in\mathscr U(A)}\|p_S\widehat u\|_2>0.
\end{equation}
\noindent If either $A$ is amenable or every $\mathcal L_i$ is countable,
then $A\prec_M B\rtimes(\widehat G_i\times\Lambda)$ for some
$1\le i\le r$ and $\Lambda\in\mathcal L_i^+$.
\end{enumerate}
\end{proposition}

\begin{proof}
First we show (i). Since $\|p_S\widehat{x_n}\|_2^2
 \le\sum_{i=1}^r\|p_{\rho_i^{-1}(S_i)}\widehat{x_n}\|_2^2$, after passing to a subsequence of $(x_n)_n$, one can find $1\leq j\leq r$ so that $\limsup_n\|p_{\rho_j^{-1}(S_j)}\widehat{x_n}\|_2>0$.
In the decomposition $M=N_i\rtimes G_i$, the projection
$p_{\rho_j^{-1}(S_j)}$ is precisely the Fourier projection onto $S_j$. Thus
Theorem~\ref{thm:central} yields
$A\prec_M N_j\rtimes\Lambda=B\rtimes(\widehat G_j\times\Lambda)$
for some $\Lambda\in\mathcal L_j$.
\vskip 0.04in
\noindent To prove (ii), first suppose that $A$ is amenable. If $A\prec_M N_i$
for some $i$, the conclusion holds with $\Lambda=\{e\}$. Otherwise, $A\nprec_M N_i$ for every $i$.
Let $\delta:M\to M^{\oplus r}$ be the diagonal embedding and let
$N=N_1\oplus\cdots\oplus N_r$. Then
$\delta(A)\nprec_{M^{\oplus r}}N$, since any nonzero intertwiner
would have a nonzero coordinate witnessing $A\prec_M N_i$ for some $i$.
Applying Lemma~\ref{lem:amenablecentral} to $\delta(A)$ and $N$ gives
unitaries $\delta(u_n)\in\mathscr U(\delta(A))$ with $(u_n)_n$
asymptotically $A$-central. Since $E_N$ acts coordinatewise, applying
the conclusion of the lemma with $\delta(x)$ and $\delta(y)$ gives
$\|E_{N_i}(xu_ny)\|_2\to 0$,
 for all $x,y\in M$ and $1\le i\le r$. Together with \eqref{eq:productunitarymass}, part~(i) gives the
conclusion.

\vskip 0.04in

\noindent Finally, suppose every $\mathcal L_i$ is countable
and $A$ intertwines into none of the asserted targets.
Lemma~\ref{lem:abelian} gives a diffuse abelian $D\subset A$
avoiding all of them. Condition \eqref{eq:productunitarymass}
holds on $\mathscr U(D)$, so the amenable case gives a contradiction.
\end{proof}

\noindent Parts (i) and (ii) give the product versions of Theorems~\ref{thm:central} and~\ref{thm:concentration}, respectively. Neither statement requires
amenability of $B$ or $N_i$.

\medskip
\noindent For conjugation-invariant means, positive mass on a coordinate strip alone need not give the conclusion of Proposition~\ref{prop:productconcentration}. Indeed, take $B=\C$, $G_1=G_2=\FF_2$, and on each factor take the filtration consisting only of level zero, so $\mathcal L_i^+=\{\{e\}\}$. Let $a\in G_1$ and $b\in G_2$ have infinite order and put $\Lambda=G_1\times\langle b\rangle$. An atomless mean supported on the central subgroup $\{e\}\times\langle b\rangle$ is conjugation invariant and gives the strip $\rho_1^{-1}(\{e\})$ mass one. Yet $\vN(\Lambda)$ intertwines into neither coordinate algebra. Indeed, for $w_n=u_{(a^n,b^n)}$ and either coordinate algebra $N_i$, we have $\|E_{N_i}(xw_ny)\|_2\to0$ for all $x,y\in\vN(G)$, first for group unitaries and then by $L^2$-approximation.

\vskip 0.04in

\noindent The first paragraph of the proof also gives the product
version of Theorem~\ref{thm:central}. Neither statement requires
amenability of $B$ or $N_i$.

\section{Construction of arrays from separating filtrations}\label{sec:array-construction}

The localization results above use only Definition~\ref{def:filtration}.
For the array construction in this section we impose additional
hypotheses on the layers above the base ideal, which are stated explicitly
in Definition~\ref{def:admissible}. These additional hypotheses are not
assumed in Theorems~\ref{thm:central} and~\ref{thm:concentration}.

In this section, groups are countable and Hilbert spaces are real. We first
construct the filtration array, independently of any initial geometric
array. The auxiliary probability fields and all estimates in this
construction are proved directly. We then verify the hypotheses for
hyperbolically embedded families using \cite{CTY}, and finally combine
the resulting array with the one from \cite{Oya} in the relatively
hyperbolic case. The constructions depend on choices of orbit
representatives, finite covers, and exhaustions.

\subsection{Notation and some elementary array estimates}\label{sec:notation}

Let $\Gamma=G\times G$, acting on $G$ by $(s,t)g=sgt^{-1}$.
Let $\lambda: G \rightarrow \mathscr O(\ell^2_\R(G)$ for the left regular orthogonal representation of $G$, and $\lambda^\infty=\bigoplus_{n\ge1}\lambda$.
For an orthogonal representation $\pi$, a two-sided array is a map
$q:G\to\Hh_\pi$ satisfying the following \emph{bounded equivariance} condition: for every $s,t\in G$, 
\begin{equation}\label{eq:array-defect}
 D_q(s,t):=\sup_{g\in G}\|q(sgt^{-1})-\pi(s)q(g)\|<\infty.
\end{equation}
It is symmetric if $q(g)=\pi(g)q(g^{-1})$. We call $\pi$ \emph{weakly-$\ell^2$} 
if its complexification is weakly contained in the left regular
representation. For $R\ge0$ denote by $B_R^q=\{g\,|\, \|q(g)\|\le R\}$.
Given a hereditary finite-union ideal $\J$ of subsets of $G$, the array $q$
\emph{is proper relative to $\J$} if $B_R^q\in\J$ for every $R\ge0$.
\vskip 0.05in 

Fix $\ell: G \rightarrow\mathbb N \cup \{0\}$ a proper, symmetric integer-valued length function; that is
$\ell(e)=0$, $\ell(g)>0$ for all $g\ne e$,
$\ell(gh)\le\ell(g)+\ell(h)$ for all $g,h\in G$, and the set $\{g\,|\,\ell(g)\le R\}$ is finite for every $R\geq 0$.
Such a length exists for every countable group, by assigning increasing
integer weights to a countable symmetric generating set and taking the
associated weighted word length. For finitely generated groups we may
use an ordinary word length.

For a nonempty set $S\subset G$ and $m\geq 0$ define the following quantities 
\begin{equation}\label{eq:distance}
 \delta(g,S):=\min\{\ell(a)+\ell(b)\,|\,g=axb^{-1},\ x\in S\},
 \qquad
 \mathcal N_m(S)=\bigcup_{\ell(a)+\ell(b)\le m}aSb^{-1}.
\end{equation}
The minimum exists, and
$\mathcal N_m(S)=\{g:\delta(g,S)\le m\}$. Using the definition we see that
\begin{equation}\label{eq:distance-lipschitz}
 |\delta(sgt^{-1},S)-\delta(g,S)|\le\ell(s)+\ell(t).
\end{equation}

If $\J$ is invariant under two-sided translations and $S\in\J$, then
$\mathcal N_m(S)\in\J$, since the union in \eqref{eq:distance} is finite.

We denote by $\Probfin(G)$ the collection of all for finitely supported probability measures on $G$.
The action of $(s,t)$ on such measures is through the first coordinate,
namely $\mu\mapsto s\mu$. Using basic inequalities such as
$(\sqrt u-\sqrt v)^2\le|u-v|$ for all $u,v\geq 0$ we can see that
\begin{equation}\label{eq:square-root}
 \|\sqrt\mu-\sqrt\nu\|_2^2\le\|\mu-\nu\|_1,
 \qquad \|\sqrt\mu\|_2=1,
 \qquad \sqrt{s\mu}=\lambda(s)\sqrt\mu.
\end{equation}

\begin{lemma}\label{lem:sym}
Suppose $r:G\to\ell^2_\R(G)^{\oplus\N}$ is a two-sided array and
all coordinates of $r(g)$ are nonnegative. Then
\begin{equation}\label{eq:positive-sym}
 r^{\mathrm s}(g)=r(g)+\lambda^\infty(g)r(g^{-1})
\end{equation}
is a symmetric two-sided array into $\lambda^\infty$. Moreover,
$\|r^{\mathrm s}(g)\|\ge\|r(g)\|$ and
$D_{r^{\mathrm s}}(s,t)\le D_r(s,t)+D_r(t,s)$.
\end{lemma}
\begin{proof}
Denote by $r^\vee(g)=\lambda^\infty(g)r(g^{-1})$. The identity
\[
 r^\vee(sgt^{-1})-\lambda^\infty(s)r^\vee(g)
 =\lambda^\infty(sg)
   \bigl(\lambda^\infty(t^{-1})r(tg^{-1}s^{-1})-r(g^{-1})\bigr)
\]
gives $D_{r^\vee}(s,t)\le D_r(t,s)$. Also
$\lambda^\infty(g)r^{\mathrm s}(g^{-1})=r^{\mathrm s}(g)$.
The two summands in \eqref{eq:positive-sym} have nonnegative coordinates,
so their inner product is nonnegative; this proves the norm estimate.
\end{proof}

\subsection{Arrays from strong separating filtrations}\label{sec:general-extension}
\label{sec:fields}

In this section, we show that a strengthening of the notion of a separating filtration introduced in Definition~\ref{def:filtration} naturally gives rise to nontrivial arrays on groups with values in weakly-$\ell^2$ representations. This construction applies to many classes of groups, including acylindrically hyperbolic groups. Combining it with Oyakawa's arrays yields concrete examples of arrays that are proper relative to natural peripheral structures, providing an alternative approach to the biexactness results obtained in \cite{CTY}.

\begin{definition}\label{def:admissible}
A \emph{strong separating filtration} is a countable collection  $(\F_k)_{k\ge0}$ of countable families $\mathcal F_k\subset \mathcal P(G)$ satisfying the following: 

\begin{enumerate}
    \item [(SF1)]$\F_0=\{\{g\}\,|\,g\in G\}$.
    \item [(SF2)] Each $\mathcal F_k$ is invariant under the action $(s,t) \cdot T=sTt^{-1}$. 
    \item [(SF3)] Let $\I_k$ be the hereditary finite-union ideal generated by $\F_0\cup\cdots\cup\F_k$. Denote by $\J=\I_1$ and
$\I_\infty=\bigcup_{k\ge0}\I_k$ and assume $\J$ is invariant under inversion. For every $T,U\in\F_1$, we have either $T\cap U\in\I_0$ or $T\triangle U\in\I_0$.
For every $k\ge2$ and every distinct subsets $T,U\in\F_k\setminus\I_{k-1}$ we have
$T\cap U\in\I_{k-1}$.
\item [(SF4)] For every $k\ge2$ and every $T\in\F_k\setminus\I_{k-1}$, writing
$K_T=\{(s,t)\,|\,sTt^{-1}=T\}$, one can find a $K_T$-invariant set
$E_T\subset T$ with $E_T\in\I_{k-1}$ such that
$\Stab_{K_T}(g)=\{\gamma\in K_T\,|\,\gamma g=g\}$ is finite for each
$g\in T\setminus E_T$.
\end{enumerate}
The exceptional sets may be chosen on orbit representatives and then
transported, so we assume $E_{\gamma T}=\gamma E_T$.
\end{definition}

The families need not be nested, but the ideals $\I_k$ are increasing
and invariant under two-sided translations. A member of $\F_k$
that already lies in $\I_{k-1}$ is called lower and will be absorbed into
the lower-rank exceptional sets.

\begin{theorem}\label{thm:filtration-array}
Assume Definition~\ref{def:admissible}.  There exists a symmetric
two-sided array $r_{\F}:G\to\ell_\R^2(G)^{\oplus\mathbb N}$ for
$\lambda^\infty$ satisfying the following properties:
\begin{enumerate}
\item For every $S\in\J$, the restriction $r_{\F}|_S$ is bounded.
\item For every $W\in\I_\infty$ and $R\ge0$, we have
\begin{equation}\label{eq:filtration-local-proper}
 W\cap B^{r_{\mathcal F}}_R \in\J.
\end{equation}
\end{enumerate}
Consequently, for every $W\in\I_\infty$, we have that
\begin{equation}\label{eq:bornology-detection}
 W\in\J
 \quad\Longleftrightarrow\quad
 \sup_{g\in W}\|r_{\F}(g)\|<\infty.
\end{equation}
In particular, if $\I_\infty\ne\J$, then $r_{\F}$ is unbounded.
Moreover the representation is weakly-$\ell^2$.
\end{theorem}

The conclusion is relative to the specified base ideal $\J$. In an
abstract filtration, $\J$ need not be the ideal generated by translates
of the projected stabilizers. For alternating products of hyperbolically
embedded subgroups, it is precisely the peripheral-small ideal; this
identification will be verified in Subsection~\ref{sec:hyperembedded}.
\medskip 

We start with a few preliminary results that will be used in an essential way in the proof of Theorem \ref{thm:filtration-array}.

\begin{lemma}\label{lem:layer-fields}
Under Definition~\ref{def:admissible}, for every $k\geq 2$ and $T\in \mathcal F_k \setminus \mathcal I_{k-1}$ one can find a  map
$m_T:T\setminus E_T\to\Probfin(G)$, such that for all $\gamma=(s,t)\in\Gamma$ and $g\in T\setminus E_T$ we have 
\begin{equation}\label{eq:field-covariance}
 m_{\gamma T}(\gamma g)=s\,m_T(g)
 .
\end{equation}
\end{lemma}
\begin{proof}

Fix $k\ge2$. Since $\mathcal F_k\setminus\mathcal I_{k-1}$ is
$\Gamma$-invariant, we construct the maps separately on each of
its $\Gamma$-orbits. Pick an orbit representative $T_0$ and let $K=K_{T_0}$.
For each $K$-orbit in $T_0\setminus E_{T_0}$, pick a representative
$v$ and denote its finite stabilizer by $K_v=\Stab_K(v)$.
For $c\in K$, define
\begin{equation}\label{eq:finite-stabilizer-field}
m_{T_0}(cv)
   =\frac{1}{|K_v|}\sum_{h\in K_v}\delta_{{\rm pr}_1(ch)}
   \in\Probfin(G).
\end{equation}
To see this is well-defined assume $cv=c'v$. This implies that $cK_v=c'K_v$, so the two
sums agree. Moreover, since $\pr_1$ is a homomorphism, the definition implies that for all $d\in K$, $g\in T_0\setminus E_{T_0}$ we have
\begin{equation}\label{eq:equiv1}
m_{T_0}(dg)={\rm pr}_1(d)m_{T_0}(g)
.\end{equation}

Now pick $T$ in the $\Gamma$-orbit of $T_0$. Choose
$\gamma_T=(s_T,t_T)\in\Gamma$ such that $\gamma_TT_0=T$, and define 
\begin{equation}\label{eq: defm1}m_T(g)=s_Tm_{T_0}(\gamma_T^{-1}g)\text{ for }g\in T\setminus E_T.\end{equation}
Notice the argument of $m_{T_0}$ belongs to its domain because
$E_T=\gamma_TE_{T_0}$. Next we argue the formula in \eqref{eq: defm1} is independent of the choice of $\gamma_T$.
Indeed, any other such choice has the form $\gamma_Tc$ with $c\in K$,
and using \eqref{eq:equiv1} gives
\[
s_T\pr_1(c)\,
m_{T_0}(c^{-1}\gamma_T^{-1}g)
   =s_Tm_{T_0}(\gamma_T^{-1}g).
\]
Finally, for $\gamma=(s,t)\in\Gamma$, we may use
$\gamma\gamma_T$ in defining $m_{\gamma T}$. Its first coordinate
is $ss_T$, and hence
$m_{\gamma T}(\gamma g)=ss_Tm_{T_0}(\gamma_T^{-1}g)=s\,m_T(g)$.
This proves \eqref{eq:field-covariance}. Each measure is a translate
of the image of normalized counting measure on a finite stabilizer,
and therefore has finite support. \end{proof}

\begin{remark}\label{rem:no-uniform-support}
There is no assertion that the supports of these measures, as the point
varies, lie in a common finite set. Such a requirement is unnecessary for
the array estimates. Formula~\eqref{eq:finite-stabilizer-field} uses only
finiteness of the point stabilizers, not amenability or exactness of $K$.
\end{remark}

\begin{lemma}\label{lem:local-fields}
Under Definition~\ref{def:admissible}, for every $W\in\I_\infty$,
finite set $F\subset\Gamma$, and $\varepsilon>0$, there are
$\mu:G\to\Probfin(G)$ and $S\in\J$ such that for every $(s,t)\in F$ and  $g\in W\setminus S$ we have 
\begin{equation}\label{eq:local-field}
 \|\mu(sgt^{-1})-s\mu(g)\|_1\le\varepsilon.
\end{equation}
\end{lemma}

\begin{proof}
Enlarging $F$ if necessary, we may assume that
$e_\Gamma\in F=F^{-1}$. We prove the assertion for $W\in\I_k$
by induction on $k$. For $k\le1$, take $S=W$ and
$\mu(g)=\delta_e$ for every $g\in G$.

Suppose $k\ge2$ and that the assertion holds for every member of
$\I_{k-1}$. If $W\in\I_{k-1}$, there is nothing to prove.
Otherwise, we have
$W\subset U\cup T_1\cup\cdots\cup T_r$, where
$U\in\I_{k-1}$ and
$T_1,\ldots,T_r\in\F_k\setminus\I_{k-1}$.
Let $\mathcal C=\{\gamma T_j\,|\,\gamma\in F,\ 1\le j\le r\}$ and define the following sets
\begin{equation}\label{eq:collision-set}
 B=
 \bigcup_{\substack{T,T'\in\mathcal C\\T\ne T'}}(T\cap T')
 \,\cup\,\bigcup_{T\in\mathcal C}E_T,
 \qquad
 L=U\cup\{e\}\cup\bigcup_{\gamma\in F}\gamma^{-1}B.
\end{equation}
Every $T\in\mathcal C$ belongs to
$\F_k\setminus\I_{k-1}$. Thus Definition~\ref{def:admissible}
gives $T\cap T'\in\I_{k-1}$ whenever $T,T'\in\mathcal C$ are
distinct, and $E_T\in\I_{k-1}$ for every $T\in\mathcal C$.
Since $\mathcal C$ is finite, $B\in\I_{k-1}$.
Translation invariance then gives $L\in\I_{k-1}$.

Using Lemma~\ref{lem:layer-fields}, define $\mu_0:G\to\Probfin(G)$
by setting $\mu_0(g)=m_T(g)$ whenever $g\in T\setminus B$ for
some $T\in\mathcal C$, and $\mu_0(g)=\delta_e$ otherwise.
This is well defined because the sets $T\setminus B$,
$T\in\mathcal C$, are pairwise disjoint and
$T\setminus B\subset T\setminus E_T$.

Let $g\in W\setminus L$ and $\gamma=(s,t)\in F$.
Since $g\notin U$, it belongs to some $T_j$.
Also $g,\gamma g\notin B$, and $\gamma T_j\in\mathcal C$.
Therefore \eqref{eq:field-covariance} gives
\begin{equation}\label{eq:high-exact}
 \mu_0(\gamma g)=m_{\gamma T_j}(\gamma g)
               =s\,m_{T_j}(g)=s\,\mu_0(g).
\end{equation}

For $g\in G$, let
$d_F(g,L)=\min\{j\ge0\,|\,g\in F^jL\}$, with the convention
$d_F(g,L)=\infty$ if no such $j$ exists. Here $F^0L=L$, and
$F^jL$ is the union of the translates of $L$ by products of
$j$ elements of $F$.
Pick an integer $N\ge\max\{1,4/\varepsilon\}$ and let
$V=F^NL$. Thus we have $V\in \I_{k-1}$, as it is a finite union
of translates of $L$.
Now define \[
f(g)=
\begin{cases}
  \min\{1,\frac{d_F(g,L)}{N}\}, & \text{if }\, d_F(g,L)<\infty, \\
  1,  & \text{if }\, d_F(g,L)=\infty.
\end{cases}
\]
and observe the following relations hold:
\begin{equation}\label{eq:finite-move-cutoff}\begin{split}
 &|f(\gamma g)-f(g)|\le \frac{1}{N}\text{ for all }  \gamma\in F,\\&
 f(g)>0\Longrightarrow g\notin L,\\
 &f(g)<1\Longrightarrow g\in V.
 \end{split}
\end{equation}
To see the first one, note $F=F^{-1}$ implies that
$d_F(g,L)$ and $d_F(\gamma g,L)$ are either both infinite or
both finite and differ by at most one. The other assertions follow directly from definitions.

Applying the induction hypothesis to $V$, $F$, and $\varepsilon/2$ one can find  $S\in\J$ and a map $\mu_1:G\to\Probfin(G)$ such that for all $\gamma=(s,t)\in F$ and $g\in V\setminus S$ we have 
\begin{equation}\label{eq:equiv2}\|\mu_1(\gamma g)-s\mu_1(g)\|_1\le\frac{\varepsilon}{2}.\end{equation} 

For every $g\in G$ consider $\mu(g)=f(g)\mu_0(g)+(1-f(g))\mu_1(g)\in {\rm Prob}_{\rm fin}(G)$. 

\noindent Fix $g\in W\setminus S$ and $\gamma=(s,t)\in F$. Using the triangle inequality we have that 
\begin{equation}\label{eq:mixture-estimate1} \|\mu(\gamma g)-s\mu(g)\|_1
 \le f(g)\|\mu_0(\gamma g)-s\mu_0(g)\|_1 \notag  +(1-f(g))\|\mu_1(\gamma g)-s\mu_1(g)\|_1+2|f(\gamma g)-f(g)|.
\end{equation}

\noindent The first term in \eqref{eq:mixture-estimate1} always vanishes. Indeed, if $g\in L$ then $f(g)=0$ and if $g\in G \setminus L$ this follows from \eqref{eq:high-exact}. 
The second term \eqref{eq:mixture-estimate1} vanishes when $f(g)=1$. When $f(g)<1$ we must have $g\in V\setminus S$ in which case the term is at most $\varepsilon/2$, by \eqref{eq:equiv2}.
Using \eqref{eq:finite-move-cutoff} we see the remaining term is bounded by $2/N$. Altogether, these show that $\|\mu(\gamma g)-s\mu(g)\|_1\leq \varepsilon/2+2/N \leq \varepsilon$, which completes the induction.
\end{proof}

With these preliminary results at heand we are now ready to present the proof of the main result of the section.

\begin{proof}[Proof of Theorem~\ref{thm:filtration-array}]
Enumerating the generating families and taking finite initial unions,
choose increasing
nonempty sets $W_n\in\I_\infty$ and $A_n\in\J$ that are cofinal
in their respective ideals.  Thus each member of $\I_\infty$ is
contained in some $W_n$, and each member of $\J$ is contained
in some $A_n$.  We may arrange that $e\in W_1\cap A_1$ and also $\{g\,|\,\ell(g)\le n\} \subset W
_n \cap A_n$.

 Let $U_n=\mathcal N_n(W_n)\in\I_\infty$ and
$F_n=\{(s,t)\in G\times G\,|\,\ell(s)+\ell(t)\le n\}$. Using 
Lemma~\ref{lem:local-fields} for these two sets and error $\varepsilon=1/n^{2}$, one can find
a pointwise finitely supported map
$\mu_n:G\to\Probfin(G)$ and $E_n\in\J$ such that for every $(s,t)\in F_n$ and $\ g\in U_n\setminus E_n$ we have that 
\begin{equation}\label{eq:local-fields-general}
 \|\mu_n(sgt^{-1})-s\mu_n(g)\|_1\le \frac{1}{n^{2}}.
\end{equation}
Consider the sets $S_n=A_n\cup E_1\cup\cdots\cup E_n\in\J$ and notice they are increasing.
Replacing $E_n$ by $S_n$ preserves \eqref{eq:local-fields-general}.
The sets $S_n$ are cofinal in $\J$ and exhaust $G$.

With these preparations at hand we are now ready to define our array. Recycling the notations introduced in \eqref{eq:distance} we first define the following scalar functions:
\begin{equation}\label{eq:filtration-array-formula}
\begin{split}
 \chi_n(g)=\max\{0,1-\frac{\delta(g,W_n)}{n}\},\qquad
 &f_n(g)=\min\{1,\frac{\delta(g,S_n)}{n}\},\qquad 
 \alpha_n(g)=\chi_n(g)f_n(g).
\end{split}
\end{equation}
Using these notations consider the map 
$r: G \rightarrow \ell^2(G)^{\oplus\mathbb N}$ given by 

\begin{equation*} \begin{split}
r(g)=\bigoplus_{n\ge1}\alpha_n(g)\sqrt{\mu_n(g)}, \text{ for all }g\in G.\end{split}
\end{equation*}

From definitions we have that
$\sqrt{\mu_n(g)}\in \ell^2(G)$ is a nonnegative unit vector. Moreover, for a a fixed $g$, we have $g\in S_n$ for all sufficiently large
$n$, so only finitely many summands of $r(g)$ are nonzero. Altogether, these show that $r$ is well-defined.
\medskip 

Next we show that $r$ is a \textcolor[RGB]{112,48,160}{two-sided} array. To see the bounded equivariance, fix $s,t\in G$ and denote by $L=\ell(s)+\ell(t)$. Using the triangle inequality together with $0\leq \chi_n(h), f_n(h)\leq 1$ and inequality \eqref{eq:distance-lipschitz} for $\delta$ we see that
\begin{equation}\label{eq:general-scalar-defect}\begin{split}
 |\alpha_n(sgt^{-1})-\alpha_n(g)|&= | (\chi_n(sgt^{-1})-\chi_n(g))f_n(sgt^{-1})+ \chi_n(g)(f_n(sgt^{-1})-f_n(g)) |\\&
  \le | \chi_n(sgt^{-1})-\chi_n(g)|+ |f_n(sgt^{-1})-f_n(g) |\\&
 \leq \frac{|\delta(sgt^{-1}, W_n) -\delta(g,W_n)|}{n} + \frac{|\delta(sgt^{-1}, S_n) -\delta(g,S_n)|}{n} \leq \frac{2L}{n}.\end{split}
\end{equation}
Denote by  $n_0=\max\{1,L\}$. For $n\geq n_0$, if $\alpha_n(g)>0$, then
$\delta(g,W_n)<n$ and $g\notin S_n$.  In particular,
$g\in U_n\setminus S_n$, where \eqref{eq:local-fields-general}
applies.  Using the triangle inequality together with $0\le \alpha_n(h)\le 1$, inequality \eqref{eq:general-scalar-defect}, the inequality 
$\|\sqrt{\mu}-\sqrt{\nu}\|_2^2\le\|\mu-\nu\|_1$, and \eqref{eq:local-fields-general} we see that 
\begin{equation}\label{eq:coordinate bounded equivariance}\begin{split}&\|\alpha_n(sgt^{-1})\sqrt{\mu_n(sgt^{-1})} -\lambda(s)\alpha_n(g)\sqrt{\mu_n(g)}\|_2 \\&= \|(\alpha_n(sgt^{-1})-\alpha_n(g))\sqrt{\mu_n(sgt^{-1})} + \alpha_n(g)(\sqrt{\mu_n(sgt^{-1})}-\lambda(s)\sqrt{\mu_n(g)} )\|_2\\
 &\le
 |\alpha_n(sgt^{-1})-\alpha_n(g)|
 +\alpha_n(g)
    \|\sqrt{\mu_n(sgt^{-1})}-\lambda(s)\sqrt{\mu_n(g)}\|_2\\
    & \le \frac{2L}{n} + \left (\|\mu_n(sgt^{-1})-\textcolor[RGB]{112,48,160}{s}\mu_n(g)\|_1\right)^{\frac{1}{2}}
 \le \frac{2L+1}{n}.
\end{split}
\end{equation}
If $\alpha_n(g)=0$, the same estimate follows directly from
\eqref{eq:general-scalar-defect}.

Using \eqref{eq:coordinate bounded equivariance} for $n\geq n_0$ along with $\|\alpha_n(sgt^{-1})\sqrt{\mu_n(sgt^{-1})}-\alpha_n(g)\lambda(s)\sqrt{\mu_n(g)}\|_2\le 2$ for $n\le n_0-1$ we obtain
\begin{equation}\label{eq:general-total-defect}
 \sup_{g\in G}\|r(sgt^{-1})-\lambda^\infty(s) r(g)\|^2
 \le 4(n_0-1)+(2L+1)^2\sum_{n\ge n_0}\frac{1}{n^{2}}<\infty.
\end{equation}
Thus $r$ is a two-sided array.  By Lemma~\ref{lem:sym}, the formula
\begin{equation}\label{eq:general-symmetric-array}
 r_{\F}(g)=r(g)+\lambda^\infty(g) r(g^{-1})
\end{equation}
defines a symmetric two-sided array.  Positivity of all coordinates
gives $\|r_{\F}(g)\|\ge\|r(g)\|$.

\medskip 
Next we show boundedness on the base ideal.
If $S\in\J$, then
$S^{-1}\in\J$ by assumption.  Choose $N$ with
$S\cup S^{-1}\subset S_N$.  For $g\in S$, the summands in
$r(g)$ and $r(g^{-1})$ vanish for $n\ge N$, and each remaining
summand has norm at most $1$.  Therefore
\begin{equation}\label{eq:bounded-on-base}
 \sup_{g\in S}\|r_{\F}(g)\|\le 2\sqrt{N-1}.
\end{equation}

\medskip

Finally we show local properness and unboundedness. Towards these, fix $W\in\I_\infty$ and choose $N\ge1$ with $W\subset W_N$.
For $R\ge0$, set $M=N+\lfloor R^2\rfloor$.  We claim that
\begin{equation}\label{eq:general-ball-containment}
 W\cap\{g\,|\,\|r_{\F}(g)\|\le R\}
 \subset \mathcal N_M(S_M).
\end{equation}
Indeed, if $g\in W\setminus\mathcal N_M(S_M)$, then
$g\in W_n$ for every $n\ge N$, so $\chi_n(g)=1$.
Moreover, for $N\le n\le M$,
$\delta(g,S_n)\ge\delta(g,S_M)>M\ge n$, and hence $f_n(g)=1$.
It follows that
$\|r_{\F}(g)\|^2\ge\|r(g)\|^2\ge M-N+1>R^2$; this proves \eqref{eq:general-ball-containment}.
Since $\mathcal N_M(S_M)$ is a finite union of left-right
translates of $S_M$, it belongs to $\J$, showing \eqref{eq:filtration-local-proper}.

Relation \eqref{eq:bounded-on-base} entails the forward implication in \eqref{eq:bornology-detection}.  Conversely, if $r_{\F}$ is bounded
on $W\in\I_\infty$, choose $R$ with
$W\subset\{g\,|\,\|r_{\F}(g)\|\le R\}$ and apply
\eqref{eq:filtration-local-proper}.  Lastly, if
$W\in\I_\infty\setminus\J$, this equivalence shows that
$r_{\F}|_W$ is unbounded.
\end{proof}
We end the section with the following corollary that will be used to construct our proper arrays on relative hyperbolic groups 
\begin{corollary}\label{cor:array-upgrade}
Assume Definition~\ref{def:admissible}, and let
$q_0:G\to\Hh_0$ be a symmetric two-sided array for a weakly-$\ell^2$
representation $\pi_0$.  Suppose that
$\{g\,|\,\|q_0(g)\|\le R\}\in\I_\infty$ for every $R\ge0$.
Then the map $q=q_0\oplus r_{\F}$ is a symmetric two-sided array for
$\pi_0\oplus\lambda^\infty$ that is proper relative to $\J$.
\end{corollary}

\begin{proof}
Direct sums preserve symmetry and bounded equivariance.
The representation $\pi_0\oplus\lambda^\infty$ is weakly
regular.  For each $R\ge0$, we have
\begin{equation}\label{eq:direct-sum-balls}
 B_R^q\subset B_R^{q_0}\cap B_R^{r_{\F}}\in\J.
\end{equation}
Indeed, take $W=B_R^{q_0}\in\I_\infty$ in
\eqref{eq:filtration-local-proper}, and then use heredity of $\J$.
\end{proof}

\section{Arrays and relative solidity}\label{sec:solidity}

We combine the localization criterion with the convergence properties
of Gaussian deformations associated with arrays.

We use the separating filtrations of Definition~\ref{def:filtration}.
The array constructed in Theorem~\ref{thm:filtration-array} will also
allow us to localize at the first level of a strong separating filtration
when a set in $\I_\infty$ carries uniformly positive Fourier mass.

Throughout this section, let $\alpha:G\curvearrowright(B,\tau_B)$ be a trace-preserving action on an amenable von Neumann algebra with separable predual, and put $M=B\rtimes_\alpha G$, with its canonical trace $\tau$.
All subalgebras of a corner $pMp$ are taken with unit $p$.

\noindent Following \cite{CS} let $\pi:G\to \mathscr O(\Hh_\pi)$ be an orthogonal representation.
Let $q:G\to\Hh_\pi$ be a symmetric two-sided array in the sense of
Subsection~\ref{sec:notation}.

\noindent We recall the Gaussian construction associated with $\pi$;
see \cite[Section~2.3]{CS}. Let $(D_\pi,\tau)$ be the abelian von Neumann
algebra generated by unitaries $\omega(\xi)$, $\xi\in\Hh_\pi$,
satisfying $\omega(\xi+\eta)=\omega(\xi)\omega(\eta)$,
$\omega(\xi)^*=\omega(-\xi)$, and
$\tau(\omega(\xi))=e^{-\|\xi\|^2}$.
The representation $\pi$ induces a trace-preserving action
$\sigma:G\curvearrowright D_\pi$ determined by
$\sigma_g(\omega(\xi))=\omega(\pi(g)\xi)$.
Put $\widetilde M=(B\bar\otimes D_\pi)\rtimes_{\alpha\otimes\sigma}G$, and identify
$M=B\rtimes_\alpha G$ with its canonical copy in $\widetilde M$.
The array $q$ defines isometries
$V_t:L^2(M)\to L^2(\widetilde M)$ by
$V_t(bu_g)=(b\otimes\omega(tq(g)))u_g$ for $b\in B$ and $g\in G$. Thus, for
$x=\sum_{g\in G}x_gu_g\in L^2(M)$, with $x_g\in L^2(B)$,
\begin{equation}\label{eq:gaussian}
 \|V_t(x)-x\|_2^2
 =2\sum_{g\in G}\|x_g\|_{2}^2
       \bigl(1-e^{-t^2\|q(g)\|^2}\bigr).
\end{equation}
The $R$-radius balls of the array $q$ will be denoted by $B_R^q=\{g\in G\,|\,\|q(g)\|\le R\}$.

The following spectral gap property will be used to apply
our localization criterion. The statement assumes local reflexivity of $B\rtimes_{\alpha,r}G$; for instance this automatically holds when $B$ is abelian and $G$ is exact. The following result has been established in \cite{CS,CSU}. 

\begin{theorem}[{\cite{CS}, see also \cite[Theorem~4.2 and Proposition~4.1(3)]{AACK25}}
]\label{thm:arraygap}
Suppose that $G$ is exact and $\pi$ is weakly-$\ell^2$.
Assume in addition that $B\rtimes_{\alpha,r}G$ is locally reflexive.
Let $p\in M$ be a nonzero projection and let $P\subset pMp$
be a von Neumann subalgebra with no amenable direct summand.
Then, letting $Q=P'\cap pMp$, we have
\begin{equation}\label{eq:arrayconcentration}
 \lim_{t\to0}\left(\sup_{x\in(Q)_1}\|V_t(x)-x\|_2\right)=0\quad
 \text{ and }\quad
 \lim_{R\to\infty}\left(\sup_{x\in(Q)_1}
       \|(1-p_{B_R^q})x\|_2\right)=0.
\end{equation}
\end{theorem}

\noindent In particular, the unit ball of the relative commutant is
uniformly approximated in $\|\cdot\|_2$ by its Fourier
projections onto the balls $B_R^q$.
Given a separating filtration, we say that $q$ is \emph{compatible}
with the filtration if $B_R^q\in\I_\infty$ for every $R>0$.

\begin{corollary}\label{cor:solidity}
Assume Definition~\ref{def:filtration}.
Suppose that $G$ is exact, $B\rtimes_{\alpha,r}G$ is locally reflexive, and
$G$ admits a compatible symmetric two-sided array $q$ into a weakly-$\ell^2$
representation. Let $A\subset pMp$ be a diffuse von Neumann subalgebra.
Assume that $A$ is amenable or $\mathcal L$ is countable. Then
either $A'\cap pMp$ is amenable or $A\prec_M B$ or
$A\prec_M B\rtimes\Lambda$ for some $\Lambda\in\mathcal L$.
\end{corollary}

\begin{proof}
Suppose that $Q=A'\cap pMp$ is nonamenable. Choose a nonzero
projection $z\in Z(Q)$ such that $Qz$ has no amenable direct
summand. Since $Az\subset(Qz)'\cap zMz$, Theorem~\ref{thm:arraygap}
provides $R>0$ such that
$\sup_{x\in(Az)_1}\|(1-p_{B_R^q})x\|_2<\tau(z)^{1/2}$.
The algebra $Az$ is diffuse and is amenable whenever $A$ is amenable. By
compatibility we have  $B_R^q\in\I_\infty$. Thus
Theorem~\ref{thm:concentration} gives
$Az\prec_M B$ or $Az\prec_MB\rtimes\Lambda$ for some $\Lambda\in\mathcal L$.
As $z\in A'\cap pMp$, this implies $A\prec_MB\rtimes\Lambda$.
\end{proof}

\medskip
\noindent We next record the product version of
Corollary~\ref{cor:solidity}. Recall from
\cite[Proposition~1.4]{CS} that, given symmetric arrays
$q_i:G_i\to\Hh_i$, $i=1,2$, the map   given by
\[
 q(g_1,g_2)=
 \frac{q_1(g_1)\otimes q_2(g_2)}
 {1+\max\{\|q_1(g_1)\|,\|q_2(g_2)\|\}}
\]
is a symmetric array into the external tensor-product representation.
One can easily see its norm satisfies
$\min_i\|q_i(g_i)\|-1 \leq  \|q(g_1,g_2)\|\leq \min_i\|q_i(g_i)\|$.
Iterating this construction for $r$ factors yields a symmetric
array $q:G\to\bigotimes_{i=1}^r\Hh_i$, which is weakly-$\ell^2$
when every coordinate representation is weakly-$\ell^2$, and for every $R>0$ satisfies
\begin{equation}\label{eq:productarrayballs}
 B_R^q\subseteq
 \bigcup_{i=1}^r\rho_i^{-1}\bigl(B_{R+r-1}^{q_i}\bigr)
 .
\end{equation}

\begin{corollary}\label{cor:productsolidity}
Use the notation of Proposition~\ref{prop:productconcentration}.
Suppose every $G_i$ is exact and admits a symmetric two-sided array $q_i$ into a
weakly-$\ell^2$ representation such that
$B_R^{q_i}\in\I_\infty^{(i)}$ for every $R>0$.
Assume $B$ is amenable and $B\rtimes_{\alpha,r}G$ is locally reflexive.
Let $A\subset pMp$ be diffuse. Assume that $A$ is amenable or that every
$\mathcal L_i$ is countable. Then either $A'\cap pMp$
is amenable or $A\prec_M B\rtimes(\widehat G_i\times\Lambda)$
for some $1\le i\le r$ and $\Lambda\in\mathcal L_i^+$.
\end{corollary}

\begin{proof}
Suppose $Q=A'\cap pMp$ is nonamenable and choose a nonzero
$z\in Z(Q)$ such that $Qz$ has no amenable direct summand.
Applying Theorem~\ref{thm:arraygap} to the product array $q$, as $Az\subset(Qz)'\cap zMz$, one can find  $R>0$ such that
$\sup_{x\in(Az)_1}\|(1-p_{B_R^q})x\|_2<\tau(z)^{1/2}$.
By \eqref{eq:productarrayballs}, the same estimate holds with
$B_R^q$ replaced by
$S=\bigcup_i\rho_i^{-1}(B_{R+r-1}^{q_i})$.
Orthogonality gives
$\inf_{u\in\mathscr U(Az)}\|p_S\widehat u\|_2>0$.
Since $Az$ is diffuse and amenabile when $A$ is amenable,
Proposition~\ref{prop:productconcentration}\textcolor[RGB]{112,48,160}{(ii)} yields
$Az\prec_M B\rtimes(\widehat G_i\times\Lambda)$ for some
$i$ and $\Lambda\in\mathcal L_i^+$.
As $z\in A'\cap pMp$, this yields $A\prec_M B\rtimes(\widehat G_i\times\Lambda)$.
\end{proof}

We next establish a concentration result for embeddings of group
von Neumann algebras of nonamenable inner amenable groups. Our
argument combines the spectral gap and local reflexivity techniques
developed in \cite[Theorem~3.2]{CS} with ideas from the proofs of
\cite[Theorem~11]{TD20} and \cite[Theorem~E]{Drimbe23}. In particular,
following Drimbe, we introduce an additional tensor coordinate to
retain the orthogonality of the canonical group unitaries after
applying the deformation. For a related concentration argument in
the context of inner amenability and arrays, see also the proof of
\cite[Theorem~4.5]{CSU16}.
For these statements we take $B=\C$, so $M=\vN(G)$.

\begin{proposition}\label{prop:innerarrayconcentration}
Suppose $G$ is exact and $q$ is a symmetric two-sided array into a
weakly-$\ell^2$ representation. Let
$\theta:\vN(\Lambda)\to pMp$ be a $\ast$-embedding with $p=\theta(1)$, where
$\Lambda$ is nonamenable, and let $m$ be a conjugation-invariant
mean on $\Lambda$. Write $v_\lambda=\theta(u_\lambda)$ and define
$\nu$ as in \eqref{eq:innermeanmass}. Then we have 
\begin{equation}\label{eq:innerarraytightness}
 \lim_{t\to0}m_\lambda\bigl(\|V_t(v_\lambda)-v_\lambda\|_2^2\bigr)=0
 \,\text{ and }\,
 \lim_{R\to\infty}\nu(B_R^q)=\tau(p).
\end{equation}
\end{proposition}

\begin{proof}
Consider $\Hh_q=L^2(\widetilde M)\ominus L^2(M)$,
$\eta_{t,\lambda}=(1-e_M)V_t(v_\lambda)$, and
$\beta(t)=m_\lambda\|\eta_{t,\lambda}\|_2^2$.
We use two standard properties of the Gaussian construction from \cite[Lemma 2.6 and Theorem 3.2]{CS}. Namely, $\Hh_q$ is weakly contained in the coarse
$M$-bimodule, and, for any fixed $a,b\in C_r^*(G)$, we have 
\begin{equation}\label{eq:arrayuniformbimodularity}
 \lim_{t\to 0}\left (\sup_{\|x\|_2\le1}
 \|aV_t(x)b-V_t(axb)\|_2\right )=0.
\end{equation}
Choose a finite $F\subset\Lambda$ such that
$\rho:=\|\sum_{\kappa\in F}\lambda_\Lambda(\kappa)\|<|F|$.
Exactness and local reflexivity, as in the proof of
\cite[Theorem~3.2]{CS}, give contractive completely positive maps
$\phi_i:\operatorname{span}\{1,p,v_\kappa,v_\kappa^*\,|\,
\kappa\in F\}\to C_r^*(G)$ such that $\phi_i \to \iota$, strongly*. Fix $i$ and put $a_\kappa=\phi_i(v_\kappa)$ for every $\kappa\in F$.
Since $1-e_M$ is $M$-bimodular and $V_t$ is an isometry, for every
$\lambda\in\Lambda$ we have
\begin{align*}
\|a_\kappa\eta_{t,\lambda}a_\kappa^*
       -\eta_{t,\kappa\lambda\kappa^{-1}}\|_2&=\|(1-e_M)\bigl(a_\kappa V_t(v_\lambda)a_\kappa^*
       -V_t(v_\kappa v_\lambda v_\kappa^*)\bigr)\|_2\\
&\le \|a_\kappa V_t(v_\lambda)a_\kappa^*
       -V_t(a_\kappa v_\lambda a_\kappa^*)\|_2
       +\|a_\kappa v_\lambda a_\kappa^*
       -v_\kappa v_\lambda v_\kappa^*\|_2.
\end{align*}
Since $a_\kappa\in C_r^*(G)$ and $\|v_\lambda\|_2\le1$,
the first term converges to zero uniformly in $\lambda$ as
$t\to0$, by \eqref{eq:arrayuniformbimodularity}. On the other hand,
since $\|a_\kappa\|_\infty\le1$ and $\|v_\lambda\|_\infty=1$, we have
\begin{align*}
\|a_\kappa v_\lambda a_\kappa^*
       -v_\kappa v_\lambda v_\kappa^*\|_2
\le \|(a_\kappa-v_\kappa)v_\lambda a_\kappa^*\|_2
    +\|v_\kappa v_\lambda(a_\kappa^*-v_\kappa^*)\|_2\le 2\|a_\kappa-v_\kappa\|_2.
\end{align*}
Combining these estimates gives
\begin{equation}\label{eq:innerarraycovariance}
 \sup_{\lambda\in\Lambda}
 \|a_\kappa\eta_{t,\lambda}a_\kappa^*
          -\eta_{t,\kappa\lambda\kappa^{-1}}\|_2
 \le 2\|a_\kappa-v_\kappa\|_2+o_t(1).
\end{equation}

\noindent Let $d_\kappa\delta_\lambda=\delta_{\kappa\lambda\kappa^{-1}}$.
For a finitely supported probability measure $\mu$ on $\Lambda$, let
$\zeta_{\mu,t}=\sum_{\lambda\in\Lambda}\sqrt{\mu(\lambda)}
 \eta_{t,\lambda}\otimes\delta_\lambda
 \quad\text{and}\quad
 T_\kappa=(L_{a_\kappa}R_{a_\kappa^*})\otimes d_\kappa$ on $\Hh_q\otimes\ell^2(\Lambda)$. Writing
$\mu_\kappa=\kappa\mu\kappa^{-1}$, we have
\begin{align*}
 T_\kappa\zeta_{\mu,t}-\zeta_{\mu_\kappa,t}
 =\sum_{\lambda\in\Lambda}\sqrt{\mu(\lambda)}
 \bigl(a_\kappa\eta_{t,\lambda}a_\kappa^*
 -\eta_{t,\kappa\lambda\kappa^{-1}}\bigr)
 \otimes\delta_{\kappa\lambda\kappa^{-1}}.
\end{align*}
Thus, by orthogonality and \eqref{eq:innerarraycovariance}, we have 
\begin{align*}
\|T_\kappa\zeta_{\mu,t}-\zeta_{\mu_\kappa,t}\|
\le\sup_{\lambda\in\Lambda} \|a_\kappa\eta_{t,\lambda}a_\kappa^*
 -\eta_{t,\kappa\lambda\kappa^{-1}}\|_2
 \le 2\|a_\kappa-v_\kappa\|_2+o_t(1).
\end{align*}
On the other hand, since
$\|\eta_{t,\lambda}\|_2\le\|v_\lambda\|_2=\tau(p)^{1/2}$
and $(\sqrt a-\sqrt b)^2\le|a-b|$ for all $a,b\ge0$, we have
\begin{align*}
 \|\zeta_{\mu_\kappa,t}-\zeta_{\mu,t}\|^2
 &=\sum_{\lambda\in\Lambda}
 \bigl(\sqrt{\mu_\kappa(\lambda)}-\sqrt{\mu(\lambda)}\bigr)^2
 \|\eta_{t,\lambda}\|_2^2\le\tau(p)\sum_{\lambda\in\Lambda}
 |\mu_\kappa(\lambda)-\mu(\lambda)|=\tau(p)\|\kappa\mu\kappa^{-1}-\mu\|_1.
\end{align*}
These estimates and the triangle inequality yield
\begin{equation}\label{eq:inneraugmenteddefect}
 \|T_\kappa\zeta_{\mu,t}-\zeta_{\mu,t}\|
 \le 2\|a_\kappa-v_\kappa\|_2+o_t(1)
   +\tau(p)^{1/2}\|\kappa\mu\kappa^{-1}-\mu\|_1^{1/2}.
\end{equation}

Since $\Hh_q$ is weakly contained in the coarse $M$-bimodule,
the map $M\odot M^{\op}\ni x\otimes y^{\op}\mapsto L_xR_y
 \in\B(\Hh_q)$
extends to a $\ast$-representation of $M\otimes_{\min}M^{\op}$. Tensoring this representation with the identity representation
of $\B(\ell^2(\Lambda))$, we get
\begin{equation}\label{eq:inneraugmentednorm}
 \left\|\sum_{\kappa\in F}T_\kappa\right\|
\le\left\|\sum_{\kappa\in F}
 a_\kappa\otimes(a_\kappa^*)^{\op}\otimes d_\kappa\right\|_{\min}
 \notag \le\left\|\sum_{\kappa\in F}
 v_\kappa\otimes(v_\kappa^*)^{\op}\otimes d_\kappa\right\|_{\min}
 \notag =\left\|\sum_{\kappa\in F} \lambda_\Lambda(\kappa)\otimes\rho_\Lambda(\kappa)
 \otimes d_\kappa\right\|=\rho.
\end{equation}

Here the second inequality follows from the complete contractivity
of $\phi_i$ and $\phi_i^{\op}$, which implies that
$\phi_i\otimes\phi_i^{\op}\otimes\id$ is contractive for the
minimal tensor norm.

For the first equality, recall that $\theta$ is a $\ast$-embedding.
Thus, by injectivity of the minimal tensor product, we may compute
the norm using the standard faithful representations of
$\vN(\Lambda)$ and $\vN(\Lambda)^{\op}$ on $\ell^2(\Lambda)$,
under which $v_\kappa$ and $(v_\kappa^*)^{\op}$ correspond to
$\lambda_\Lambda(\kappa)$ and $\rho_\Lambda(\kappa)$, respectively.

Finally, the last equality follows from Fell's absorption principle.
Indeed, let $\pi(\kappa)=\rho_\Lambda(\kappa)\otimes d_\kappa$
and consider the unitary $W$ given by $W(\delta_\lambda\otimes\xi)=\delta_\lambda\otimes\pi(\lambda)^*\xi$. A direct computation gives $W\bigl(\lambda_\Lambda(\kappa)\otimes\pi(\kappa)\bigr)W^*
 =\lambda_\Lambda(\kappa)\otimes1$
for every $\kappa\in\Lambda$, proving the last equality
in \eqref{eq:inneraugmentednorm}.

\vskip 0.05in 

Fix $t$ and let $f_t\in\ell^\infty(\Lambda)$ be given by
$f_t(\lambda)=\|\eta_{t,\lambda}\|_2^2$, so that
$m(f_t)=\beta(t)$. We claim that there exists a sequence
$(\mu_n)_n$ of finitely supported probability measures on $\Lambda$
so that
\begin{equation*}
 \mu_n(f_t)\to\beta(t)
 \quad\text{and}\quad
 \|\kappa\mu_n\kappa^{-1}-\mu_n\|_1\to0,
 \,\text{ for every }\kappa\in F.
\end{equation*}
Indeed, let $(\mu_j)_j$ be a net of finitely supported probability
measures on $\Lambda$ converging weak$^*$ to $m$ in
$\ell^\infty(\Lambda)^*$. Since $m$ is conjugation invariant,
for every $f\in\ell^\infty(\Lambda)$ and $\kappa\in F$ we have $(\kappa\mu_j\kappa^{-1}-\mu_j)(f)
 \longrightarrow m_\lambda\bigl(f(\kappa\lambda\kappa^{-1})\bigr)
 -m(f)=0.$ Consequently, the net
$\bigl(\mu_j(f_t),(\kappa\mu_j\kappa^{-1}-\mu_j)_{\kappa\in F}\bigr)$ converges weakly to $(\beta(t),0)$ in the Banach space
$\mathbb C\oplus\bigoplus_{\kappa\in F}\ell^1(\Lambda)$.
Since the weak and norm closures of a convex set coincide,
by taking finite convex combinations of the $\mu_j$'s we obtain
a sequence $(\mu_n)_n$ satisfying our claim.

In particular, orthogonality yields
\begin{equation*}
 \|\zeta_{\mu_n,t}\|^2
 =\sum_{\lambda\in\Lambda}\mu_n(\lambda)
   \|\eta_{t,\lambda}\|_2^2
 =\mu_n(f_t)\to\beta(t).
\end{equation*}
On the other hand, using \eqref{eq:inneraugmentednorm} and the
triangle inequality, we obtain
\begin{align*}
 |F|\|\zeta_{\mu_n,t}\|
 &\le\left\|\sum_{\kappa\in F}T_\kappa\zeta_{\mu_n,t}\right\|
   +\sum_{\kappa\in F}
   \|T_\kappa\zeta_{\mu_n,t}-\zeta_{\mu_n,t}\|\le\rho\|\zeta_{\mu_n,t}\|
   +\sum_{\kappa\in F}
   \|T_\kappa\zeta_{\mu_n,t}-\zeta_{\mu_n,t}\|.
\end{align*}
Thus, if we further use  \eqref{eq:inneraugmenteddefect}, we get
\begin{align*}
 (|F|-\rho)\|\zeta_{\mu_n,t}\|
 \le 2\sum_{\kappa\in F}\|a_\kappa-v_\kappa\|_2+o_t(1)+\tau(p)^{1/2}\sum_{\kappa\in F}
 \|\kappa\mu_n\kappa^{-1}-\mu_n\|_1^{1/2}.
\end{align*}
Letting $n\to\infty$ and recalling that the error $o_t(1)$ is
independent of $\mu_n$, we get
\[
 (|F|-\rho)\sqrt{\beta(t)}
 \le 2\sum_{\kappa\in F}\|a_\kappa-v_\kappa\|_2+o_t(1).
\]
Since $\rho<|F|$, letting first $t\to0$ and then $i$ tend along
the approximation gives $\lim_{t\to0}\beta(t)=0$.
\vskip 0.05in
Finally, the Gaussian formula yields $m_\lambda\bigl(\|V_t(v_\lambda)-v_\lambda\|_2^2\bigr)
 \le 2m_\lambda\bigl(\|(1-e_M)V_t(v_\lambda)\|_2^2\bigr)
 =2\beta(t)\to0$,
which proves the first assertion. Moreover, for every $t\ne0$
and $R>0$, we have
\begin{equation*}
 \|(1-e_M)V_t(v_\lambda)\|_2^2=\sum_{g\in G}\bigl(1-e^{-2t^2\|q(g)\|^2}\bigr)
          |\tau(u_g^*v_\lambda)|^2\ge(1-e^{-2t^2R^2})
 \bigl(\tau(p)-\|p_{B_R^q}\widehat{v_\lambda}\|_2^2\bigr).
\end{equation*}
Applying $m$ to both sides of this inequality yields
\[
 0\le\tau(p)-\nu(B_R^q)
 \le\frac{\beta(t)}{1-e^{-2t^2R^2}}.
\]
Letting first $R\to\infty$ and then $t\to0$ gives the second
assertion and finishes the proof.\end{proof}

\begin{corollary}\label{cor:innerarraylocalization}
Assume Definition~\ref{def:filtration}, let $G$ be exact, and let $q$ be a compatible symmetric two-sided array into a weakly-$\ell^2$ representation. If
$\theta:\vN(\Lambda)\to p\vN(G)p$ is a normal embedding of the
group algebra of a nonamenable group admitting an atomless
conjugation-invariant mean, then
$\theta(\vN(\Lambda))\prec_{\vN(G)}\vN(\Sigma)$ for some
$\Sigma\in\mathcal L$.
\end{corollary}

\begin{proof}
Proposition~\ref{prop:innerarrayconcentration} gives positive mean
mass on some $B_R^q\in\I_\infty$ and then apply
Corollary~\ref{cor:innermeanlocalization}.
\end{proof}

\begin{remark}
No countability assumption on $\mathcal L$ is needed here.
For related results see \cite{DKEP22,Drimbe23,DKE24}.
\end{remark}

\begin{corollary}\label{cor:commutingjoin}
Assume Definition~\ref{def:filtration}, let $M=\vN(G)$, and suppose
$G$ is exact and admits a compatible symmetric two-sided array into a
weakly-$\ell^2$ representation. If $P,Q\subset pMp$ commute, $P$ has no amenable direct
summand, and $Q$ is diffuse amenable or a
$\mathrm{II}_1$ factor with property Gamma, then $P\vee Q\prec_M\vN(\Sigma)$
for some $\Sigma\in\mathcal L$.
\end{corollary}

\begin{proof}
Choose weakly null, asymptotically $Q$-central unitaries $u_n\in Q$,
using Lemma~\ref{lem:amenablecentral} with $B=\C$ in the amenable
case. In the case of a factor with property Gamma, trace-zero central unitaries
are weakly null since every weak cluster point is central and has
trace zero. These unitaries are asymptotically central for $P\vee Q$.
Theorem~\ref{thm:arraygap}, applied to $P$, concentrates them on a
fixed array ball in $\I_\infty$. Theorem~\ref{thm:central}, with
$A=P\vee Q$, gives the assertion. This application also does not
require countability of $\mathcal L$.
\end{proof}

We conclude this section by applying the array $r_\F$ of
Theorem~\ref{thm:filtration-array} to the first level of a strong separating filtration.

\begin{corollary}\label{cor:baselayerreduction}
Suppose $G$ is exact and the filtration satisfies Definition~\ref{def:admissible}.
Let $M=\vN(G)$ and
$\mathcal L_1=\{\Lambda_{1,T}\,|\,T\in\F_1\setminus\I_0\}$.
Let $P\subset pMp$ be diffuse.
If $P'\cap pMp$ has no amenable direct summand and
$\inf_{u\in\mathscr U(P)}\|p_Wu\|_2>0$ for some
$W\in\I_\infty$, then $P\prec_M\vN(\Sigma)$ for some
$\Sigma\in\mathcal L_1$.
\end{corollary}

\begin{proof}
Consider $r_\F$ from Theorem~\ref{thm:filtration-array}. Let
$\delta=\inf_{u\in\mathscr U(P)}\|p_Wu\|_2>0$. Using
Theorem~\ref{thm:arraygap} one can find $R\geq 0$ so that
$\sup_{u\in\mathscr U(P)}\|(1-p_{B_R^{r_\F}})u\|_2<\delta/2$.
Hence $S=W\cap B_R^{r_\F}\in\J=\I_1$ and
$\inf_{u\in\mathscr U(P)}\|p_Su\|_2\ge\delta/2$.
Apply Theorem~\ref{thm:concentration} to the rank-one truncation
of the filtration. Its target collection is countable by
Definition~\ref{def:admissible}.
As $P$ is diffuse, we have $P\nprec_M\C$. Thus the target belongs to $\mathcal L_1$.
\end{proof}

\section[Geometric examples of separating filtrations and relative solidity]{Geometric examples of separating filtrations and relative solidity}\label{sec:examples}

We apply the previous results to alternating products of hyperbolically embedded subgroups and to the action of the mapping class group on the curve graph. In the first case the filtration is strong, and its array reduces subsets of bounded array norm to the peripheral ideal. In the second case we obtain a separating filtration indexed by a countable ordinal and construct a compatible array from tight geodesics.

\subsection[Alternating products of hyperbolically embedded subgroups]{Alternating products of hyperbolically embedded subgroups}\label{sec:hyperembedded}

Let $G$ be a countable group and let $\Hh=\{H_i\}_{i\in I}$
be a nonempty countable family of hyperbolically embedded subgroups
of $(G,X)$. Here the relative generating set $X$ may be infinite.
For every $k\ge1$, consider
\[
 \F_k=\{a_0H_{i_1}a_1\cdots H_{i_k}a_k\,|\,
          a_0,\ldots,a_k\in G,\ i_1,\ldots,i_k\in I\},
\]
and let $\F_0$ consist of the singletons. Let $\I_k$, $\J=\I_1$
and $\I_\infty$ be as in Definition~\ref{def:admissible}.
Thus $S\in\J$ if and only if $S$ is contained in a finite union
of double translates $aH_i b$. Similarly, $S\in\I_\infty$ if and
only if $S$ is contained in a finite union of alternating products
of the form displayed above.

The study of these families in connection with relative
biexactness in our recent joint work with Toyosawa and Yang
\cite{CTY} was the main motivation for introducing the notion of
a strong separating filtration. In fact, the following proposition
is essentially a reformulation of the geometric results established
in \cite[Sections~2 and~3]{CTY} in the terminology of
Definition~\ref{def:admissible}. For convenience, we briefly
indicate how these results yield the required properties.

\begin{proposition}[\cite{CTY}]
\label{prop:geometry}\label{thm:hyperbolicfiltration}
The families $(\F_k)_{k\ge0}$ form a strong separating filtration
of $G$. Moreover, for every $k\ge1$ and every
$T=a_0H_{i_1}a_1\cdots H_{i_k}a_k\in\F_k\setminus\I_{k-1}$,
we have
\begin{equation}\label{eq:endpoint-stabilizer}
 K_{k,T}=K_T=L_T\times R_T,\qquad
 L_T=a_0H_{i_1}a_0^{-1},\qquad R_T=a_k^{-1}H_{i_k}a_k.
\end{equation}
In particular, $\Lambda_{k,T}=L_T$.
For $k\ge2$, the exceptional set in (SF4) can be chosen as
$E_T=\{g\in T\,|\,|L_T\cap gR_Tg^{-1}|=\infty\}$.
\end{proposition}

\begin{proof}
Clearly, the families $\F_k$ are countable and satisfy (SF1)
and (SF2), and $\J$ is invariant under inversion.
By \cite[Theorem~2.8]{CTY}, for every $k\ge1$ and every
$T,U\in\F_k$, either $T=U$ or $T\cap U\in\I_{k-1}$.
This gives (SF3).

Moreover, by \cite[Corollary~3.10]{CTY}, the stabilizer of the
nonzero class of $1_T$ in $J_k/J_{k-1}$, in the notation of
\cite{CTY}, is precisely $L_T\times R_T$. Since this stabilizer
is $K_{k,T}$ and $L_T\times R_T\leqslant K_T\leqslant K_{k,T}$,
we obtain \eqref{eq:endpoint-stabilizer}.

Finally, to verify (SF4), we argue as in the proof of
\cite[Lemma~3.12]{CTY}. Fix $k\ge2$ and
$T\in\F_k\setminus\I_{k-1}$. For every $g\in T$, the stabilizer
$\Stab_{K_T}(g)=L_T\cap gR_Tg^{-1}$.
By mutual almost malnormality of the family $\Hh$
\cite[Proposition~4.33]{DGOrot}, we have
\begin{equation}\label{eq:bad-points}
 E_T=\varnothing\quad\text{if }i_1\ne i_k,
 \qquad
 E_T\subseteq T\cap a_0H_{i_1}a_k
 \quad\text{if }i_1=i_k.
\end{equation}
Thus $E_T\in\J\subseteq\I_{k-1}$. Clearly, $E_T$ is
$K_T$-invariant and $E_{\gamma T}=\gamma E_T$ for every
$\gamma\in G\times G$, which finishes the proof.
\end{proof}

\noindent In particular, Theorems~\ref{thm:central} and
\ref{thm:concentration} apply to finite unions of alternating
products of hyperbolically embedded subgroups without any
exactness assumption.

Following the proof of \cite[Lemma~3.12]{CTY}, we also record
the explicit form of the maps constructed in
Lemma~\ref{lem:layer-fields} in this setting.
For $k\ge2$ and $T\in\F_k\setminus\I_{k-1}$, choose a
representative $v$ in each $K_T$-orbit of $T\setminus E_T$
and let $C_v=L_T\cap vR_Tv^{-1}$. Then for $l\in L_T $ and $ r\in R_T$ we have
\begin{equation}\label{eq:explicit-endpoint-field}
 m_T(lvr^{-1})=\frac1{|C_v|}\sum_{c\in C_v}\delta_{lc}.
\end{equation}
Indeed, if $lvr^{-1}=l'v(r')^{-1}$, then $l^{-1}l'\in C_v$,
so the map is well defined. Clearly, it is left
$L_T$-equivariant and right $R_T$-invariant. Choosing these maps
on representatives of the $(G\times G)$-orbits of sets and
transporting them as in Lemma~\ref{lem:layer-fields} gives
the required equivariance.

\begin{corollary}
\label{cor:hyperembedded-local-array}
For the preceding families, there is a symmetric two-sided array
$r_{\F}:G\to\ell^2_{\mathbb R}(G)^{\oplus\N}$ that is bounded on every
peripheral-small set and for every $W\in\I_\infty$ and $R\ge0$ we have that $W\cap B_R^{r_{\F}}\in\J$.
In particular, for every fixed finite union $W$ of alternating peripheral
products and every $R$, there are finitely many $a_j,b_j\in G$ and
$i_j\in I$, depending on $W$ and $R$, such that
$W\cap B_R^{r_{\F}}\subset\bigcup_j a_jH_{i_j}b_j$.
If $\I_\infty\ne\J$, the array is unbounded.
\end{corollary}
\begin{proof}
This follows directly from Proposition~\ref{prop:geometry} and
Theorem~\ref{thm:filtration-array}.
\end{proof}

\begin{remark}\label{rem:nontrivial}
If $H_i$ is an infinite proper subgroup of $G$ for some $i\in I$,
then $\I_\infty\ne\J$. Indeed, let $a\in G\setminus H_i$.
By almost malnormality, $H_i\cap aH_i a^{-1}$ is finite and hence
has infinite index in $H_i$. Thus $H_i aH_i$ contains infinitely
many distinct left cosets $haH_i$, with $h\in H_i$.
On the other hand, given $x,y\in G$ and $j\in I$, if
$g\in haH_i\cap xH_jy$, then
$haH_i\cap xH_jy=g(H_i\cap y^{-1}H_jy)$.
By mutual almost malnormality, if this intersection is infinite,
then $j=i$ and $y\in H_i$, in which case $haH_i=xH_jy$.
Consequently, no finite union of double translates of peripheral
subgroups can cover $H_i aH_i$. Thus $H_i aH_i\in\I_2\setminus\J$,
proving the claim.

\noindent Conversely, if all the $H_i$ are finite or $H_i=G$ for some
$i\in I$, then clearly $\I_\infty=\J$.
\end{remark}


\begin{corollary}\label{cor:peripheral-solid-targets}
Suppose that $G$ is exact and $\vN(H_i)$ is solid for every
$i\in I$. Let $M=\vN(G)$ and let $P\subset pMp$ be diffuse von Neumann subalgebra.
If for every $\varepsilon>0$ there exists $W\in\I_\infty$ such that
$\sup_{x\in(P)_1}\|(1-p_W)x\|_2<\varepsilon$, then
$P'\cap pMp$ is amenable.
\end{corollary}

\begin{proof}
Suppose by contradiction that $Q=P'\cap pMp$ is nonamenable.
Let $0\neq z\in \mathscr Z(Q)$ be a projection such that $Qz$ has no
amenable direct summand. Let $D\subset P$ be a diffuse abelian
von Neumann subalgebra and let $(u_n)_n\subset\mathscr U(D)$ be a
sequence so that $u_n \to 0$, weakly.

By hypothesis, there exists $W\in\I_\infty$ so that
$\sup_n\|(1-p_W)u_n\|_2<\tau(z)/4$. Since
$\tau(z)=\langle u_nz,u_n\rangle
\le\|p_W(u_nz)\|_2+\|(1-p_W)u_n\|_2$,
we have $\inf_n\|p_W(u_nz)\|_2\ge3\tau(z)/4$.
Moreover, since $Pz\subseteq(Qz)'\cap zMz$, applying
Theorem~\ref{thm:arraygap} to $Qz$ and the array $r_\F$ from
Corollary~\ref{cor:hyperembedded-local-array}, we can find $R>0$
such that $\sup_n\|(1-p_{B_R^{r_\F}})(u_nz)\|_2<\tau(z)/4$.
Consequently, letting $S=W\cap B_R^{r_\F}\in\I_1$, we obtain
$\inf_n\|p_S(u_nz)\|_2\ge\tau(z)/2$.

Since $(u_nz)_n$ converges weakly to zero and commutes with
$A=Qz\vee Dz$, Theorem~\ref{thm:central} with $d=1$, together
with Proposition~\ref{prop:geometry}, gives
$A\prec_M\vN(H_i)$ for some $i\in I$.
However, $A$ has no amenable direct summand since it contains
$Qz$ unitally, and $Dz\subseteq Z(A)$ is diffuse.
Thus every nonzero corner of $A$ is nonamenable and has diffuse
center, contradicting the solidity of $\vN(H_i)$.
\end{proof}

Under the hypotheses of Corollary~\ref{cor:peripheral-solid-targets}, if a subgroup $H\leqslant G$ belongs to
$\I_\infty$, then every diffuse $D\subset\vN(H)$ has amenable
relative commutant  $D'\cap \vN(G)$ since its unit ball is supported on $H$.

We emphasize that the construction of the strong separating
filtration and its associated array in Proposition~\ref{prop:geometry}
and Corollary~\ref{cor:hyperembedded-local-array} applies to arbitrary
countable groups admitting a hyperbolically embedded family of
subgroups, even when the relative generating set $X$ is infinite.
By Corollary~\ref{cor:array-upgrade}, the existence of a second
symmetric two-sided array into a weakly-$\ell^2$ representation
whose balls belong to $\I_\infty$ would yield an array proper
relative to $\Hh$. The following example shows that hyperbolic
embeddedness alone does not guarantee the existence of such an
array, even when $\Hh$ consists of a single infinite cyclic subgroup.

\begin{proposition}\label{ex:no-global-array}
Let $K=\mathbb F_2\times\mathbb F_2$, $H=\mathbb Z$ and $G=K*H$.
Then $H$ is hyperbolically embedded in $(G,K)$, and
Corollary~\ref{cor:hyperembedded-local-array} applies.
Nevertheless, $G$ admits no two-sided array into a weakly-$\ell^2$
representation whose balls belong to $\I_\infty$. In particular,
$G$ admits no such array proper relative to $H$.
\end{proposition}

\begin{proof}
The relative Cayley graph of $G=K*H$ with respect to $K\sqcup H$
is a tree of cliques and hence is hyperbolic. Moreover, by the
normal form theorem for free products, there is no admissible path
joining distinct vertices of the distinguished copy of $H$.
Thus the relative metric on $H$ has finite balls, showing that
$H$ is hyperbolically embedded in $(G,K)$.

Suppose by contradiction that $q:G\to\Hh_\pi$ is a two-sided array
into a weakly-$\ell^2$ representation $\pi$ such that
$B_R^q\in\I_\infty$ for every $R\ge0$. Let $\rho:G\to K$ be the
canonical retraction annihilating $H$. Since $\rho$ maps every
alternating peripheral product to a singleton, $\rho(W)$ is finite
for every $W\in\I_\infty$. In particular, $W\cap K$ is finite and
hence $q|_K$ is a proper two-sided array. Moreover, $\pi|_K$ is
weakly-$\ell^2$, since $\lambda_G|_K$ is a direct sum of copies
of $\lambda_K$.

Write $K=P\times Q$, where $P=Q=\mathbb F_2$. Since $P$ is
nonamenable and $\pi|_P$ is weakly-$\ell^2$, there exist a finite
set $F\subset P$ and a constant $C>0$ such that
$\|\xi\|^2\le C\sum_{s\in F}\|\pi(s)\xi-\xi\|^2$
for every $\xi\in\Hh_\pi$.
On the other hand, since $P$ and $Q$ commute, for every $s\in F$
and $h\in Q$ we have
\begin{equation*}
 \|\pi(s)q(h)-q(h)\|
 \le\|\pi(s)q(h)-q(sh)\|+\|q(hs)-q(h)\|\le D_q(s,e)+D_q(e,s^{-1}).
\end{equation*}
Combining these estimates yields
$\sup_{h\in Q}\|q(h)\|^2
\le C\sum_{s\in F}(D_q(s,e)+D_q(e,s^{-1}))^2<\infty$,
contradicting properness of $q|_K$.
\end{proof}

\subsection{Relatively hyperbolic groups and the two arrays}
\label{sec:relative}

Suppose now that $G$ is finitely generated and hyperbolic relative
to a nonempty finite family of subgroups $\Hh=\{H_1,\ldots,H_m\}$.
We consider the alternating-product filtration from
Subsection~\ref{sec:hyperembedded} and let $r_{\F}$ be the array
constructed in Corollary~\ref{cor:hyperembedded-local-array}.
The remaining ingredient is an array whose finite-radius balls
belong to $\I_\infty$.

The following result follows from Oyakawa's construction
\cite[Proposition~3.1 and Remark~3.2]{Oya}, as observed in
\cite[Proposition~3.2]{AACK25} and
\cite[Theorem~3.5 and Corollary~3.6]{CTY}.
Here we also use the elementary observation that taking
coordinatewise absolute values of Oyakawa's antisymmetric array
in the direct sum of regular representations yields a symmetric
two-sided array with the same finite-radius balls.

\begin{proposition}[Oyakawa \cite{Oya}]
\label{prop:oyakawa}\label{thm:relativehyperbolicarray}
There exists a symmetric two-sided array $q_0:G\to\Hh_0$
into a direct sum of copies of the left regular representation
of $G$ such that $B_R^{q_0}\in\I_\infty$ for every $R\geq0$.
\end{proposition}

\noindent As a first application, we recover the relative solidity
dichotomy for group von Neumann algebras contained in
\cite[Corollary~B]{CTY}.

\begin{corollary}\label{cor:rh-solidity-five}
Let $G$ be a finitely generated group hyperbolic relative to a
nonempty finite family $\Hh=\{H_1,\ldots,H_m\}$ of exact subgroups.
Let $\alpha:G\curvearrowright(B,\tau_B)$ be a trace-preserving
action on a finite amenable von Neumann algebra with separable
predual and assume that $B\rtimes_{\alpha,r}G$ is locally reflexive.
Let $M=B\rtimes_\alpha G$ and let $0\neq p\in M$ be a projection.
If $A\subset pMp$ is a diffuse von Neumann subalgebra such that
$A'\cap pMp$ is nonamenable, then $A\prec_M B\rtimes H_i$
for some $1\leq i\leq m$.
\end{corollary}

\begin{proof}
By \cite[Corollary~3]{OzRel}, $G$ is exact. Thus the conclusion
follows directly from Corollary~\ref{cor:solidity} in combination
with Propositions~\ref{prop:geometry} and~\ref{prop:oyakawa},
observing that the family $\mathcal L$ is countable and consists
of conjugates of peripheral subgroups, and that
$B\subset B\rtimes H_i$ for every $1\leq i\leq m$.
\end{proof}

\begin{corollary}\label{cor:rh-inner-five}
Let $G$ be a finitely generated group hyperbolic relative to a
nonempty finite family $\Hh=\{H_1,\ldots,H_m\}$ of exact subgroups.
Let $\Lambda$ be a nonamenable countable group admitting an
atomless conjugation-invariant mean and let
$\theta:\vN(\Lambda)\to p\vN(G)p$ be a normal $*$-embedding
with $p=\theta(1)$. Then
$\theta(\vN(\Lambda))\prec_{\vN(G)}\vN(H_i)$ for some
$1\leq i\leq m$.
\end{corollary}

\begin{proof}
As in the preceding proof, the conclusion follows directly from
Corollary~\ref{cor:innerarraylocalization} in combination with
Propositions~\ref{prop:geometry} and~\ref{prop:oyakawa}.
\end{proof}

\noindent In \cite[Remark following Theorem~3.14]{CTY} the authors
raised the problem of finding a direct geometric construction of
weakly-$\ell^2$ arrays on relatively hyperbolic groups that are
proper relative to their peripheral subgroups. Combining the two
arrays constructed above, we obtain such a construction without
any exactness assumption on the peripheral subgroups.

\begin{theorem}\label{thm:relative-array}
Let $G$ be a finitely generated group hyperbolic relative to a
nonempty finite family $\Hh=\{H_1,\ldots,H_m\}$ of subgroups.
Let $r_{\F}$ be the array of
Corollary~\ref{cor:hyperembedded-local-array} and let $q_0$ be
the array of Proposition~\ref{prop:oyakawa}. Then the map
\begin{equation}\label{eq:final-relative-array}
 q(g)=q_0(g)\oplus r_{\F}(g),\qquad g\in G,
\end{equation}
is a symmetric two-sided array into a direct sum of copies of
the left regular representation of $G$ which is proper relative
to $\Hh$. More precisely, for every $R\geq0$ there exists a
finite subset $F_R\subset G$ such that
\begin{equation}\label{eq:peripheral-ball-cover}
 B_R^q\subset\bigcup_{i=1}^m F_RH_iF_R.
\end{equation}
\end{theorem}

\begin{proof}
The conclusion follows directly from
Corollary~\ref{cor:array-upgrade} in combination with
Propositions~\ref{prop:geometry} and~\ref{prop:oyakawa},
since $\J$ consists precisely of the subsets of $G$ contained
in finitely many double translates of peripheral subgroups.
\end{proof}

\begin{remark}
When the peripheral family is empty, $G$ is hyperbolic and
Oyakawa's array $q_0$ is already proper, since the balls of
finite radius in the Cayley graph of $G$ are finite.
\end{remark}

\begingroup
\definecolor{mcgrevision}{RGB}{112,48,160}

\subsection[The ordinal filtration for the mapping class group]{The ordinal filtration for the mapping class group}\label{sec:mcg-filtration-five}

Write $S_g$ for the closed, connected, orientable surface of genus $g$,
and $\operatorname{Mod}(S_g)$ for its orientation-preserving mapping
class group. Throughout this subsection let
$g\geq 3$ and let $G=\operatorname{Mod}(S_g)$.
Let $X=\mathcal C(S_g)$. Its vertices are isotopy classes of essential
simple closed curves, with disjointness giving adjacency. We identify $X$ with its vertex set endowed with the graph metric $d_X$.
Recall that $X$ is connected and that every finite collection of
pairwise disjoint curves spans a simplex in the curve complex
\cite[Introduction and \S1]{Bow}.

Let $\Gamma\leqslant G$ be an arbitrary subgroup and fix $o\in X$.
For $c\in X$ and a scalar $R\geq0$ we let
$E_R(c)=\{h\in\Gamma\,|\,d_X(c,hc)\leq R\}$ and write $E_R=E_R(o)$.
Also, let $\Sigma_c=\Stab_G(c)$ and denote by $\Sigma_c^\Gamma=\Gamma\cap\Sigma_c$.
Notice that $E_0=\Sigma_o^\Gamma$. Our goal is to include all the
sets $E_R$ in the ideal $\I_\infty$ of a separating filtration of
$\Gamma$ while ensuring that each $\Lambda_{\alpha,T}$ has a
finite-index subgroup which is contained in some $\Sigma_c^\Gamma$.
We use the $\omega$-stability of the curve graph to construct
the filtration and acylindricity to locate its stabilizers.

Let $\mathcal A_X$ be the Boolean algebra of subsets of $\Gamma$
generated by the singletons and the sets $sE_Rt^{-1}$, where
$s,t\in\Gamma$ and $R\in \mathbb Z_{\geq 0}$.  It suffices to take
integer radii since $E_R=E_{\lfloor R\rfloor}$.
Let $K_X$ be the Stone space of $\mathcal A_X$. A point $\omega$
in  $K_X$ is an ultrafilter on $\mathcal A_X$, or equivalently a
Boolean homomorphism from $\mathcal A_X$ to $\{0,1\}$. We write
$T\in\omega$ if $\omega(T)=1$ and let $[T]=\{\omega\in K_X\,|\,T\in\omega\}$.
The Boolean identities are closed conditions in
$\{0,1\}^{\mathcal A_X}$. Thus $K_X$ is compact and metrizable,
since $\mathcal A_X$ is countable. The sets $[T]$ form a clopen
basis and every clopen set is of this form, by compactness.

We identify $h\in\Gamma$ with the principal ultrafilter consisting
of all sets in $\mathcal A_X$ which contain $h$. Thus $[T]\cap\Gamma=T$.
In particular, $\Gamma$ is dense in $K_X$ and its elements are
precisely the isolated points, since $[\{h\}]=\{h\}$.
The action of $\Gamma\times\Gamma$ on $\Gamma$ extends to an action
by homeomorphisms on $K_X$ determined by $(s,t)\cdot [T]=[sTt^{-1}]$.

Let $K_X^{(0)}=K_X$. Having defined $K_X^{(\alpha)}$, let
$K_X^{(\alpha+1)}$ be the closed set obtained by removing all the
isolated points of $K_X^{(\alpha)}$. At a nonzero limit ordinal
$\lambda$, let $K_X^{(\lambda)}=\bigcap_{\beta<\lambda}K_X^{(\beta)}$.
These are the Cantor--Bendixson derivatives of $K_X$. The following result relies heavily on the prior works of Disarlo, Koberda and de la Nuez Gonz\'alez
\cite[v4]{DKN} and Aramoyona and Leininger \cite{AL}.

\color{black}
\begin{proposition}\label{prop:mcg-ordinal-five}
For every subgroup $\Gamma\leqslant\operatorname{Mod}(S_g)$ and every base
vertex $o$ of $X$, the Stone space $K_X$ for the action of $\Gamma$
is countable. Let $\kappa$ be the least ordinal such that $K_X^{(\kappa)}=\varnothing$.
For each $\alpha<\kappa$, consder the collection of subsets
\begin{equation*}
 \F_\alpha=\{T\in\mathcal A_X\,|\,
       T\subseteq E_R\text{ for some }R\geq0,\ 
       |[T]\cap K_X^{(\alpha)}|=1\}.\end{equation*}
Then $\kappa$ and all the families $\F_\alpha$ are countable,
$(\F_\alpha)_{\alpha<\kappa}$ is a separating filtration in the sense
of Definition~\ref{def:filtration}, and
$\I_\infty=\{S\subseteq\Gamma\,|\,S\subseteq E_R\text{ for some }R\geq0\}$.
Moreover, if $0<\alpha<\kappa$, $T\in\F_\alpha$ and
$[T]\cap K_X^{(\alpha)}=\{\omega\}$, then
$T\notin\I_{<\alpha}$ and
$K_{\alpha,T}=\Stab_{\Gamma\times\Gamma}(\omega)$.
\end{proposition}

\begin{proof}
First we show that $K_X$ is countable.  
Here we use the following consequence
of $\omega$-stability. Consider formulas in a fixed finite tuple of variables
$\bar v=(v_1,\ldots,v_m)$, using only equality, adjacency and parameters
from $X$. A complete $m$-type over $X$ assigns a truth value to each
such formula in such a way that every finite collection of these
assignments is realized by a single tuple in $X^m$. The tuple may
depend on the finite collection. By the $\omega$-stability theorem from
\cite[v4, Theorem~1.5 and Definitions~2.8 and~2.13]{DKN},
there are only countably many such types for each $m$, since $X$
is countable.

Next we explain why a fixed number of variables suffices to describe
all the generators of $\mathcal A_X$. Using 
\cite[Theorem~1.1]{AL}, the curve complex admits an increasing
exhaustion by finite rigid sets $Y_1\subseteq Y_2\subseteq\cdots$,
each with trivial pointwise stabilizer in the extended mapping class
group $\operatorname{Mod}^{\pm}(S_g)$, which also allows
orientation-reversing homeomorphisms. In particular, an assignment of distinct
vertices of $X$ to the vertices of $Y_j$ preserving adjacency and
nonadjacency is the restriction of an element of
$\operatorname{Mod}^{\pm}(S_g)$. Indeed, it gives an injective
simplicial map, since pairwise disjoint curves span a simplex, and
rigidity applies. See also \cite[v4, Observation~4.11 and
Theorem~4.14(1)]{DKN} for this formulation in the language of graphs.

Let $\delta=(d_1,\ldots,d_m)$ enumerate the vertices of $Y_1$.
The map $h\mapsto h\delta$ is injective on $\Gamma$. For $b\in X$,
choose $j$ with $b\in Y_j$. Let $\varphi_b(\bar v,z)$ express that
the assignment $d_i\mapsto v_i$, $b\mapsto z$ extends to a copy of
the graph on $Y_j$ in $X$. This is a first-order formula. Indeed,
one quantifies over the images of the remaining vertices and
prescribes distinctness, adjacency and nonadjacency for all pairs.
If $b=d_i$, one also requires $z=v_i$. For $h\in\Gamma$ we have
$\varphi_b(h\delta,z)$ if and only if $z=hb$. To see this, any such
copy is induced by a mapping class $f\in\operatorname{Mod}^{\pm}(S_g)$.
As $h^{-1}f$ fixes $Y_1$ pointwise, we have $f=h$. The converse
follows by taking the copy $hY_j$.

For $s,t,h\in\Gamma$ we now have
\begin{equation*}
 h\in sE_Rt^{-1}
 \ \Longleftrightarrow\ d_X(so,hto)\leq R\ \Longleftrightarrow\
 X\models\exists z\,\bigl(\varphi_{to}(h\delta,z)
                    \wedge d_X(so,z)\leq R\bigr).
\end{equation*}
For fixed $R$, the last distance condition asserts the
existence of a path of length at most $R$, allowing length zero.
Also, membership in $\{h_0\}$ is expressed by $\bar v=h_0\delta$.
Taking Boolean combinations, for every $T\in\mathcal A_X$ we can
therefore choose a formula $\psi_T(\bar v)$ over $X$ such that
$h\in T$ if and only if $X\models\psi_T(h\delta)$. In particular,
we do not need $\Gamma$ itself to be definable in $X$.

Fix $\omega\in K_X$ and enumerate $\mathcal A_X$ as $(T_j)_{j\geq1}$,
allowing repetitions. For each $n$, choose $h_n\in\Gamma$ such that
$h_n\in T_j$ if and only if $T_j\in\omega$ for every $j\leq n$.
Indeed, the intersection of the corresponding $T_j$'s or their
complements belongs to $\omega$ and hence is nonempty.
There are only countably many formulas over $X$. Passing to a
diagonal subsequence, we may assume that the truth value of each
formula at $h_n\delta$ is eventually constant. These eventual values
give a complete $m$-type over $X$, since any finite list is realized
by $h_n\delta$ for all sufficiently large $n$. Its value on $\psi_T$
recovers whether $T\in\omega$. Thus distinct ultrafilters give
distinct types, which shows that $K_X$ is countable.

\medskip
Next we prove the separable filtration axioms. To simplify the writting let $K=K_X$. Every closed subset $\emptyset\neq C\subset K$ has an
isolated point. Indeed, otherwise, enumerating the points of $C$
as $(\omega_n)_n$, we could inductively pick decreasing,
relatively clopen subsets $\emptyset\neq C_n\subset C$ with $\omega_n\notin C_n$.
This contradicts compactness. Thus each nonempty derivative loses
at least one point at the next stage. As $K$ is countable, the
first empty derivative occurs at a countable ordinal $\kappa$.

Clearly $\F_0$ consists of the singletons, and each $\F_\alpha$ is
countable. Every homeomorphism of $K$ preserves each derivative.
Moreover, the triangle inequality yields that
$sE_Rt^{-1}\subseteq E_{R+d_X(o,so)+d_X(o,to)}$.
This proves the translation invariance of each $\F_\alpha$.

Next we observe that, for $T\in\mathcal A_X$ with
$T\subset E_R$ for some $R$ and $0<\alpha\leq\kappa$, we have that
\begin{equation}\label{eq:mcg-rank-ideal}
 T\in\I_{<\alpha}\quad\Longleftrightarrow\quad
 [T]\cap K^{(\alpha)}=\varnothing,
\end{equation}
where $\I_{<\kappa}=\I_\infty$. Indeed, if $U\in\F_\beta$ with
$\beta<\alpha$, the unique point of $[U]\cap K^{(\beta)}$ is
isolated in $K^{(\beta)}$. Hence $[U]$ misses $K^{(\beta+1)}$
and therefore $K^{(\alpha)}$. The same holds for the clopen set
associated with any member of $\mathcal A_X$ contained in a finite
union of such $U$'s.

Conversely, suppose $[T]\cap K^{(\alpha)}=\varnothing$.
For every $\omega\in[T]$ there is a unique $\beta<\alpha$ such that
$\omega\in K^{(\beta)}\setminus K^{(\beta+1)}$, since no point is
first removed at a limit ordinal. As $\omega$ is isolated in
$K^{(\beta)}$, choose a clopen neighborhood $[U_\omega]\subseteq[T]$
with $[U_\omega]\cap K^{(\beta)}=\{\omega\}$. Then $U_\omega\in\F_\beta$,
since $U_\omega\subseteq T\subseteq E_R$. Compactness of $[T]$
gives a finite subcover, proving \eqref{eq:mcg-rank-ideal}.
In particular, when $\alpha$ is a limit ordinal and $T\ne\varnothing$,
the largest of the finitely many indices in this cover is still $<\alpha$. Thus $T$ already belongs to a single
earlier ideal $\I_\beta$.

Let $T,U\in\F_\alpha$ with $\alpha>0$. If the points isolated by
$[T]$ and $[U]$ in $K^{(\alpha)}$ are distinct, then
$[T\cap U]$ misses $K^{(\alpha)}$. If they coincide, then
$[T\triangle U]$ misses $K^{(\alpha)}$. By \eqref{eq:mcg-rank-ideal}
this gives (F3), and also $T\notin\I_{<\alpha}$. For instance, at
level one each of $[T]$ and $[U]$ contains exactly one nonprincipal
point. Accordingly, $T\cap U$ is finite if these points are distinct,
and $T\triangle U$ is finite if they coincide.

Taking $\alpha=\kappa$ in \eqref{eq:mcg-rank-ideal} shows that every
$E_R$ belongs to $\I_\infty$. Conversely, a finite union of
generators is contained in some $E_R$, which shows the asserted
description of $\I_\infty$.

Finally, if $[T]\cap K^{(\alpha)}=\{\omega\}$, then
$[sTt^{-1}]\cap K^{(\alpha)}=\{(s,t)\omega\}$.
Applying \eqref{eq:mcg-rank-ideal} to $sTt^{-1}\triangle T$ it shows
that this set belongs to $\I_{<\alpha}$ precisely when
$(s,t)\omega=\omega$. This gives the desired formula for $K_{\alpha,T}$.
\end{proof}

\noindent We next locate the subgroups $\Lambda_{\alpha,T}$.
By \cite[Theorem~1.3]{Bow}, the action of $G$
on $X$ is acylindrical. More precisely, for every $r\geq0$ there
exist $L(r)>0$ and $N(r)\in\N$ such that, whenever
$d_X(x,y)\geq L(r)$, at most $N(r)$ elements of $G$ move both
$x$ and $y$ by at most $r$. The same constants work for every
subgroup $\Gamma\leqslant G$.

\begin{proposition}\label{prop:mcg-stabilizer-five}
Let $\Gamma\leqslant \operatorname{Mod}(S_g)$, $o\in X$ and $R\geq0$.
Let $\omega\in[E_R]$ be nonprincipal and let
$H=\pr_1\Stab_{\Gamma\times\Gamma}(\omega)$. Then
$d_X(o,so)<L(2R)$ for all $s\in H$. Moreover, there exists $d\in X$
such that $[H:H\cap\Sigma_d^\Gamma]<\infty$.
If $\Gamma o$ is unbounded, there exist $b_i\in\Gamma$, $i\geq1$,
such that $b_iHb_i^{-1}\cap b_jHb_j^{-1}$ is finite whenever $i\ne j$.
These conclusions hold for every $\Lambda_{\alpha,T}$ of
Proposition~\ref{prop:mcg-ordinal-five}, with $R$ chosen so that
$T\subseteq E_R$.
\end{proposition}

\begin{proof}
Let $s\in H$ and choose $t\in\Gamma$ such that $(s,t)\omega=\omega$.
Since $E_R\in\omega$, we also have $sE_Rt^{-1}\in\omega$. Thus
$V=E_R\cap sE_Rt^{-1}$ belongs to $\omega$ and is infinite, since
an ultrafilter containing a finite set must contain a singleton.
For every $h\in V$ we have $d_X(o,ho)\leq R$ and $d_X(so,hto)\leq R$.
Fix $h_0\in V$. Then for every $h\in V$ we have
\begin{align*}
 d_X(o,hh_0^{-1}o)
 &\leq d_X(o,ho)+d_X(h_0o,o)\leq 2R,\\
 d_X(so,hh_0^{-1}so)
 &\leq d_X(so,hto)+d_X(h_0to,so)\leq 2R.
\end{align*}
Since the elements $hh_0^{-1}$ are distinct as $h$ varies in $V$,
acylindricity gives $d_X(o,so)<L(2R)$. In particular, the bound
is independent of $s$ and of the choice of $t$.

If $H$ is finite, then $[H:H\cap\Sigma_d^\Gamma]<\infty$ for
every $d\in X$. Suppose $H$ is infinite.
Using \cite[Proposition~4.6]{MMcurve}, every
pseudo-Anosov mapping class has unbounded orbits on $X$. Thus $H$
contains no pseudo-Anosov element. Then by
\cite[Introduction, Theorem~1, and Theorem~6.3]{Ivanov}, every
infinite irreducible subgroup of $G$ contains such an element.
Consequently, $H$ preserves a nonempty multicurve, i.e., a finite
collection of pairwise disjoint curves. For any component $d$ of
this multicurve we have $[H:H\cap\Sigma_d^\Gamma]=|Hd|<\infty$.

Assume next that $\Gamma o$ is unbounded and let $D=L(2R)$.
Inductively we choose $b_i\in\Gamma$ so that
$d_X(b_io,b_jo)\geq L(D)$ for $i\ne j$. This is possible since a
finite union of balls of fixed radius is bounded. Every element of
$b_iHb_i^{-1}\cap b_jHb_j^{-1}$ moves both $b_io$ and $b_jo$ by at
most $D$. Thus this intersection has at most $N(D)$ elements.

Finally, if $T\in\F_\alpha$ with $\alpha>0$ and $T\subseteq E_R$,
the unique point of $[T]\cap K_X^{(\alpha)}$ belongs to $[E_R]$
and is nonprincipal, since all principal points are isolated in $K_X$.
Proposition~\ref{prop:mcg-ordinal-five} identifies $\Lambda_{\alpha,T}$
with the first projection of its stabilizer.
\end{proof}

\begin{corollary}\label{cor:mcg-escape-five}
Let $\Gamma\leqslant\operatorname{Mod}(S_g)$, $g\geq3$, and let
$\Gamma\curvearrowright(B,\tau_B)$ be a trace-preserving action on
a finite von Neumann algebra with separable predual.
Let $M=B\rtimes\Gamma$, let $p\in M$ be a nonzero projection and
let $P\subset pMp$ be a von Neumann subalgebra. If
$P\nprec_M B\rtimes\Sigma_d^\Gamma$ for every $d\in X$, then there
exist unitaries $a_n\in P$ such that
\[
 \lim_{n\to\infty}\|p_{E_R(c)}(\widehat{x a_n y})\|_2=0
 \qquad\text{for all }x,y\in M,\ c\in X\text{ and }R\geq0.
\]
\end{corollary}

\begin{proof}
Since $B\subseteq B\rtimes\Sigma_d^\Gamma$, we have $P\nprec_M B$.
In particular, $P$ is diffuse, since a minimal projection $e\in P$
would give $ePe=\C e\prec_M B$. Moreover, for every
$\Lambda\in\mathcal L$, Proposition~\ref{prop:mcg-stabilizer-five}
gives $d\in X$ such that $[\Lambda:\Lambda\cap\Sigma_d^\Gamma]<\infty$.
Thus Lemma~\ref{lem:finite-index-intertwining} and the hypothesis give
$P\nprec_M B\rtimes\Lambda$ for every $\Lambda\in\mathcal L$.
By Proposition~\ref{prop:mcg-ordinal-five}, $\mathcal L$ is countable
and $E_n(o)\in\I_\infty$ for every $n\geq1$. Thus
Theorem~\ref{thm:concentration} gives
$\inf_{a\in\mathscr U(P)}\|p_{E_n(o)}\widehat a\|_2=0$.
Choose $a_n\in\mathscr U(P)$ so that
$\|p_{E_n(o)}\widehat{a_n}\|_2<1/n$. Since the sets $E_n(o)$ are
increasing, $\|p_{E_L(o)}\widehat{a_n}\|_2\to0$ for every fixed $L\geq0$.

Let $x=bu_s$ and $y=b'u_t$, with $b,b'\in B$ and $s,t\in\Gamma$.
Multiplication by $x$ and $y$ sends the Fourier summand indexed by
$h$ into the one indexed by $sht$. Moreover, by the triangle inequality,
$s^{-1}E_R(c)t^{-1}\subseteq E_L(o)$, where
$L=R+2d_X(o,c)+d_X(o,so)+d_X(o,to)$. Consequently,
\begin{equation*}
 \|p_{E_R(c)}(\widehat{x a_n y})\|_2
 \leq \|b\|_\infty\|b'\|_\infty
       \|p_{s^{-1}E_R(c)t^{-1}}\widehat{a_n}\|_2\leq \|b\|_\infty\|b'\|_\infty
       \|p_{E_L(o)}\widehat{a_n}\|_2\to0.
\end{equation*}
The conclusion follows for Fourier polynomials by linearity.
Finally, given $x,y\in M$, approximate first $x$ and then $y$ in
$\|\cdot\|_2$ by Fourier polynomials $x_0$ and $y_0$, respectively.
Since $\|a_n\|_\infty=1$, the error is bounded uniformly in $n$ by
$\|x-x_0\|_2\|y\|_\infty+\|x_0\|_\infty\|y-y_0\|_2$.
This proves the assertion.
\end{proof}

\subsection{An array from pairs of vertices on tight geodesics}\label{sec:mcg-array-five}

The preceding subsection places the displacement
balls $E_D(o)$ in the ideal $\I_\infty$. We now construct a symmetric
two-sided array $q_{\mathcal C}$ such that every ball of $q_{\mathcal C}$
is contained in some $E_D(o)$. We first give the construction for a
hyperbolic graph and then verify its hypotheses for the curve graph.

Let $X$ be a connected, countable hyperbolic graph with its vertex metric.
Let $\Gamma$ act by graph automorphisms. For $x,y\in X$, let $\mathcal L(x,y)$ be a nonempty family of geodesics
from $x$ to $y$, parametrized by integer distance from $x$. Assume that
$s\mathcal L(x,y)=\mathcal L(sx,sy)$ for every $s\in\Gamma$.
Let $V(x,y;r)$ be the set of vertices on all geodesics in
$\mathcal L(x',y')$ with $x'\in B(x,r)$ and $y'\in B(y,r)$.

We use two geometric estimates. First, by
\cite[Lemma~2.1]{Bow}, there is a constant $k_0$ depending only on
the hyperbolicity constant of $X$ with the following property.
If the corresponding endpoints of two geodesics are at distance at most
$r$, then each vertex of the first geodesic at distance at least $r$
from both its endpoints lies within $k_0$ of the second geodesic.
Second, we assume that for this $k_0$ there are constants $P\geq1$
and $k_1\geq0$ such that for all $x,y\in X$ and integers $r\geq0$,
\begin{equation}\label{mcg5:slices}
 |B(c,k_0)\cap V(x,y;r)|\leq P
 \qquad\text{if }c\in V(x,y;0)\text{ and }d(c,\{x,y\})\geq r+k_1 .
\end{equation}
This is the tight-geodesic estimate of \cite[Theorem~1.2]{Bow}
in the case of the curve graph. For the representation, we assume
that $\Stab_\Gamma(a)\cap\Stab_\Gamma(b)$ is finite whenever
$d(a,b)\geq L_0$, for some $L_0\geq0$.

Our use of \eqref{mcg5:slices} is related to Kida's proof of
property~A for the curve graph \cite[Theorem~2.9 and
Lemmas~2.10--2.11]{Kida}. We use the averaging argument of
Kaimanovich \cite[Lemma~1.35]{KaimanovichBoundary} in the form used
by Ozawa \cite[Lemma~8]{OzRel}. Here both endpoints are vertices and
are allowed to vary. By recording two vertices at a prescribed distance
on the same geodesic, we obtain coordinates whose stabilizers are finite.

\color{black}
\begin{proposition}\label{mcg5:array}
Under the above hypotheses, for every $o\in X$
there exist a real permutation representation $\pi$ of $\Gamma$,
isometrically contained in a countable direct sum of copies of its
real left regular representation, and a map
$q:\Gamma\to\mathcal H_\pi$ satisfying
\begin{align}
 q(h)&=\pi(h)q(h^{-1}),&
 \sup_{h\in\Gamma}\|q(sht)-\pi(s)q(h)\|&<\infty
 \quad(s,t\in\Gamma),\label{mcg5:arraydef}\\
 \sup_{d(o,ho)\le R}\|q(h)\|&<\infty\quad(0\le R<\infty),&
 \inf_{d(o,ho)\ge R}\|q(h)\|&\xrightarrow[R\to\infty]{}\infty .
 \label{mcg5:proper}
\end{align}
We use the convention $\inf\varnothing=+\infty$.
\end{proposition}

\begin{proof}

Let $n_0$ be a power of two with $4n_0\geq L_0$ and
$4n_0>k_0+k_1+2$. Consider the following sets
\[
 \mathcal D=\{2^j n_0\,|\,j\in\mathbb Z_{\geq0}\},
 \qquad Y_n=\{(a,b)\in X^2\,|\,d(a,b)=4n\},
 \text { for all } n\in\mathcal D.
\]
Fix $n\in\mathcal D$ and $x,y\in X$ with $d(x,y)\geq40n$.
For every integer $0\leq r\leq3n$, consider the set
\[
 S_r=S_{n,r}(x,y)=\{(\gamma(10n),\gamma(14n))\,|\,
 x'\in B(x,r),\ y'\in B(y,r),\ \gamma\in\mathcal L(x',y')\}.
\]
Both positions are measured from $x'$. Since
$d(x',y')\geq40n-2r\geq34n$, we have
\[
 d(\gamma(10n),\gamma(14n))=4n,\qquad
 d(\gamma(j),\{x',y'\})\geq10n\geq r,
 \text{ for }j=10n,14n.
\]
Moreover, for $0\leq r\leq r'\leq3n$ and $s\in\Gamma$, we have 
\[
 \varnothing\ne S_r\subseteq S_{r'}\subseteq Y_n \, \text{ and }\, 
 sS_{n,r}(x,y)=S_{n,r}(sx,sy).
\]

\color{black}
We claim that $|S_r|\leq C_0 n^2$ for a constant independent of
$x,y,r,n$.
Fix $\gamma_0\in\mathcal L(x,y)$. For $j=10n,14n$ and $a=\gamma(j)$,
the fellow-traveling estimate gives $c=\gamma_0(i)$ such that
$d(a,c)\leq k_0$. Thus
\begin{align*}
 |i-j|&=|d(x,c)-d(x',a)|\leq d(x,x')+d(a,c)\leq3n+k_0,\\
 d(x,c)&\geq7n-k_0\geq3n+k_1,\qquad
 d(c,y)\geq40n-(17n+k_0)\geq3n+k_1 .
\end{align*}
Consequently, by \eqref{mcg5:slices}, for each $j$ the number of
possible values of $\gamma(j)$ is at most
\[
 \sum_{|i-j|\leq3n+k_0}
 \big|B(\gamma_0(i),k_0)\cap V(x,y;3n)\big|
 \leq P(6n+2k_0+1).
\]
Applying this to both coordinates, we get
\[
 |S_r|\leq P^2(6n+2k_0+1)^2\leq C_0n^2.
\]

For every nonempty finite set $S\subseteq Y_n$, we denote by  $\operatorname{unif}(S)=\frac1{|S|}\sum_{v\in S}\delta_v$. Then consider
 
\[m_n(x,y)=\frac1n\sum_{r=n}^{2n-1}\operatorname{unif}(S_{n,r}(x,y)).
\]

Let $k\in \mathbb Z_{\geq 0}$ and suppose that
\[
 \max\{d(x,\bar x),d(y,\bar y)\}\leq k\leq \frac{n}{2},\qquad
 \min\{d(x,y),d(\bar x,\bar y)\}\geq40n,
\]
where $\bar x,\bar y\in X$. Let $\bar S_r=S_{n,r}(\bar x,\bar y)$.
Since enlarging the endpoint balls leaves the initial vertex $x'$
of each given geodesic unchanged, for $n\leq r<2n$ we have
\[
 S_{r-k}\subseteq S_r\cap\bar S_r
 \subseteq S_r\cup\bar S_r\subseteq S_{r+k}.
\]
Hence, using $1-u\leq-\log u$ for $0<u\leq1$, we obtain
\begin{align*}
 \|\operatorname{unif}(S_r)-\operatorname{unif}(\bar S_r)\|_1
 =2\left(1-\frac{|S_r\cap\bar S_r|}{\max\{|S_r|,|\bar S_r|\}}\right)\leq 2\left(1-\frac{|S_{r-k}|}{|S_{r+k}|}\right)
 \leq 2\big(\log|S_{r+k}|-\log|S_{r-k}|\big).
\end{align*}
Averaging over $r$ and using $1\leq|S_j|\leq C_0n^2$, we get
\color{black}
\begin{align}
 \|m_n(x,y)-m_n(\bar x,\bar y)\|_1
 &\leq\frac2n\sum_{r=n}^{2n-1}
    \big(\log|S_{r+k}|-\log|S_{r-k}|\big)\notag{=\frac2n\left(
    \sum_{j=2n-k}^{2n+k-1}\log|S_j|
    -\sum_{j=n-k}^{n+k-1}\log|S_j|\right)}\notag\\
 &\leq\frac{4k}{n}\log(C_0 n^2).\label{mcg5:variation}
\end{align}
For $t\geq0$ and $x,y\in X$, consider the following 
\[
 \chi_n(t)=
 \begin{cases}
  0,&0\leq t\leq40n,\\[2pt]
  \dfrac{t-40n}{10n},&40n<t<50n,\\[4pt]
  1,&t\geq50n,
 \end{cases}
 \qquad
 f_n(x,y)=
 \begin{cases}
  0,&d(x,y)<40n,\\[2pt]
  \chi_n(d(x,y))\sqrt{m_n(x,y)},&d(x,y)\geq40n.
 \end{cases}
\]
Here the square root is taken coordinatewise, so
$f_n(x,y)\in\ell^2_\R(Y_n)$ and $\|f_n(x,y)\|_2=\chi_n(d(x,y))$.

Let $D=d(x,y)$ and $\bar D=d(\bar x,\bar y)$. Whenever
$\max\{d(x,\bar x),d(y,\bar y)\}\leq k\leq n/2$, we have
\[
 |\chi_n(D)-\chi_n(\bar D)|
 \leq\frac{|D-\bar D|}{10n}\leq\frac{k}{5n}.
\]
If $\min\{D,\bar D\}\geq40n$, then by \eqref{mcg5:variation} and
$\|\sqrt\mu-\sqrt\nu\|_2^2\leq\|\mu-\nu\|_1$ we get
\begin{align*}
 \|f_n(x,y)-f_n(\bar x,\bar y)\|_2
 \leq|\chi_n(D)-\chi_n(\bar D)|
       +\|\sqrt{m_n(x,y)}-\sqrt{m_n(\bar x,\bar y)}\|_2\leq\frac{k}{5n}+\left(\frac{4k}{n}\log(C_0n^2)\right)^{1/2}.
\end{align*}
If $\min\{D,\bar D\}<40n$, then
\[
 \|f_n(x,y)-f_n(\bar x,\bar y)\|_2
 =|\chi_n(D)-\chi_n(\bar D)|\leq\frac{k}{5n}.
\]
Thus in either case
\begin{equation}\label{mcg5:summable}
 \|f_n(x,y)-f_n(\bar x,\bar y)\|_2^2
 \le 2\Big(\frac{k}{5n}\Big)^2+\frac{8k}{n}\log(C_0n^2).
\end{equation}

For the diagonal action of $\Gamma$ on $Y_n$, let
\[
 \pi_n(s)\delta_{(a,b)}=\delta_{(sa,sb)},\qquad
 \pi=\bigoplus_{n\in\mathcal D}\pi_n,\qquad
 F(x,y)=\bigoplus_{n\in\mathcal D}f_n(x,y).
\]
Since $f_n(x,y)=0$ for $40n\geq d(x,y)$, the sum defining $F(x,y)$
is finite. By equivariance of the sets $S_{n,r}$,
\[
 f_n(sx,sy)=\pi_n(s)f_n(x,y),\qquad F(sx,sy)=\pi(s)F(x,y).
\]
For each integer $k\geq0$, whenever $\max\{d(x,\bar x),d(y,\bar y)\}
\leq k$, by \eqref{mcg5:summable} and $\|f_n(x,y)\|_2\leq1$ we have
\begin{align*}
 \|F(x,y)-F(\bar x,\bar y)\|^2
 \leq 4\,\#\{n\in\mathcal D\,|\,n<2k\}\quad+\sum_{\substack{n\in\mathcal D\\ n\geq2k}}
 \left(2\Big(\frac{k}{5n}\Big)^2+\frac{8k}{n}\log(C_0n^2)\right)
 =:C(k)^2<\infty,
\end{align*}
since $n=2^jn_0$ and $\sum_{j\geq0}(1+j)2^{-j}<\infty$.

For $h\in\Gamma$, let
\[
 q(h)=F(o,ho)+F(ho,o).
\]
By equivariance,
\[
 \pi(h)q(h^{-1})=\pi(h)\big(F(o,h^{-1}o)+F(h^{-1}o,o)\big)
 =F(ho,o)+F(o,ho)=q(h).
\]
For fixed $s,t\in\Gamma$, let $k=\max\{d(o,so),d(o,to)\}$.
Since $d(sho,shto)=d(o,to)$, we get
\begin{align*}
 \|\pi(s)q(h)-q(sht)\|
 &\leq\|F(so,sho)-F(o,shto)\|+\|F(sho,so)-F(shto,o)\|\\
 &\leq 2C(k).
\end{align*}
This proves \eqref{mcg5:arraydef}. Since all coordinates are
nonnegative and $\|F(o,ho)\|=\|F(ho,o)\|$, we have
\[
 \sum_{n\in\mathcal D}\chi_n(d(o,ho))^2
 =\|F(o,ho)\|^2\leq\|q(h)\|^2\leq4\|F(o,ho)\|^2.
\]
Thus, by the definition of $\chi_n$,
\[
 \#\{n\in\mathcal D\,|\,50n\leq d(o,ho)\}
 \ \leq\ \|q(h)\|^2\ \leq\
 4\,\#\{n\in\mathcal D\,|\,40n<d(o,ho)\},
\]
which gives both assertions of \eqref{mcg5:proper}.

Finally, for $(a,b)\in Y_n$ we have $d(a,b)=4n\geq L_0$, so
\[
 J=\Stab_\Gamma(a,b)=\Stab_\Gamma(a)\cap\Stab_\Gamma(b),
 \qquad |J|<\infty.
\]
Identifying the orbit of $(a,b)$ with $\Gamma/J$, we obtain an
equivariant isometry $\ell^2_\R(\Gamma/J)\longrightarrow\ell^2_\R(\Gamma)$ given by $
 \delta_{sJ}\longmapsto |J|^{-1/2}1_{sJ}$.
Taking direct sums proves the representation claim.
\end{proof}

\noindent We now apply the proposition to
$\Gamma\leqslant \operatorname{Mod}(S_g)$, $g\geq3$, acting on
$X=\mathcal C(S_g)$. The graph is hyperbolic by
\cite[Theorem~1.1]{MMcurve}. For $\mathcal L(x,y)$ take all vertex
geodesics obtained by choosing one component at each position of
a Masur--Minsky tight sequence from $x$ to $y$. Such a sequence
exists by \cite[Lemma~4.5]{MMhierarchy}, and any such choice gives
a vertex geodesic by \cite[Definition~4.1]{MMhierarchy}. The family
is equivariant because mapping classes preserve tight sequences.
Bowditch's definition of a tight multigeodesic includes these
sequences \cite[\S1]{Bow}, so his Theorem~1.2 gives
\eqref{mcg5:slices} for this family (at $r=0$ one may also use
his Theorem~1.1). His Theorem~1.3 gives acylindricity. Applied with
displacement zero, it gives the required finiteness of the pointwise
stabilizers of sufficiently distant pairs. Thus the same construction
for the full mapping class group restricts to every subgroup $\Gamma$.

Choose the same base vertex $o$ as in
Subsection~\ref{sec:mcg-filtration-five}, and denote the resulting
array by $q_{\mathcal C}$. Given $R\geq0$, let
$j=\lfloor R^2\rfloor+1$ and let $D(R)=50n_0\,2^{j-1}$. If
$d(o,ho)\geq D(R)$, the first $j$ scales each contribute at least
one to the lower bound for $\|q_{\mathcal C}(h)\|^2$. Hence
$\|q_{\mathcal C}(h)\|^2\geq j>R^2$, and therefore
\begin{equation}\label{eq:mcg-ball-inclusion-five}
 B_R^{q_{\mathcal C}}\subseteq E_{D(R)}(o)\in\I_\infty .
\end{equation}
The last membership follows from Proposition~\ref{prop:mcg-ordinal-five}.
Since $\I_\infty$ is hereditary, this proves that $q_{\mathcal C}$ is
compatible with the ordinal filtration in the sense of
Section~\ref{sec:solidity}. No strong-filtration hypothesis is needed.

\subsection[Relative solidity, products, and primeness]{Relative solidity, products, and primeness}\label{sec:mcg-applications-five}

We now combine the separating filtration of
Proposition~\ref{prop:mcg-ordinal-five} with the array constructed in
Proposition~\ref{mcg5:array}. Recall that $\operatorname{Mod}(S_g)$
is exact by \cite[Theorem~C.5]{Kida}, and hence so is every subgroup
$\Gamma\leqslant\operatorname{Mod}(S_g)$. As before, for $d\in\mathcal C(S_g)$
we let $\Sigma_d^\Gamma=\Stab_\Gamma(d)$.

\begin{theorem}\label{thm:mcg-relative-five}
Let $\Gamma\leqslant\operatorname{Mod}(S_g)$, $g\geq3$, and let
$\alpha:\Gamma\curvearrowright(B,\tau_B)$ be a trace-preserving
action on a finite amenable von Neumann algebra with separable predual.
Let $M=B\rtimes_\alpha\Gamma$ and assume that
$B\rtimes_{\alpha,r}\Gamma$ is locally reflexive.
Let $0\neq p\in M$ be a projection and let $P\subset pMp$ be a
diffuse von Neumann subalgebra. If $P'\cap pMp$ is nonamenable, then $P\prec_M B\rtimes\Sigma_d^\Gamma$ for some $d\in\mathcal C(S_g)$.

\noindent The local reflexivity assumption holds in particular when $B$ is abelian.
\end{theorem}

\begin{proof}
By Proposition~\ref{prop:mcg-ordinal-five} the family $\mathcal L$
is countable, and by \eqref{eq:mcg-ball-inclusion-five} the array
$q_{\mathcal C}$ is compatible with the filtration. Thus
Corollary~\ref{cor:solidity} yields $P\prec_M B\rtimes J$ for some $J\in\mathcal L\cup\{\{e\}\}$. Using Proposition~\ref{prop:mcg-stabilizer-five} one ca find
$d\in\mathcal C(S_g)$ so that
$[J:J\cap\Sigma_d^\Gamma]<\infty$. For finite $J$ any $d$ will work. The conclusion follows from
Lemma~\ref{lem:finite-index-intertwining}.

Finally, if $B$ is abelian, then it is exact as a $C^*$-algebra.
Since $\Gamma$ is exact, $B\rtimes_{\alpha,r}\Gamma$ is exact
and hence locally reflexive \cite[\S5.1 and Theorem~9.3.1]{BO06}.
\end{proof}

\begin{corollary}\label{cor:mcg-inner-five}
Let $\Gamma\leqslant \operatorname{Mod}(S_g)$, $g\geq3$, and let $\Lambda$
be a countable nonamenable group admitting an atomless
conjugation-invariant mean. If
$\theta:\vN(\Lambda)\to p\vN(\Gamma)p$ is a $\ast$-embedding
with $p=\theta(1)$, then $\theta(\vN(\Lambda))\prec_{\vN(\Gamma)}\vN(\Sigma_d^\Gamma)$ for some $d\in\mathcal C(S_g)$.
\end{corollary}

\begin{proof}
By relation \eqref{eq:mcg-ball-inclusion-five} and
Corollary~\ref{cor:innerarraylocalization} we have
$\theta(\vN(\Lambda))\prec_{\vN(\Gamma)}\vN(J)$ for some
$J\in\mathcal L$. The conclusion follows from
Proposition~\ref{prop:mcg-stabilizer-five} and
Lemma~\ref{lem:finite-index-intertwining} as above.
\end{proof}

\noindent We next apply Corollary~\ref{cor:productsolidity} to direct
products of groups from the two classes considered in this section.

\begin{corollary}\label{cor:mixed-products-five}
Let $G=G_1\times\cdots\times G_r$, $r\geq1$, and let
$\widehat G_i=\prod_{j\ne i}G_j$. For every $1\leq i\leq r$, assume
that one of the following holds.
\begin{enumerate}[label=\textup{(\roman*)}]
\item $G_i$ is finitely generated and hyperbolic relative to a nonempty
finite family $\mathcal P_i$ of exact subgroups.
\item $G_i\leqslant \operatorname{Mod}(S_{g_i})$ for some $g_i\geq3$.
In this case let
$\mathcal P_i=\{\Stab_{G_i}(d)\,|\,d\in\mathcal C(S_{g_i})\}$.
\end{enumerate}
Let $\alpha:G\curvearrowright(B,\tau_B)$ be a trace-preserving action
on a finite amenable von Neumann algebra with separable predual.
Let $M=B\rtimes_\alpha G$ and assume that $B\rtimes_{\alpha,r}G$
is locally reflexive. 

\noindent Let $0\neq p\in M$ be a projection and let
$P\subset pMp$ be a diffuse von Neumann subalgebra.
If $P'\cap pMp$ is nonamenable, then $P\prec_M B\rtimes(\widehat G_i\times H)$ for some $1\leq i\leq r$ and $H\in\mathcal P_i$.
\end{corollary}

\begin{proof}
In case \textup{(i)}, $G_i$ is exact by \cite[Corollary~3]{OzRel},
and Propositions~\ref{prop:geometry} and~\ref{prop:oyakawa} give
a separating filtration with countably many targets and a compatible
array. In case \textup{(ii)} the same holds by the proof of
Theorem~\ref{thm:mcg-relative-five}. Thus
Corollary~\ref{cor:productsolidity} gives  \begin{equation}\label{eq:intertwining1}P\prec_M B\rtimes(\widehat G_i\times J)
 \qquad\text{for some }i\text{ and }J\in\mathcal L_i\cup\{\{e\}\}.
\end{equation}
If $J=\{e\}$, we may take any $H\in\mathcal P_i$.
Assume next that $J\in\mathcal L_i$. 

In case \textup{(i)}, by Proposition~\ref{prop:geometry} we have
$J=aHa^{-1}$ for some $a\in G_i$
and $H\in\mathcal P_i$. Thus 
$ u_a^*\big(B\rtimes(\widehat G_i\times J)\big)u_a
 =B\rtimes(\widehat G_i\times H)$ and  the conclusion follows from \eqref{eq:intertwining1} 

In case \textup{(ii)}, by Proposition~\ref{prop:mcg-stabilizer-five}
one can find $H\in\mathcal P_i$ so that $[\widehat G_i\times J:\widehat G_i\times(J\cap H)]
 =[J:J\cap H]<\infty$. Thus the conclusion follows from  \eqref{eq:intertwining1} and
Lemma~\ref{lem:finite-index-intertwining}.
\end{proof}

\medskip

\noindent A $\mathrm{II}_1$ factor is \emph{prime} if it admits no
tensor decomposition into two diffuse factors. In  \cite[Theorem~A and \S5]{CKP} it was established
primeness of ${\rm L}(G)$ for all $G$ that are central quotients of surface pure braid groups and
for mapping class groups in genera at most two under the hypotheses
there. Next we are able to extend this result to all higher genus.

\begin{theorem}\label{thm:mcg-prime-five}
For every $g\ge3$, the factor $\vN(\operatorname{Mod}(S_g))$ is prime.
More generally, if $\Gamma\leqslant\operatorname{Mod}(S_g)$ is
icc and its action on the curve graph
of $S_g$ is nonelementary, then $\vN(\Gamma)$ is prime.
\end{theorem}

\begin{proof}
Recall that the action of $\operatorname{Mod}(S_g)$ on
$X=\mathcal C(S_g)$ is nonelementary and acylindrical
\cite[\S8, example~\textup{(a)}]{Osin}. Moreover, for $g\geq3$,
$\operatorname{Mod}(S_g)$ has no nontrivial finite normal subgroup
\cite[remark following Theorem~1.1]{KidaOE}. Thus it is icc by
\cite[Theorem~8.4]{Osin}. 

Let $\Gamma\leqslant\operatorname{Mod}(S_g)$ be icc and assume that
$\Gamma\curvearrowright X$ is nonelementary. Since the restricted
action is acylindrical, $\Gamma$ is acylindrically hyperbolic and
hence nonamenable \cite[proof of Corollary~7.2]{Osin}.
Thus $M=\vN(\Gamma)$ is a nonamenable $\mathrm{II}_1$ factor.
Assume by contradiction that $M=P\bar\otimes Q$ with $P,Q$ diffuse factors.
We may assume that $P$ is nonamenable. Since $Q'\cap M=P$,
Theorem~\ref{thm:mcg-relative-five} with $B=\mathbb C$ gives
\begin{equation}\label{eq:intertwining2}
 Q\prec_M\vN(\Sigma_d^\Gamma)
 \qquad\text{for some }d\in X.
\end{equation}

Let $L_0$ be as in Subsection~\ref{sec:mcg-array-five}. Since
$\Gamma d$ is unbounded, we can choose $b_i\in\Gamma$, $i\geq1$,
inductively so that
$d_X(d,b_{i+1}d)>d_X(d,b_i d)+L_0$. For $i<j$ we then have
$d_X(b_i d,b_j d)\geq d_X(d,b_j d)-d_X(d,b_i d)>L_0$.
Thus, using \cite[Theorem~1.3]{Bow}, we have
\begin{equation}\label{eq:intersection1}
 \big|b_i\Sigma_d^\Gamma b_i^{-1}\cap b_j\Sigma_d^\Gamma b_j^{-1}\big|
 =\big|\Stab_\Gamma(b_i d)\cap\Stab_\Gamma(b_j d)\big|<\infty.
\end{equation}
Also note $Q$ is regular in $M$. Hence using \eqref{eq:intertwining2}, \eqref{eq:intersection1} and Lemma~\ref{lem:mcg-regular-five} with $G_0=\{e\}$ and
$G_1=\Gamma$, we obtain $Q\prec_M\mathbb C$, contradicting $Q$ is diffuse.
\end{proof}

\noindent The choice of the conjugates in the proof of
Theorem~\ref{thm:mcg-prime-five} is important. In the full mapping
class group, infinitely many distinct conjugates of a curve stabilizer
can have infinite common intersection. Indeed, choose curves $a,b$
with geometric intersection number $i(a,b)=1$ and an essential curve
$c$ disjoint from both. Let $d_n=T_a^n b$, $n\geq1$. By
\cite[Proposition~3.2]{FM}
we have $i(d_n,d_m)=i(T_a^{n-m}b,b)=|n-m|$. Hence, for $n\ne m$, $T_{d_n}\in\Sigma_{d_n}\setminus\Sigma_{d_m}$.
On the other hand, we have that $\Sigma_{d_n}=T_a^n\Sigma_bT_a^{-n}$ and $
 \langle T_c\rangle\leqslant\bigcap_{n\geq1}\Sigma_{d_n}$.

\medskip
\noindent The same argument, using almost malnormality of the
peripheral subgroups, recovers the primeness conclusion of
\cite[Corollary~4.6]{CTY} in the icc case.

\begin{corollary}\label{cor:rh-prime-five}
Let $G$ be a finitely generated non-elementary icc group hyperbolic
relative to a nonempty finite family of proper exact subgroups.
Then $\vN(G)$ is prime.
\end{corollary}

\begin{proof}
The group $G$ is acylindrically hyperbolic and hence nonamenable
\cite[beginning of \S8 and proof of Corollary~7.2]{Osin}. Suppose that $M=\vN(G)=P\bar\otimes Q$
with $P,Q$ diffuse factors. As above, we may assume that $P$ is
nonamenable, and $Q$ is regular in $M$.
Since $Q'\cap M=P$, Corollary~\ref{cor:rh-solidity-five} with
$B=\mathbb C$ gives $Q\prec_M\vN(H)$ for some peripheral subgroup $H$.

By \cite[Theorem~1.4(2)]{OsinRelative} we have $|H\cap gHg^{-1}|<\infty$
for every $g\in G\setminus H$. Since $H$ is proper and $G$ is
infinite, $[G:H]=\infty$. Indeed, otherwise $H\cap gHg^{-1}$ would
have finite index in $G$ for every $g\in G$. Choose $b_i\in G$,
$i\geq1$, with $b_iH\ne b_jH$ for $i\ne j$. Then for every $i\neq j$ we have
\[
 |b_iHb_i^{-1}\cap b_jHb_j^{-1}|
 =|H\cap(b_i^{-1}b_j)H(b_i^{-1}b_j)^{-1}|<\infty.
\]
Lemma~\ref{lem:mcg-regular-five} gives $Q\prec_M\mathbb C$,
a contradiction.
\end{proof}

\noindent Suppose now that the groups $G_i$ in
Corollary~\ref{cor:mixed-products-five} satisfy the additional
hypotheses of the next corollary. If $P$ is also regular in $pMp$,
then for the index $i$ given by Corollary~\ref{cor:mixed-products-five}
we have
\[
 P\prec_M B\rtimes(\widehat G_i\times H)
 \quad\Longrightarrow\quad P\prec_M B\rtimes\widehat G_i .
\]
Indeed, by the proofs of Theorem~\ref{thm:mcg-prime-five} and
Corollary~\ref{cor:rh-prime-five}, in either case we can choose
$b_k\in G_i$, $k\geq1$, so that
$|b_kHb_k^{-1}\cap b_\ell Hb_\ell^{-1}|<\infty$ for $k\ne\ell$.
Thus the implication follows from Lemma~\ref{lem:mcg-regular-five}
applied to $G=\widehat G_i\times G_i$.

\begin{corollary}\label{cor:mixed-factorization-five}
Let $r\geq2$ and let $G=G_1\times\cdots\times G_r$, where each $G_i$
is icc and satisfies one of the following conditions.
\begin{enumerate}[label=\textup{(\roman*)}]
\item $G_i$ is finitely generated, non-elementary and hyperbolic
relative to a nonempty finite family of proper exact subgroups.
\item $G_i\leq\operatorname{Mod}(S_{g_i})$ for some $g_i\geq3$
and acts nonelementarily on $\mathcal C(S_{g_i})$.
\end{enumerate}
For every nonempty $I\subseteq\{1,\ldots,r\}$, let
$M_I=\vN(\times_{i\in I}G_i)$. Suppose that
$M=\vN(G)=P_1\bar\otimes P_2$ with $P_1,P_2$ diffuse factors.
Then there exist a partition $\{1,\ldots,r\}=I\sqcup J$ into
nonempty sets, a scalar $t>0$ and a unitary $u\in M$ such that $uP_1u^*=M_I^t$ and  $uP_2u^*=M_J^{1/t}$.
\end{corollary}

\begin{proof}
We proceed by induction on $r$. For $r=1$ there is no such
decomposition by Theorem~\ref{thm:mcg-prime-five} and
Corollary~\ref{cor:rh-prime-five}.

We will also use the assertion for amplifications of products of
fewer than $r$ factors. Indeed, let $\varnothing\ne K\subseteq\{1,\ldots,r\}$ and
suppose that the assertion holds for $M_K$. If $M_K^h=A\bar\otimes D$
with $h>0$ and $A,D$ diffuse factors,
amplifying the first tensor factor by
$1/h$ gives $M_K=A^{1/h}\bar\otimes D$. In particular, this is
impossible when $|K|=1$. Otherwise, applying the assertion to $M_K$, one can find a nontrivial partition $K=I\sqcup J$ and a scalar $t>0$ so that, up to unitary conjugacy we have
$A^{1/h}=M_I^a$ and  $D=M_J^{1/a}$. Amplifying by $h$, this further yields $A=M_I^{ha}$  and $D=M_J^{1/a}$. Here we use the usual identifications of amplifications of tensor
products \cite[Introduction]{OPfactor}. 

Assume now that $r\geq2$ and that the assertion holds for products of
fewer than $r$ groups. Since $M$ is nonamenable, we may assume without any loss of generality that $P_2$ is nonamenable. Since $P_1'\cap M=P_2$, Corollary~\ref{cor:mixed-products-five}
with $B=\mathbb C$ gives
$P_1\prec_M \vN(\widehat G_i\times H)$ for some $1\leq i\leq r$ and $H\in\mathcal P_i$, where $\widehat G_i=\prod_{j\ne i}G_j$ and $\mathcal P_i$ is as in
that corollary. 

In cases \textup{(i)} and \textup{(ii)}, respectively,
the proofs of Corollary~\ref{cor:rh-prime-five} and
Theorem~\ref{thm:mcg-prime-five} give a sequence $(b_k)_{k\geq1}$
in $G_i$ such that $|b_kHb_k^{-1}\cap b_\ell Hb_\ell^{-1}|<\infty$, for all $k\ne\ell$. Since $P_1$ is regular in $M$, the last assertion of
Lemma~\ref{lem:mcg-regular-five} applied to $G=\widehat G_i\times G_i$
gives
\begin{equation}\label{eq:intertwining3}
 P_1\prec_M N=\vN(\widehat G_i).
\end{equation}

Let $M_i=\vN(G_i)$. Using \eqref{eq:intertwining3} and the tensor factor intertwining result
 \cite[Proposition~12]{OPfactor} in the form of
\cite[Lemma~3.1]{IsonoTensor} to
$P_1\bar\otimes P_2=N\bar\otimes M_i$, we can find $s>0$ and 
$u\in \mathscr U(M)$ such that
\[
 A=uP_1u^*\subseteq N^s,\qquad M=N^s\bar\otimes M_i^{1/s}.
\]
Let $D=A'\cap N^s$. Taking relative commutants, we obtain
$ uP_2u^*=A'\cap M=D\bar\otimes M_i^{1/s}$.
In particular, $D$ is a finite factor. Since $uP_1u^*$ and $uP_2u^*$
generate $M$, we have
\[
 M=(A\vee D)\bar\otimes M_i^{1/s},\qquad
 N^s=(M_i^{1/s})'\cap M=A\vee D=A\bar\otimes D,
\]
where the last equality follows from
$E_A(d)\in A'\cap A=\mathbb C1$ for $d\in D$, so that
$\tau(ad)=\tau(a)\tau(d)$ for all $a\in A, d\in D$.
See also \cite[Lemma~3.3]{IsonoTensor}.

If $D\cong\mathbb M_k(\mathbb C)$ let $e\in D$ be a minimal
projection. Since the normalized trace of $e$ in $N^s$ is $1/k$, then $eN^se=Ae\cong N^{s/k}$ and 
 $D\bar\otimes M_i^{1/s}\cong M_i^{k/s}$. Thus, in the resulting identification of $M$ we get
\[
 uP_1u^*=N^{s/k},\qquad uP_2u^*=M_i^{k/s},
\]
for yields our conclusion with $I=\{1,\ldots,r\}\setminus\{i\}$,
$J=\{i\}$ and $t=s/k$.

If $D$ is diffuse, primeness implies $r\geq 3$. Applying the induction
hypothesis to $N^s=A\bar\otimes D$, we obtain a partition
$\{1,\ldots,r\}\setminus\{i\}=I\sqcup J_0$ into nonempty sets,
$t>0$ and  $v\in \mathscr U( N^s)$ so that $vAv^*=M_I^t$ and $vDv^*=M_{J_0}^{s/t}$. Hence, letting $w=(v\otimes1)u$ and $J=J_0\cup\{i\}$, we get
 $wP_1w^*=M_I^t$  and  $wP_2w^*=M_{J_0}^{s/t}\bar\otimes M_i^{1/s}=M_J^{1/t}$,
which finishes the proof.
\end{proof}

\section{Group measure space decompositions and comultiplication techniques}
\label{sec:cartan-transfer}

Throughout this section let $G\curvearrowright (X,\mu)$ and
$K\curvearrowright (Y,\eta)$ be free ergodic probability measure
preserving actions of countably infinite groups on standard probability
spaces. Denote by $A=L^\infty(X)$ and  
 $B=L^\infty(Y)$. Assume that the corresponding group measure space
$\mathrm{II}_1$ factors are isomorphic and, identifying them via
the isomorphism, write

\[
 M=A\rtimes G=B\rtimes K.
\]
Let $(u_g)_{g\in G}\subset A \rtimes G=M$ and $(v_k)_{k\in K}\subset B\rtimes K=M$ by the canonical group unitaries. Let $N=M\bar\otimes M$ and consider
the \emph{comultiplication associated with $M=B\rtimes K$}, i.e., the normal trace-preserving
$\ast$-homomorphism $\Delta:M\to N$ given by
\[
 \Delta(bv_k)=bv_k\otimes v_k,\qquad\text{for all }b\in B,\ k\in K.
\]
We write $A\sim_u B$ if there is a unitary $u\in \mathscr U(M)$ so that $uAu^*=B$. For brevity, let $D_\ell=A\bar\otimes M$ and
$D_r=M\bar\otimes A$. 
Notice that if $A\sim_u B$, then $\Delta(A)\prec_N D_\ell$
and $\Delta(A)\prec_N D_r$. Indeed, if $u\in\mathscr U(M)$
satisfies $uAu^*=B$, then letting $w=(u^*\otimes1)\Delta(u)$
we have $w\Delta(A)w^*=(u^*\otimes1)\Delta(B)(u\otimes1)
 =A\otimes1$.

It is therefore natural to ask under what circumstances either
of these two intertwining relations implies that $A\sim_u B$. Towards addressing this question, the main goal of this section
is to establish the following result. Its relevance to the uniqueness
of group measure space Cartan subalgebras will become apparent in
Sections~\ref{sec:rh-cartan-seven} and~\ref{sec:mcg-cartan-eight},
where, under additional assumptions on $G$, we show that either
of the conclusions below implies that $A\sim_u B$.

\begin{theorem}\label{thm:cartan6-alternative}
Suppose that $\Delta(A)\prec_N D_\ell$ or
$\Delta(A)\prec_N D_r$. Then at least one of the following holds.
\begin{enumerate}[label=\textup{(\roman*)}]
\item $A\prec_M B\rtimes\Sigma$ for some amenable subgroup
$\Sigma\leqslant K$.
\item $A\prec_M B\rtimes J$ for some nonamenable subgroup
$J\leqslant K$ whose centralizer $C_K(J)$ is nonamenable.
\end{enumerate}
\end{theorem}

\noindent The proof of Theorem~\ref{thm:cartan6-alternative}
requires different arguments depending on which of the two
intertwining relations holds. Accordingly, we treat these two
cases separately in the next two subsections.

\subsection{Transfer from the first tensor leg}

The main goal of this subsection is to establish the following
result. Throughout this section we denote by $R_{\rm am}(K)$ the
amenable radical of $K$ and by $C_K(F)$ the centralizer of a subset
$F\subseteq K$ in $K$.

\begin{proposition}\label{cartan6:prop:first}
Suppose that $\Delta(A)\prec_N A\bar\otimes M$. Then at least one
of the following holds.
\begin{enumerate}[label=\textup{(\roman*)}]
\item $A\prec_M B\rtimes R_{\rm am}(K)$.
\item There exists a finite subset $F\subseteq K$ such that
$\langle F\rangle$ is nonamenable and
$A\prec_M B\rtimes C_K(F)$.
\end{enumerate}
\end{proposition}

\noindent Towards proving Proposition~\ref{cartan6:prop:first},
we first use the projections considered in the proof of
Lemma~\ref{lem:mcg-regular-five} to construct an invariant random
subgroup of $K$.

\begin{lemma}\label{cartan6:lem:irs}
There exists a measurable map $Y\ni y\mapsto S_y\in\operatorname{Sub}(K)$
such that $S_{gy}=gS_yg^{-1}$ for every $g\in K$ and almost every
$y\in Y$, and for every finite subset $F\subseteq K$ we have
\begin{equation}\label{cartan6:eq:irs-event}
 \eta(\{y\in Y\,|\,F\subseteq S_y\})>0
 \quad\Longleftrightarrow\quad A\prec_M B\rtimes C_K(F).
\end{equation}
\end{lemma}

\begin{proof}
Since $A$ is regular in $M=B\rtimes K$, for every subgroup
$\Sigma\leqslant K$ let $z(\Sigma)\in(B\rtimes\Sigma)'\cap M$
be the projection considered in the proof of
Lemma~\ref{lem:mcg-regular-five}. Notice that $z(\Sigma)\in B$,
since $B$ is maximal abelian in $M$. Recall that $z(\Sigma)\ne0$
if and only if $A\prec_M B\rtimes\Sigma$. Moreover, by
\cite[Proposition~6]{HPV} and the discussion preceding it, for
all subgroups $\Sigma,\Lambda\leqslant K$ and every $g\in K$ we have
\begin{equation}\label{cartan6:eq:intersection}
 z(\Sigma\cap\Lambda)=z(\Sigma)z(\Lambda)
 \quad\text{and}\quad
 z(g\Sigma g^{-1})=v_gz(\Sigma)v_g^*.
\end{equation}

For every $k\in K$, let $p_k=z(C_K(k))\in L^\infty(Y)$.
Clearly $p_e=1$ and $p_{k^{-1}}=p_k$. Also, since
$C_K(k)\cap C_K(l)\subseteq C_K(kl)$, using
\eqref{cartan6:eq:intersection} and the monotonicity of the
projections $z(\Sigma)$, we get
\begin{align*}
 p_kp_l&=z(C_K(k)\cap C_K(l))
 \leq z(C_K(kl))=p_{kl},\\
 p_{gkg^{-1}}&=z(gC_K(k)g^{-1})
 =v_gp_kv_g^*,
\end{align*}
for all $g,k,l\in K$.

Since $K$ is countable, we may choose $\{0,1\}$-valued
representatives of the $p_k$'s so that all the above relations
hold pointwise on a common $K$-invariant conull subset of $Y$.
For every $y$ in this subset, let
$S_y=\{k\in K\,|\,p_k(y)=1\}$. The first three relations imply
that $S_y$ is a subgroup of $K$, while the last one gives
$p_{gkg^{-1}}(gy)=p_k(y)$ and hence $S_{gy}=gS_yg^{-1}$.
Moreover, the map $y\mapsto S_y$ is measurable, since its
coordinate functions are the $p_k$'s and
$\operatorname{Sub}(K)\subseteq\{0,1\}^K$.

Finally, for every finite subset $F\subseteq K$, using again
\eqref{cartan6:eq:intersection}, we obtain
\begin{align*}
 \eta(\{y\in Y\,|\,F\subseteq S_y\})
 &=\tau\left(\prod_{k\in F}p_k\right)
 =\tau\left(z\left(\bigcap_{k\in F}C_K(k)\right)\right)
 =\tau(z(C_K(F))).
\end{align*}
This shows \eqref{cartan6:eq:irs-event} and finishes the proof.
\end{proof}

\noindent Next we establish the following result regarding the
Fourier support of the relative commutant of $\Delta(A)$ in $N$.

\begin{lemma}\label{cartan6:lem:defect}
Let $\mathcal T_A=\{k\in K\,|\,A\prec_M B\rtimes C_K(k)\}$.
With respect to the decomposition
$N=(B\bar\otimes B)\rtimes(K\times K)$, every
$x\in\Delta(A)'\cap N$ has Fourier support contained in
$\{(s,t)\in K\times K\,|\,st^{-1}\in\mathcal T_A\}$.
\end{lemma}

\begin{proof}
Fix $s,t\in K$ such that $k=st^{-1}\notin\mathcal T_A$ and let
$C=C_K(k)$. Since $A\nprec_M B\rtimes C$, by
Theorem~\ref{corner} we can find a sequence
$(a_n)_n\subset\mathscr U(A)$ such that
$\|E_{B\rtimes C}(xa_ny)\|_2\to0$ for all $x,y\in M$.
In particular, denoting by $P_E$ the Fourier projection onto
$E\subseteq K$, for every $g\in K$ we have
\begin{equation}\label{cartan6:eq:cosetescape}
 \|P_{gC}(a_n)\|_2
 =\|E_{B\rtimes C}(v_g^*a_n)\|_2\to0.
\end{equation}

Let $\xi=b(v_s\otimes v_t)$ and
$\zeta=c(v_{s'}\otimes v_{t'})$, where
$b,c\in B\bar\otimes B$ and $s',t'\in K$.
We claim that
$\langle\Delta(a_n)\xi,\zeta\Delta(a_n)\rangle\to0$.
Indeed, by orthogonality of the Fourier coefficients, the terms
corresponding to $h,h'\in K$ in the two Fourier expansions of
$\Delta(a_n)$ can have a nonzero contribution to the above inner
product only if
$(hs,ht)=(s'h',t'h')$. This further implies that
\[
 hkh^{-1}=(hs)(ht)^{-1}
 =(s'h')(t'h')^{-1}=s't'^{-1}.
\]
Let $E=\{h\in K\,|\,hkh^{-1}=s't'^{-1}\}$. If $E\ne\varnothing$,
then $E=h_0C$ for any $h_0\in E$. Thus, using
\eqref{cartan6:eq:cosetescape} and the fact that $\Delta$ is
trace-preserving, we obtain
\begin{align*}
 |\langle\Delta(a_n)\xi,\zeta\Delta(a_n)\rangle|
 &=|\langle\Delta(P_E(a_n))\xi,\zeta\Delta(a_n)\rangle|\\
 &\leq \|\Delta(P_E(a_n))\|_2\|\xi\|_\infty
        \|\zeta\Delta(a_n)\|_2\\
 &=\|P_E(a_n)\|_2\|\xi\|_\infty\|\zeta\|_2\to0,
\end{align*}
which proves our claim.

Since the linear span of such $\zeta$'s is dense in $L^2(N)$
and $\|\Delta(a_n)\xi\Delta(a_n)^*\|_2=\|\xi\|_2$, we conclude
that $\Delta(a_n)\xi\Delta(a_n)^*\to0$ weakly in $L^2(N)$.
In particular, for every $x\in\Delta(A)'\cap N$ we have
$\langle\xi,x\rangle
=\langle\Delta(a_n)\xi\Delta(a_n)^*,x\rangle\to0$.
As $b\in B\bar\otimes B$ was arbitrary, the Fourier coefficient
of $x$ at $(s,t)$ is zero, which proves the assertion.
\end{proof}

\begin{proof}[Proof of Proposition~\ref{cartan6:prop:first}]
Assume that \textup{(ii)} does not hold and let
$Y\ni y\mapsto S_y\in\operatorname{Sub}(K)$ be the map given
by Lemma~\ref{cartan6:lem:irs}. By
\eqref{cartan6:eq:irs-event}, for every finite subset $F\subseteq K$
such that $\langle F\rangle$ is nonamenable, we have
$\eta(\{y\in Y\,|\,F\subseteq S_y\})=0$.
Since $K$ has only countably many finite subsets, it follows that
for almost every $y\in Y$ all finitely generated subgroups of
$S_y$ are amenable. Thus $S_y$ is amenable for almost every $y\in Y$.

Let $R=R_{\rm am}(K)$. Since the pushforward of $\eta$ under
the map $y\mapsto S_y$ is an amenable invariant random subgroup
of $K$, by Bader--Duchesne--L\'ecureux
\cite[Corollary~1.5]{BDL} we have $S_y\subseteq R$ for almost
every $y\in Y$. Applying \eqref{cartan6:eq:irs-event} to
singletons, we further obtain $\mathcal T_A\subseteq R$.

Let $J_R=\{(s,t)\in K\times K\,|\,st^{-1}\in R\}$.
Since $R\lhd K$, the set $J_R$ is the inverse image of the
diagonal subgroup of $K/R\times K/R$ under the canonical quotient
homomorphism. In particular, $J_R\leqslant K\times K$.
Let $N_R=(B\bar\otimes B)\rtimes J_R$. By
Lemma~\ref{cartan6:lem:defect} we have
$\Delta(A)'\cap N\subseteq N_R$.
Since $\Delta(A)\prec_N A\bar\otimes M$, taking relative
commutants by \cite[Lemma~3.5]{VaesComm}, we obtain
\begin{equation}\label{cartan6:eq:radical}
 A\otimes1=(A\bar\otimes M)'\cap N
 \prec_N\Delta(A)'\cap N\subseteq N_R.
\end{equation}

We claim that $A\prec_M B\rtimes R$. Otherwise, by
Theorem~\ref{corner} we can find a sequence
$(a_n)_n\subset\mathscr U(A)$ such that
$\|E_{B\rtimes R}(xa_ny)\|_2\to0$ for all $x,y\in M$.
Notice that for every $t\in K$ we have $(s,t)\in J_R$ if and
only if $s\in Rt$. Thus, for all $x,y\in M$, $b\in B$ and
$t\in K$, we have
\begin{align*}
 \|E_{N_R}(xa_ny\otimes bv_t)\|_2
 &=\|E_{B\rtimes R}(xa_nyv_t^*)v_t\otimes bv_t\|_2=\|E_{B\rtimes R}(xa_nyv_t^*)\|_2\|b\|_2\to0.
\end{align*}
By linearity and $\|\cdot\|_2$-approximation, using that the
$a_n$'s are unitaries, we conclude that
$\|E_{N_R}(X(a_n\otimes1)Y)\|_2\to0$ for all $X,Y\in N$.
By Theorem~\ref{corner} this implies $A\otimes1\nprec_N N_R$,
contradicting \eqref{cartan6:eq:radical}.
This proves \textup{(i)} and finishes the proof.
\end{proof}

\subsection{Transfer from the second tensor leg}

To treat the second tensor leg we will use Ioana's ultrapower
technique introduced in \cite[proof of Theorem~3.1]{Ioana},
in the formulation given in
\cite[Theorem~4.2]{Drimbe}.

\begin{proposition}\label{prop:cartan6-right}
Suppose that $\Delta(A)\prec_N M\bar\otimes A$. Then there
exists a decreasing sequence of subgroups $\Sigma_n\leqslant K$
such that, letting $\Omega=\bigcup_{n\geq1}C_K(\Sigma_n)$,
we have
\begin{equation}\label{cartan6:eq:right}
 A\prec_M B\rtimes\Sigma_n\quad\text{for all }n\geq1
 \qquad\text{and}\qquad A\prec_M B\rtimes\Omega.
\end{equation}
\end{proposition}

\begin{proof}
Applying \cite[Theorem~4.2]{Drimbe} with $P=Q=A$, we obtain
a decreasing sequence of subgroups $\Sigma_n\leqslant K$ such
that $A\prec_M B\rtimes\Sigma_n$ for all $n\geq1$ and
$A'\cap M\prec_M B\rtimes\Omega$.
Since $A$ is maximal abelian in $M$, the conclusion follows.
\end{proof}

\noindent We are now ready to prove the main result of this section.

\begin{proof}[Proof of Theorem~\ref{thm:cartan6-alternative}]
Assume that \textup{(i)} does not hold.

First suppose that $\Delta(A)\prec_N D_\ell$.
Since $R_{\rm am}(K)$ is amenable, by
Proposition~\ref{cartan6:prop:first} there exists a finite subset
$F\subseteq K$ such that $\langle F\rangle$ is nonamenable and
$A\prec_M B\rtimes C_K(F)$.
Let $J=C_K(F)$. By our assumption $J$ is nonamenable.
Moreover, since $\langle F\rangle\leqslant C_K(J)$, it follows
that $C_K(J)$ is nonamenable as well. This proves \textup{(ii)}.

Suppose now that $\Delta(A)\prec_N D_r$ and let
$\Sigma_n\leqslant K$ and $\Omega=\bigcup_{n\geq1}C_K(\Sigma_n)$
be as in Proposition~\ref{prop:cartan6-right}.
By our assumption and \eqref{cartan6:eq:right}, the subgroups
$\Sigma_n$, $n\geq1$, and $\Omega$ are all nonamenable.
Since $(\Sigma_n)_n$ is decreasing, $(C_K(\Sigma_n))_n$
is increasing. As amenability is preserved under increasing
unions, there exists $n\geq1$ such that $C_K(\Sigma_n)$
is nonamenable. Letting $J=\Sigma_n$ and using again
\eqref{cartan6:eq:right}, we obtain \textup{(ii)}.
\end{proof}

\noindent For further use we record the following immediate
consequence of Theorem~\ref{thm:cartan6-alternative}.

\begin{corollary}\label{cor:cartan6-criterion}
Assume that each of the following implications holds.
\begin{enumerate}[label=\textup{(\alph*)}]
\item If $A\prec_M B\rtimes\Sigma$ for some amenable subgroup
$\Sigma\leqslant K$, then $A\sim_u B$.
\item If $K$ contains two commuting nonamenable subgroups,
then $A\sim_u B$.
\end{enumerate}
Then the following are equivalent.
\begin{enumerate}[label=\textup{(\roman*)}]
\item $\Delta(A)\prec_N A\bar\otimes M$.
\item $\Delta(A)\prec_N M\bar\otimes A$.
\item $A\prec_M B\rtimes\Sigma$ for some amenable subgroup
$\Sigma\leqslant K$.
\item $A\sim_u B$.
\item $\Delta(A)\prec_N A\bar\otimes A$.
\end{enumerate}
\end{corollary}

\begin{proof}
By Theorem~\ref{thm:cartan6-alternative} and assumptions
\textup{(a)} and \textup{(b)}, either \textup{(i)} or
\textup{(ii)} implies \textup{(iv)}.
Also, \textup{(iii)} implies \textup{(iv)} by \textup{(a)},
while the converse follows by taking $\Sigma=\{e\}$.
The implication \textup{(iv)}$\Rightarrow$\textup{(v)}
follows from the observation preceding
Theorem~\ref{thm:cartan6-alternative}.
Finally, \textup{(v)} implies both \textup{(i)} and
\textup{(ii)} by inclusion.
\end{proof}

We conclude this section by recording two intertwining results that will be
used in the next two sections. We begin with the following
well-known observation.

\begin{lemma}\label{cartan6:lem:group}
Let $J$ be a countable nonamenable group. Then $\vN(J)$ has no
amenable direct summand. In particular, if $\vN(J)\subseteq M$
is a von Neumann subalgebra of a tracial von Neumann algebra $M$
and $D\subseteq M$ is amenable, then $\vN(J)\nprec_M D$.
\end{lemma}

\noindent Combining the preceding lemma with
\cite[Lemma~10.2(5)]{IPV} and
Corollary~\ref{cor:mixed-products-five}, we obtain the following
result.

\begin{lemma}\label{cartan6:lem:legs}
Let $J\leqslant G$ be a nonamenable subgroup and let
$Q_J=\Delta(\vN(J))$. Then $Q_J\nprec_N D_\ell$ and
$Q_J\nprec_N D_r$.

Assume in addition that $C_G(J)$ is nonamenable and that $G$
satisfies either of the group hypotheses in
Corollary~\ref{cor:mixed-products-five}, with corresponding
family of subgroups $\mathcal P$. Then there exists
$H\in\mathcal P$ such that
\begin{equation}\label{cartan6:eq:productlocalization}
 Q_J\prec_N (A\rtimes H)\bar\otimes M
 \quad\text{or}\quad
 Q_J\prec_N M\bar\otimes(A\rtimes H).
\end{equation}
\end{lemma}

\begin{proof}
By Lemma~\ref{cartan6:lem:group}, $\vN(J)$ has no amenable
direct summand. Since $A$ is amenable,
\cite[Lemma~10.2(5)]{IPV} yields
$\Delta(\vN(J))\nprec_N A\bar\otimes M$ and
$\Delta(\vN(J))\nprec_N M\bar\otimes A$, proving the first
assertion.

To prove the second assertion, notice that
$\Delta(\vN(C_G(J)))\subseteq Q_J'\cap N$.
Since $C_G(J)$ is nonamenable, it follows that $Q_J'\cap N$
is nonamenable as well. Consider the decomposition
$N=(A\bar\otimes A)\rtimes(G\times G)$.
Since $G$ is exact and $A\bar\otimes A$ is abelian, the
corresponding reduced crossed product is exact and hence
locally reflexive. As $Q_J$ is diffuse, applying
Corollary~\ref{cor:mixed-products-five} to $Q_J\subset N$
gives \eqref{cartan6:eq:productlocalization}.
\end{proof}

\noindent Notice that the unitaries $\Delta(u_j)$, $j\in J$,
generate $Q_J$ and normalize $\Delta(A)$. In the next two
sections we will exploit this fact, together with the geometric
properties of the corresponding families of subgroups
$\mathcal P$, to transfer the intertwining relations in
\eqref{cartan6:eq:productlocalization} from $Q_J$ to $\Delta(A)$.

\section{Uniqueness of group measure space Cartan subalgebras
for relatively hyperbolic groups}
\label{sec:rh-cartan-seven}

In this section we combine the results of Sections~\ref{sec:examples}
and~\ref{sec:cartan-transfer} with several geometric properties of
relatively hyperbolic groups to establish the relatively hyperbolic
case of Theorem~\ref{intro:e}. Throughout this section we use
relative hyperbolicity in the sense of Osin
\cite[Definition~1.6]{OsinRelative}.

\begin{theorem}\label{rh7:thm:main}
Let $G$ be a countable non-elementary group hyperbolic relative
to a finite family $\mathcal H=\{H_1,\ldots,H_m\}$ of proper
exact subgroups. Assume that $G$ contains two commuting
nonamenable subgroups.

Then for every free ergodic p.m.p.\ action
$G\curvearrowright(X,\mu)$ the associated $\mathrm{II}_1$ factor
$M=L^\infty(X)\rtimes G$ admits a unique group measure space
Cartan subalgebra up to unitary conjugacy.

More precisely, for every free ergodic p.m.p.\ action
$K\curvearrowright(Y,\eta)$ of a countable group $K$ and every
$\ast$-isomorphism $\theta:L^\infty(Y)\rtimes K\to M$, there
exists a unitary $u\in\mathscr U(M)$ such that
$uL^\infty(X)u^*=\theta(L^\infty(Y))$.
\end{theorem}

\noindent In particular, Theorem~\ref{rh7:thm:main} applies
whenever some $H_i$ contains a direct product of two nonamenable
groups.

Recall that in \cite[Theorem~C]{CIK} it was shown that whenever
$G$ is hyperbolic relative to a finite family of proper, infinite,
finitely generated and residually finite subgroups, the von Neumann
algebra associated with any free ergodic p.m.p.\ action of $G$
admits a unique Cartan subalgebra up to unitary conjugacy.
Theorem~\ref{rh7:thm:main} provides a uniqueness result for group
measure space Cartan subalgebras without imposing any residual
finiteness assumptions on the peripheral subgroups.

Throughout this section we retain the notation of
Section~\ref{sec:cartan-transfer}. We begin by observing that when
$G$ is infinitely generated, a stronger conclusion holds without
any exactness assumption on the peripheral subgroups or any
assumption on the existence of commuting nonamenable subgroups.

\begin{proposition}\label{rh7:prop:afp}
Let $G$ be a countable infinitely generated group hyperbolic
relative to a finite family $\mathcal H$ of proper subgroups.
Then for every free ergodic p.m.p.\ action $G\curvearrowright(X,\mu)$,
the von Neumann algebra $M=L^\infty(X)\rtimes G$ admits a unique
Cartan subalgebra up to unitary conjugacy.
\end{proposition}

\begin{proof}
Since $G$ is finitely generated relative to $\mathcal H$,
there exists an infinitely generated subgroup $H\in\mathcal H$.
By \cite[Theorem~2.44]{OsinRelative}, we have a decomposition
$G=G_0\ast_{H_0}H$, where $H_0\leqslant H$ is finitely generated.
Indeed, this follows by removing the edge incident to the vertex
corresponding to $H$ in the tree of groups in
\cite[Figure~2.7]{OsinRelative}, or by taking $H_0=\{e\}$ if
$H$ occurs as a free factor.

Since $H$ is proper, we have $[G_0:H_0]\geq2$. Moreover,
$[H:H_0]=\infty$, since $H_0$ is finitely generated while $H$ is
not. Finally, choosing $g\in G\setminus H$, by
\cite[Theorem~1.4(2)]{OsinRelative} we have
$|H_0\cap gH_0g^{-1}|\leq |H\cap gHg^{-1}|<\infty$.
The conclusion now follows from \cite[Theorem~1.1]{IoanaAFP}.
\end{proof}

\noindent In view of Proposition~\ref{rh7:prop:afp}, in the
remainder of this section we may assume that $G$ is finitely
generated.

\subsection{Amenable intermediate algebras and the Bowditch boundary}
\label{rh7:sec:boundary}

The main goal of this subsection is to verify condition
\textup{(a)} of Corollary~\ref{cor:cartan6-criterion} for
relatively hyperbolic groups. In fact, we establish the following
more general result, which does not require any exactness
assumptions on the peripheral subgroups.

\begin{theorem}\label{rh7:thm:amen}
Let $G$ be a finitely generated non-elementary group hyperbolic
relative to a finite family of proper subgroups. Let
$G\curvearrowright(X,\mu)$ be a free ergodic p.m.p.\ action
and let $M=A\rtimes G$, where $A=L^\infty(X)$.
Suppose that $B_1\subset M$ is a Cartan subalgebra and there
exists an amenable von Neumann subalgebra $B_1\subseteq D\subseteq M$
such that $A\prec_M D$. Then $A\sim_u B_1$.

In particular, for every group measure space decomposition
$M=B\rtimes K$ the following implication holds
\begin{equation}\label{rh7:eq:amen}
 A\prec_M B\rtimes\Sigma\text{ for some amenable subgroup }
 \Sigma\leqslant K
 \quad\Longrightarrow\quad A\sim_u B.
\end{equation}
\end{theorem}

\noindent Our proof combines Ioana's results on amenable
intermediate algebras \cite[Section~4]{Ioana} with Bowen's
work on equivalence relations acting on bundles of hyperbolic
spaces \cite{Bowen}.

We begin by recalling a few facts about relatively hyperbolic
groups. By \cite[Theorems~1.1 and~1.5]{OsinRelative} and
\cite[Definition~1]{Bowditch}, $G$ admits a proper isometric
action on a proper geodesic hyperbolic space $Z$ whose Gromov
boundary $\Lambda=\partial Z$ is the Bowditch boundary of $G$
with respect to its infinite peripheral subgroups. Since $G$
is non-elementary, it contains two independent loxodromic
elements, each acting on $\Lambda$ with north--south dynamics
\cite[Section~2 and Theorem~2.8]{GM}. In particular, $\Lambda$
admits no $G$-invariant probability measure.

Let $\mathcal R=\mathcal R(G\curvearrowright X)$ be the orbit
equivalence relation of the action and let
$c:\mathcal R\to G$ be the canonical cocycle given by
$c(x,y)=g$ whenever $x=gy$.

\begin{lemma}\label{rh7:lem:transport}
Let $X_0\subseteq X$ be a measurable subset of positive measure
and let $\mathcal S\subseteq\mathcal T\subseteq\mathcal R|_{X_0}$
be subequivalence relations. Assume that $\mathcal S$ is aperiodic,
hyperfinite and q-normal in $\mathcal T$ in the sense of
\cite[Definition~4.4]{Ioana}. Then one can find a measurable map
$X_0\ni x\mapsto\nu_x\in\Prob(\Lambda)$ such that
\begin{equation}\label{rh7:eq:invariantfield}
 \nu_x=c(x,y)_*\nu_y
 \qquad\text{for a.e. }(x,y)\in\mathcal T.
\end{equation}
\end{lemma}

\begin{proof}
Let $\mathcal R_0=\mathcal R|_{X_0}$ and consider the action
of $\mathcal R_0$ on the trivial bundle $X_0\times Z$ given by
the isometries $c(x,y):Z\to Z$, for $(x,y)\in\mathcal R_0$.
Fix $o\in Z$ and consider the constant section $x\mapsto o$.
Since the action of $G$ on $Z$ is proper, this section is
metrically proper. Moreover, the closure of each of its orbits
in the Gromov compactification of $Z$ is compact.
Since $\mathcal R_0$ is ergodic with respect to the normalized
restriction of $\mu$ to $X_0$, all the assumptions of
\cite[Definition~5]{Bowen} are satisfied.

Let $x\mapsto\nu_x\in\Prob(\Lambda)$ be the canonical
$\mathcal S$-invariant field of boundary measures given by
\cite[Definition~10]{Bowen}. Recall that by
\cite[Lemma~4.3]{Bowen}, any two aperiodic hyperfinite
subequivalence relations of $\mathcal R_0$, one contained in
the other, have the same canonical invariant field of boundary
measures.

Since $\mathcal S$ is q-normal in $\mathcal T$, there exists
a countable family of partial isomorphisms
$\theta:U\to V$ generating $\mathcal T$ such that
$(\mathcal S|_U)\cap\theta^{-1}(\mathcal S|_V)\theta$
is aperiodic. We may assume that $U\cap V=\varnothing$.
Indeed, after discarding the fixed points of $\theta$, we can
partition its domain into countably many measurable subsets
disjoint from their images, using a countable family of Borel
sets separating the points of $X_0$. Notice that aperiodicity
is preserved under restriction to positive measure subsets
of a p.m.p.\ equivalence relation.

Fix such a $\theta$ and let $\varphi\in[\mathcal R_0]$ be the
involution given by $\varphi|_U=\theta$,
$\varphi|_V=\theta^{-1}$ and $\varphi(x)=x$ for
$x\in X_0\setminus(U\cup V)$. Let
$\mathcal E=\mathcal S\cap\varphi^{-1}\mathcal S\varphi$.
By the choice of $\theta$, the restriction $\mathcal E|_U$
is aperiodic. The same holds for $\mathcal E|_V$ by symmetry,
while $\mathcal E$ agrees with $\mathcal S$ when restricted
to $X_0\setminus(U\cup V)$. Thus $\mathcal E$ is aperiodic
and hyperfinite.

Let $\mathcal F$ be the equivalence relation generated by
$\mathcal E$ and $\varphi$. Since $\varphi^2=\id$, we have
$\varphi^{-1}\mathcal E\varphi=\mathcal E$.
Consequently, $\mathcal F$ is hyperfinite by
\cite[Lemma~4.5]{Bowen}. Applying
\cite[Lemma~4.3]{Bowen} to the inclusions
$\mathcal E\subseteq\mathcal S$ and
$\mathcal E\subseteq\mathcal F$, we conclude that $\nu$ is
also the canonical $\mathcal F$-invariant field. In particular,
$\nu_{\theta(x)}=c(\theta(x),x)_*\nu_x$ for a.e.\
$x\in U$. Since these partial isomorphisms generate $\mathcal T$,
we obtain \eqref{rh7:eq:invariantfield}.
\end{proof}

\begin{proof}[Proof of Theorem~\ref{rh7:thm:amen}]
By \cite[Proposition~4.3]{Ioana}, one can find an amenable
von Neumann subalgebra $A\subseteq D_0\subseteq M$ such that
$B_1\prec_M D_0$.

Assume by contradiction that $A\not\sim_u B_1$. By
\cite[Proposition~4.5]{Ioana}, there exist a measurable subset
$X_0\subseteq X$ of positive measure and subequivalence relations
$\mathcal S\subseteq\mathcal T\subseteq\mathcal R|_{X_0}$
such that $\mathcal S$ is aperiodic, hyperfinite and q-normal
in $\mathcal T$. Moreover, there exists a measurable subset
$U\subseteq X_0$ of positive measure such that a.e.\
$\mathcal R|_U$-class consists of finitely many
$\mathcal T|_U$-classes.

Let $x\mapsto\nu_x\in\Prob(\Lambda)$ be the measurable map
given by Lemma~\ref{rh7:lem:transport}. For every $x\in X$,
consider
\begin{equation}\label{rh7:eq:induce}
 \mathcal P_x=\{g_*\nu_{g^{-1}x}\,|\,g\in G,\ g^{-1}x\in U\}.
\end{equation}
Since $\mu(U)>0$ and the action $G\curvearrowright X$ is
ergodic, $\mathcal P_x\ne\varnothing$ for a.e.\ $x\in X$.
We claim that $\mathcal P_x$ is finite for a.e.\ $x\in X$.

Indeed, if $g,h\in G$ satisfy
$(g^{-1}x,h^{-1}x)\in\mathcal T|_U$, then by
\eqref{rh7:eq:invariantfield} we have
\begin{align*}
 g_*\nu_{g^{-1}x}
=g_*\big(c(g^{-1}x,h^{-1}x)_*\nu_{h^{-1}x}\big)=g_*\big((g^{-1}h)_*\nu_{h^{-1}x}\big)
 =h_*\nu_{h^{-1}x}.
\end{align*}
Thus $|\mathcal P_x|$ is bounded by the number of
$\mathcal T|_U$-classes in $[x]_{\mathcal R}\cap U$, which
is finite almost everywhere.

Moreover, by \eqref{rh7:eq:induce}, we have
$\mathcal P_{gx}=g_*\mathcal P_x$ for every $g\in G$ and
a.e.\ $x\in X$. Let
$m_x=|\mathcal P_x|^{-1}\sum_{\nu\in\mathcal P_x}\nu$.
The map $x\mapsto m_x$ is measurable, as can be seen by
enumerating $G$ in \eqref{rh7:eq:induce} and retaining only
the first occurrence of each distinct measure.
Since $m_{gx}=g_*m_x$, it follows that
$m=\int_X m_x\,d\mu(x)$ is a $G$-invariant probability
measure on $\Lambda$, a contradiction.

The last assertion follows by taking $B_1=B$ and
$D=B\rtimes\Sigma$, which is amenable since both $B$ and
$\Sigma$ are amenable.
\end{proof}

\subsection{Peripheral localization of normalized abelian subalgebras}
\label{rh7:sec:word}

In this subsection we establish a general criterion for locating an
abelian von Neumann subalgebra from intertwining information on a
subgroup of its normalizer. The argument is inspired by
\cite[Theorem~5.8]{AACK25} and the proof of
\cite[Theorem~5.2]{CTY}. We formulate the result in a slightly more
general setting which will also be useful in
Section~\ref{sec:mcg-cartan-eight}.

Let $\Gamma\curvearrowright(D,\tau_D)$ be a trace-preserving action
of a countable group on a finite von Neumann algebra with separable
predual and let $R=D\rtimes\Gamma$. Denote by $(U_g)_{g\in\Gamma}$
the canonical group unitaries and by $P_W: L^2(R)\to \overline{\rm span}^{\|\cdot\|_2}\{DU_g \,|\, g\in W\}$ the canonical orthogonal projection,
for every $W\subseteq\Gamma$.

Let $H\leqslant\Gamma$ and let $H\subseteq E\subseteq\Gamma$ be a
symmetric subset. We assume that for every finite subset
$F\subseteq\Gamma\setminus E$ one can find a finite subset
$L\subseteq H$ such that
\begin{equation}\label{rh7:eq:sep}
 h_1g_1h_2g_2h_3g_3h_4g_4\ne e
 \qquad\text{for all }h_i\in H\setminus L,\ g_i\in F.
\end{equation}
Notice that whenever $H$ is hyperbolically embedded in $\Gamma$,
condition \eqref{rh7:eq:sep} holds for $E=H$, by
\cite[Corollary~2.6]{CTY}.

We start with the following elementary observation.

\begin{lemma}\label{rh7:lem:average-unitaries}
Let $(R,\tau)$ be a tracial von Neumann algebra, let
$C\subseteq pRp$ be an abelian von Neumann subalgebra and let
$w\in\mathcal N_{pRp}(C)$. Assume that $z\in\{w\}'\cap pRp$
is a nonzero projection and let $y=wz$. For every $a,b\in\mathscr U(C)$
denote by
$T(a,b)=\tau(yay^*bya^*y^*b^*)$.
Then for every $a_1,\ldots,a_n,b_1,\ldots,b_n\in\mathscr U(C)$
we have
\begin{equation}\label{rh7:eq:lower}
 \frac{1}{n^4}\sum_{i,j,k,l=1}^n
 T(a_i^*a_k,b_j^*b_l)\geq\tau(z)^4.
\end{equation}
\end{lemma}

\begin{proof}
For every $1\leq i,j\leq n$ let $u_i=wa_iw^*$ and
$z_{ij}=u_ib_jzb_j^*u_i^*$. Since $u_i,b_j\in C$ and $C$ is
abelian, using also that $wz=zw$, we have
\begin{align*}
 \tau(z_{ij}z_{kj}z_{kl}z_{il})
 &=\tau(zu_i^*u_kzb_j^*b_lzu_k^*u_izb_l^*b_j)=T(a_i^*a_k,b_j^*b_l).
\end{align*}
Let $Z=(z_{ij})_{i,j=1}^n\in\mathbb M_n(R)$ and let
$\widetilde\tau=\operatorname{Tr}_n\otimes\tau$, where
$\operatorname{Tr}_n$ denotes the unnormalized trace on
$\mathbb M_n(\mathbb C)$. Let also $e\in\mathbb M_n(R)$ be the
projection whose all entries are  $1/n$.
Since $\widetilde\tau(e)=1$ and
$\widetilde\tau(eZ)=n\tau(z)$, H\"older's inequality yields
\begin{align*}
 \sum_{i,j,k,l=1}^n T(a_i^*a_k,b_j^*b_l)
 =\widetilde\tau((ZZ^*)^2)
 =\|Z\|_{4,\widetilde\tau}^4\geq|\widetilde\tau(eZ)|^4
 =n^4\tau(z)^4.
\end{align*}
This proves \eqref{rh7:eq:lower}.
\end{proof}

\begin{proposition}\label{rh7:prop:word}
Let $\Gamma\curvearrowright(D,\tau_D)$, $R=D\rtimes\Gamma$,
$H\leqslant\Gamma$ and $H\subseteq E\subseteq\Gamma$ be as above
and assume that \eqref{rh7:eq:sep} holds.
Let $C\subseteq pRp$ be an abelian von Neumann subalgebra and let
$\mathcal V\subseteq\mathcal N_{pRp}(C)$ be a subgroup.
Assume that $Q=\mathcal V''$ satisfies
$Q\prec_R D\rtimes H$ and $Q\nprec_R D$.
Then one can find a finite subset $F\subseteq\Gamma$ and
$\delta>0$ such that
\begin{equation}\label{rh7:eq:concentration}
 \inf_{a\in\mathscr U(C)}\|P_{FEF}(a)\|_2\geq\delta.
\end{equation}
In particular, if $E=H$, then $C\prec_R D\rtimes H$.
\end{proposition}

\begin{proof}
Since $Q\prec_R D\rtimes H$, by \cite[Lemma~2.5]{Vaes} one can
find a nonzero projection $z\in Q'\cap pRp$ such that for every
$\varepsilon>0$ one can find a finite subset $F\subseteq\Gamma$
satisfying
$\sup_{x\in(Qz)_1}\|x-P_{FHF}(x)\|_2<\varepsilon$.
Moreover, since $Q\nprec_R D$, by \cite[Theorem~2.1]{Vaes}
one can find a sequence $(w_m)_m\subseteq\mathcal V$ such that
$\|E_D(xw_my)\|_2\to0$ for all $x,y\in R$.
Let $y_m=w_mz=zw_m$. In particular, for every finite subset
$L\subseteq\Gamma$ we have
$\|P_L(y_m)\|_2+\|P_L(y_m^*)\|_2\to0$.

For every $a,b\in\mathscr U(C)$ let
$T_m(a,b)=\tau(y_may_m^*by_ma^*y_m^*b^*)$.
We claim that for every $\varepsilon>0$ one can find a finite
symmetric subset $F\subseteq\Gamma$ and a constant $c>0$ such
that for all $a,b\in\mathscr U(C)$ and all Fourier polynomials
$a_0,b_0\in R$ supported on $\Gamma\setminus FEF$, with
$\|a_0\|_2,\|b_0\|_2\leq1$, we have
\begin{equation}\label{rh7:eq:upper}
 \limsup_{m\to\infty}|T_m(a,b)|
 \leq\varepsilon+c\bigl(\|a-a_0\|_2+
              \|a_0\|_\infty^2\|b-b_0\|_2\bigr).
\end{equation}

To see this, notice first that for every $s,t\in\Gamma$ and
$x\in R$ we have
$P_{sHt}(x)=U_sE_{D\rtimes H}(U_s^*xU_t^*)U_t$.
Since any nonempty intersection of finitely many double translates
of $H$ is a coset of a subgroup, the inclusion-exclusion formula
shows that $P_W$ is bounded in operator norm on $R$ whenever $W$
is a finite union of double translates of $H$.

Using successively the approximation property of $(Qz)_1$, one
can find finite unions $W_1,\ldots,W_4$ of double translates of
$H$ such that, letting $x_{i,m}=P_{W_i}(y_m)$ for $i=1,3$ and
$x_{i,m}=P_{W_i}(y_m^*)$ for $i=2,4$, we have
\[
 \left|T_m(a,b)-
 \tau(x_{1,m}a x_{2,m}b x_{3,m}a^*x_{4,m}b^*)\right|
 <\varepsilon
\]
for all $m$ and all $a,b\in\mathscr U(C)$. Indeed, at each step
the error is bounded by the $L^2$-norm of the difference times the
product of the operator norms of the preceding approximants.

By the inclusion-exclusion formula, each $x_{i,m}$ is a finite
sum of uniformly bounded elements supported on subsets of double
translates $s_iHt_i$. Moreover, the $L^2$-norms of their Fourier
projections onto any fixed finite subset of $\Gamma$ converge to
zero as $m\to\infty$.

Let $F\subseteq\Gamma$ be a finite symmetric subset containing
all the $s_i,t_i$ appearing in these decompositions. We show that
for every pair of Fourier polynomials $a_0,b_0$ supported on
$\Gamma\setminus FEF$ we have
\begin{equation}\label{rh7:eq:vanishing}
 \lim_{m\to\infty}
 \tau(x_{1,m}a_0x_{2,m}b_0x_{3,m}a_0^*x_{4,m}b_0^*)=0.
\end{equation}

By linearity, we may assume that each $x_{i,m}$ is supported on
$s_iHt_i$. Let $K$ be the union of the Fourier supports of
$a_0,b_0,a_0^*,b_0^*$. Since $F$ and $E$ are symmetric,
$K\subseteq\Gamma\setminus FEF$. Hence
$\bigcup_{i=1}^4t_iKs_{i+1}\subseteq\Gamma\setminus E$,
where $s_5=s_1$. Applying \eqref{rh7:eq:sep} to this finite
subset, let $L\subseteq H$ be the corresponding finite subset.

Replacing each $x_{i,m}$ by
$x_{i,m}-P_{s_iLt_i}(x_{i,m})$ changes the trace in
\eqref{rh7:eq:vanishing} by a quantity converging to zero as
$m\to\infty$. The resulting trace is zero. Indeed, otherwise,
by considering the Fourier supports and cyclically permuting the
factors, one would have
$h_1g_1h_2g_2h_3g_3h_4g_4=e$ for some $h_i\in H\setminus L$
and $g_i\in t_iKs_{i+1}$, contradicting \eqref{rh7:eq:sep}.
This computation follows first for Fourier polynomials and then
by $L^2$-approximation in each variable separately.
This proves \eqref{rh7:eq:vanishing}.

Finally, replacing first $a,a^*$ by $a_0,a_0^*$ and then $b,b^*$
by $b_0,b_0^*$, H\"older's inequality gives
\begin{align*}
 &\big|\tau(x_{1,m}a x_{2,m}b x_{3,m}a^*x_{4,m}b^*)
 -\tau(x_{1,m}a_0x_{2,m}b_0x_{3,m}a_0^*x_{4,m}b_0^*)\big|\\
 &\qquad\leq
 2\prod_{i=1}^4\|x_{i,m}\|_\infty
 \bigl(\|a-a_0\|_2+\|a_0\|_\infty^2\|b-b_0\|_2\bigr).
\end{align*}
Here we used that $\|a_0\|_2,\|b_0\|_2\leq1$.
Combining this estimate with \eqref{rh7:eq:vanishing} proves
our claim.

Assume now that \eqref{rh7:eq:concentration} fails. Then one can
find a sequence $(u_k)_k\subseteq\mathscr U(C)$ such that
$\|P_{FEF}(u_k)\|_2\to0$ for every finite subset
$F\subseteq\Gamma$. By approximating $x,y\in R$ in $\|\cdot\|_2$
by Fourier polynomials, it follows that
$\|P_{FEF}(xu_ky)\|_2\to0$ for every $x,y\in R$ and every finite
subset $F\subseteq\Gamma$.

Fix $\varepsilon>0$ and let $F$ and $c$ be given by
\eqref{rh7:eq:upper}. Fix also $n\geq1$. Using the preceding
observation inductively, one can find $a_1,\ldots,a_n\in
\mathscr U(C)$ such that
$\|P_{FEF}(a_i^*a_k)\|_2<\varepsilon/(2c)$ for all $i\ne k$.
Thus, for every $i\ne k$, one can find a Fourier polynomial
$a_{ik}$ supported on $\Gamma\setminus FEF$ such that
$\|a_{ik}\|_2\leq1$ and
$\|a_i^*a_k-a_{ik}\|_2<\varepsilon/c$.

Let $C_0=1+\max_{i\ne k}\|a_{ik}\|_\infty^2$, where we take
$n\geq2$. Arguing similarly, one can find
$b_1,\ldots,b_n\in\mathscr U(C)$ and Fourier polynomials
$b_{jl}$ supported on $\Gamma\setminus FEF$ such that
$\|b_{jl}\|_2\leq1$ and
$\|b_j^*b_l-b_{jl}\|_2<\varepsilon/(cC_0)$ for all $j\ne l$.
Hence, by \eqref{rh7:eq:upper}, for all $i\ne k,\ j\ne l$ we have
\[
 \limsup_{m\to\infty}|T_m(a_i^*a_k,b_j^*b_l)|
 \leq3\varepsilon.
 \]

On the other hand, applying Lemma~\ref{rh7:lem:average-unitaries}
to $w_m$ and $z$ and using that $|T_m(a,b)|\leq1$, we obtain
\begin{align*}
 \tau(z)^4
 \leq\limsup_{m\to\infty}\frac1{n^4}
 \sum_{i,j,k,l=1}^n|T_m(a_i^*a_k,b_j^*b_l)|\leq3\varepsilon+\frac2n.
\end{align*}
Letting $n\to\infty$ and then $\varepsilon\to0$ gives a
contradiction.

The last assertion follows from \eqref{rh7:eq:concentration}
and Popa's intertwining criterion.
\end{proof}

\subsection{Proof of Theorem~\ref{rh7:thm:main}}
\label{sec:rh-uniqueness-seven}

Throughout this subsection let $G$ be a finitely generated
non-elementary group hyperbolic relative to a nonempty finite
family $\mathcal H$ of proper exact subgroups. We retain the
notation of Section~\ref{sec:cartan-transfer} and for every
$H\in\mathcal H$ let $P_H=A\rtimes H$.

Recall that $G$ is exact by \cite[Corollary~3]{OzRel}.
Moreover, by \cite[Proposition~4.28]{DGOrot}, every
$H\in\mathcal H$ is hyperbolically embedded in $G$ and hence
satisfies \eqref{rh7:eq:sep} with $E=H$.

We begin by verifying condition \textup{(b)} of
Corollary~\ref{cor:cartan6-criterion}.

\begin{proposition}\label{rh7:prop:commute}
Suppose that $\vN(J)\prec_M P_H$ for some nonamenable subgroup
$J\leqslant K$ and some $H\in\mathcal H$. Then $A\sim_u B$.

In particular, if $K$ contains two commuting nonamenable
subgroups, then $A\sim_u B$.
\end{proposition}

\begin{proof}
Since $J$ is nonamenable, by
Lemma~\ref{cartan6:lem:group} we have $\vN(J)\nprec_M A$.
Moreover, the group $\mathcal V=\{v_j\,|\,j\in J\}$ normalizes
$B$ and $\mathcal V''=\vN(J)$. Thus, applying
Proposition~\ref{rh7:prop:word} with $C=B$ and $E=H$, we obtain
$B\prec_M P_H$.

On the other hand, as in the proof of
Corollary~\ref{cor:rh-prime-five}, by almost malnormality of $H$
in $G$ one can find a sequence $(g_n)_n\subseteq G$ such that
$|g_nHg_n^{-1}\cap g_mHg_m^{-1}|<\infty$ for all $n\ne m$.
Since $B$ is regular in $M$, Lemma~\ref{lem:mcg-regular-five}
gives $B\prec_M A$. Hence $A\sim_u B$ by
\cite[Theorem~A.1]{PopaBetti}.

For the second assertion, let $J_1,J_2\leqslant K$ be two
commuting nonamenable subgroups. Since
$\vN(J_2)\subseteq\vN(J_1)'\cap M$, the latter algebra is
nonamenable. Moreover, $\vN(J_1)$ is diffuse by
Lemma~\ref{cartan6:lem:group}. Since $G$ is exact and $A$ is
abelian, the reduced crossed product $A\rtimes_r G$ is exact
and hence locally reflexive. Thus, applying
Corollary~\ref{cor:rh-solidity-five}, we obtain
$\vN(J_1)\prec_M P_H$ for some $H\in\mathcal H$.
The conclusion follows from the first part.
\end{proof}

\noindent For further use we record the following observation
(cf.\ \cite[Lemma~10.2]{IPV}). For every von Neumann subalgebra
$P\subseteq M$ we have
\begin{equation}\label{rh7:eq:diagonal}
 \Delta(M)\prec_N P\bar\otimes M
 \quad\text{or}\quad
 \Delta(M)\prec_N M\bar\otimes P
 \quad\Longrightarrow\quad
 \vN(K)\prec_M P.
\end{equation}
Indeed, otherwise by \cite[Theorem~2.1]{Vaes} one can find
a sequence $(k_n)_n\subseteq K$ so that
$\|E_P(xv_{k_n}y)\|_2\to0$ for all $x,y\in M$.
Since $\Delta(v_{k_n})=v_{k_n}\otimes v_{k_n}$, for every
$x_1,x_2,y_1,y_2\in M$ we have
\begin{align*}
 &\|E_{P\bar\otimes M}((x_1\otimes x_2)
 \Delta(v_{k_n})(y_1\otimes y_2))\|_2=\|E_P(x_1v_{k_n}y_1)\|_2
          \|x_2v_{k_n}y_2\|_2\to 0.
\end{align*}
The same holds with $P\bar\otimes M$ replaced by
$M\bar\otimes P$. By density and Theorem~\ref{corner}, we obtain
$\Delta(M)\nprec_N P\bar\otimes M$ and
$\Delta(M)\nprec_N M\bar\otimes P$, a contradiction.

For every $H\in\mathcal H$ denote by
$S_{\ell,H}=P_H\bar\otimes M$ and
$S_{r,H}=M\bar\otimes P_H$. Notice that for every
$i\in\{\ell,r\}$ we have $N=D_i\rtimes G$ and
$S_{i,H}=D_i\rtimes H$, where $G$ acts trivially on the
corresponding copy of $M$.

We are now ready to establish the following intertwining
criterion for unitary conjugacy of the group measure space
Cartan subalgebras.

\begin{theorem}\label{rh7:thm:second}
Let $G$ be a countable non-elementary group hyperbolic relative
to a nonempty finite family $\mathcal H$ of proper exact
subgroups. Then the five conditions in
Corollary~\ref{cor:cartan6-criterion} are equivalent.
Moreover, for every $H\in\mathcal H$ these conditions are
equivalent to each of the following.
\begin{enumerate}
\item[\textup{(vi)}] $\Delta(A)\prec_N P_H\bar\otimes M$.
\item[\textup{(vii)}] $\Delta(A)\prec_N M\bar\otimes P_H$.
\end{enumerate}
\end{theorem}

\begin{proof}
If $G$ is infinitely generated, then
Proposition~\ref{rh7:prop:afp} gives $A\sim_u B$ and hence all
seven conditions hold. Thus we may assume that $G$ is finitely
generated.

By Theorem~\ref{rh7:thm:amen} and
Proposition~\ref{rh7:prop:commute}, both assumptions
\textup{(a)} and \textup{(b)} of
Corollary~\ref{cor:cartan6-criterion} hold. Thus
\textup{(i)}--\textup{(v)} are equivalent.
Clearly, \textup{(v)} implies both \textup{(vi)} and
\textup{(vii)}.

Conversely, assume that $\Delta(A)\prec_N S_{i,H}$ for some
$i\in\{\ell,r\}$. If $\Delta(A)\prec_N D_i$, the conclusion
follows from the preceding equivalences. Thus we may assume
that $\Delta(A)\nprec_N D_i$.

Since $H$ is almost malnormal in $G$, applying
\cite[Lemma~6.3]{Vaes} to the inclusion
$\Delta(A)\subseteq N=D_i\rtimes G$, we obtain
$\mathcal N_N(\Delta(A))''\prec_N S_{i,H}$.
Moreover, since $A$ is regular in $M$, we have
\[
 \Delta(M)=\Delta(\mathcal N_M(A))''
 \subseteq\mathcal N_N(\Delta(A))''.
\]
Consequently, $\Delta(M)\prec_N S_{i,H}$ and hence
$\vN(K)\prec_M P_H$ by \eqref{rh7:eq:diagonal}.

Finally, notice that $K$ is nonamenable. Indeed, otherwise
$M=B\rtimes K$ would be amenable, contradicting the
nonamenability of $\vN(G)\subseteq M$.
Thus Proposition~\ref{rh7:prop:commute} applied to $J=K$
gives $A\sim_u B$, as desired.
\end{proof}

\noindent We are now ready to prove the main result of this
section.

\begin{proof}[Proof of Theorem~\ref{rh7:thm:main}]
By Proposition~\ref{rh7:prop:afp} we may assume that $G$ is
finitely generated. Identifying the two group measure space
decompositions via $\theta$, write $M=A\rtimes G=B\rtimes K$.

Let $J_1,J_2\leqslant G$ be two commuting nonamenable subgroups
and let $Q=\Delta(\vN(J_1))$. Since
$J_2\leqslant C_G(J_1)$, by Lemma~\ref{cartan6:lem:legs}
one can find $i\in\{\ell,r\}$ and $H\in\mathcal H$ such that
\begin{equation}\label{rh7:eq:final-localization}
 Q\prec_N S_{i,H}\qquad\text{and}\qquad Q\nprec_N D_i.
\end{equation}
On the other hand, the group
$\mathcal V=\{\Delta(u_j)\,|\,j\in J_1\}$ normalizes
$\Delta(A)$ and $\mathcal V''=Q$. Thus, viewing
$N=D_i\rtimes G$ and applying
Proposition~\ref{rh7:prop:word} with $C=\Delta(A)$ and $E=H$,
by \eqref{rh7:eq:final-localization} we obtain
$\Delta(A)\prec_N S_{i,H}$.
The conclusion now follows from Theorem~\ref{rh7:thm:second}.
\end{proof}

\section{Uniqueness of group measure space Cartan subalgebras
for mapping class groups}
\label{sec:mcg-cartan-eight}

In this section we establish the mapping class group case of
Theorem~\ref{intro:e}. Throughout this section let $S_g$ be a
closed, connected, orientable surface of genus $g\geq3$ and denote
by $\mathcal C=\mathcal C(S_g)$ its curve graph.

\begin{theorem}\label{mcg8:main}
Let $G\leqslant\operatorname{Mod}(S_g)$ be a subgroup acting
nonelementarily on $\mathcal C$. Assume that $G$ contains two
commuting nonamenable subgroups.

Then for every free ergodic p.m.p.\ action
$G\curvearrowright(X,\mu)$ the associated $\mathrm{II}_1$ factor
$M=L^\infty(X)\rtimes G$ admits a unique group measure space
Cartan subalgebra up to unitary conjugacy.

More precisely, for every free ergodic p.m.p.\ action
$K\curvearrowright(Y,\eta)$ of a countable group $K$ and every
$\ast$-isomorphism $\theta:L^\infty(Y)\rtimes K\to M$, one can
find a unitary $u\in\mathscr U(M)$ such that
$uL^\infty(X)u^*=\theta(L^\infty(Y))$.
\end{theorem}

\noindent In particular, Theorem~\ref{mcg8:main} applies to
$\operatorname{Mod}(S_g)$ and all its finite-index subgroups,
as well as to the Torelli group and the Johnson kernel, as we
will see at the end of this section.

Recall that Horbez, Huang and L\'ecureux showed in
\cite[Corollary~3.8]{HHL} that every subgroup of
$\operatorname{Mod}(S_g)$ acting nonelementarily on $\mathcal C$
is properly proximal. Thus, by the results of Boutonnet, Ioana
and Peterson \cite[Theorem~1.4]{BIP}, for every free ergodic
weakly compact p.m.p.\ action of such a group, the associated
von Neumann algebra admits a unique weakly compact Cartan
subalgebra up to unitary conjugacy.
Under the additional assumption that $G$ contains two commuting
nonamenable subgroups, Theorem~\ref{mcg8:main} establishes
uniqueness among group measure space Cartan subalgebras without
imposing any weak compactness assumptions on either of the
actions.

The proof follows the general strategy developed in
Section~\ref{sec:rh-cartan-seven}. However, unlike peripheral
subgroups of relatively hyperbolic groups, stabilizers of curves
in mapping class groups need not be almost malnormal and can
even have infinite height. To overcome this difficulty, we
exploit the acylindricity of the action on the curve graph
together with the localization results obtained in
Section~\ref{sec:examples}.

Throughout this section we retain the notation of
Section~\ref{sec:cartan-transfer}. For every $c\in\mathcal C$
and $R\geq0$, denote by $\Sigma_c=\Stab_G(c)$,
$P_c=A\rtimes\Sigma_c$ and
$E_R(c)=\{s\in G\,|\,d(c,sc)\leq R\}$.

\subsection{Curve stabilizers and localization of normalized
abelian subalgebras}

We begin by observing that, as in the proof of
Theorem~\ref{thm:mcg-prime-five}, for every $c\in\mathcal C$
one can find a sequence $(g_n)_n\subseteq G$ such that
$|g_n\Sigma_cg_n^{-1}\cap g_m\Sigma_cg_m^{-1}|<\infty$
for all $n\ne m$. Thus, by Lemma~\ref{lem:mcg-regular-five},
for every regular von Neumann subalgebra $V\subseteq M$ we have
\begin{equation}\label{mcg8:reg}
 V\prec_M P_c\quad\Longrightarrow\quad V\prec_M A.
\end{equation}

On the other hand, as observed after the proof of
Theorem~\ref{thm:mcg-prime-five}, curve stabilizers in the full
mapping class group can have infinite height. In particular,
condition \eqref{rh7:eq:sep} need not hold for
$H=E=\Sigma_c$. However, using the acylindricity of the action
on the curve graph, we show that this condition holds for
$H=\Sigma_c$ and $E=E_R(c)$ whenever $R>0$ is sufficiently large.

More generally, we establish the following analogue of
\cite[Corollary~2.6]{CTY} for point stabilizers of acylindrical
actions on hyperbolic graphs. The result follows readily from
standard estimates in hyperbolic geometry.

\begin{lemma}\label{mcg8:word}
Let $G$ act acylindrically on a hyperbolic graph $X$.
Then one can find $R_0>0$ such that for every vertex $c\in X$
and every finite subset $F\subseteq G\setminus E_{R_0}(c)$,
one can find a finite subset $L\subseteq\Sigma_c$ such that
for every $n\geq1$ we have
\begin{equation}\label{mcg8:eq:separation}
 h_1s_1h_2s_2\cdots h_ns_n\ne e
 \qquad\text{for all }s_i\in F,\ h_i\in\Sigma_c\setminus L.
\end{equation}
Here $\Sigma_c=\Stab_G(c)$ and
$E_R(c)=\{s\in G\,|\,d(c,sc)\leq R\}$.
\end{lemma}

\begin{proof}
Let $\delta>0$ be a hyperbolicity constant for $X$.
By acylindricity, one can find an integer $r\geq1$ such that
whenever $x,y\in X$ satisfy $d(x,y)\geq r$, the set
$\{g\in G\,|\,d(x,gx)\leq8\delta,\ d(y,gy)\leq8\delta\}$
is finite. Let $R_0=2r+18\delta+1$.

Fix $c\in X$ and a finite subset
$F\subseteq G\setminus E_{R_0}(c)$. For every
$s\in F\cup F^{-1}$ choose a vertex $p_s$ on a geodesic
from $c$ to $sc$ satisfying $d(c,p_s)=r$. Let
\[
 L=\bigcup_{s,t\in F}
 \{h\in\Sigma_c\,|\,d(p_{s^{-1}},hp_t)\leq4\delta\}.
\]
Notice that $L$ is finite. Indeed, if $h,h_0\in\Sigma_c$
belong to the same set in the above union, then
$h_0^{-1}h$ fixes $c$ and
$d(p_t,h_0^{-1}hp_t)\leq8\delta$. Thus the assertion
follows from the choice of $r$.

Moreover, by \cite[Lemma~2.3(b)]{Osin}, we have
\begin{equation}\label{mcg8:eq:turn}
 (s^{-1}c\mid htc)_c<r
 \qquad\text{for all }s,t\in F,\ h\in\Sigma_c\setminus L.
\end{equation}
Indeed, otherwise $d(p_{s^{-1}},hp_t)\leq4\delta$,
contradicting the choice of $L$.

Now let $s_1,\ldots,s_n\in F$ and
$h_1,\ldots,h_n\in\Sigma_c\setminus L$.
Let $x_0=c$ and $x_i=h_1s_1\cdots h_is_ic$ for
$1\leq i\leq n$. Since each $h_i$ fixes $c$, we have
$d(x_{i-1},x_i)=d(c,s_ic)>R_0$. Moreover, by
\eqref{mcg8:eq:turn}, for every $1\leq i<n$ we have
\begin{align*}
 2(x_{i-1}\mid x_{i+1})_{x_i}
 &=2(s_i^{-1}c\mid h_{i+1}s_{i+1}c)_c\\
 &<2r<\min\{d(x_{i-1},x_i),d(x_i,x_{i+1})\}
          -18\delta-1.
\end{align*}
Thus, by \cite[Lemma~2.1 and Remark~2.2]{Osin}, we obtain
$d(c,h_1s_1\cdots h_ns_nc)=d(x_0,x_n)\geq n$,
which proves the assertion.
\end{proof}

\noindent Combining the preceding lemma with
Proposition~\ref{rh7:prop:word} and the results of
Section~\ref{sec:examples}, we obtain the following
localization result.

\begin{proposition}\label{mcg8:transfer}
Let $G\leqslant\operatorname{Mod}(S_g)$ be a subgroup and let
$G\curvearrowright(D,\tau_D)$ be a trace-preserving action on
a finite von Neumann algebra with separable predual.
Let $R=D\rtimes G$, let $C\subseteq pRp$ be an abelian von
Neumann subalgebra and let
$\mathcal V\subseteq\mathcal N_{pRp}(C)$ be a subgroup.
Assume that $Q=\mathcal V''$ satisfies
$Q\prec_R D\rtimes\Sigma_c$ for some $c\in\mathcal C$
and $Q\nprec_R D$. Then $C\prec_R D\rtimes\Sigma_d$
for some $d\in\mathcal C$.
\end{proposition}

\begin{proof}
By \cite[Theorem~1.1]{MMcurve} and
\cite[Theorem~1.3]{Bow}, the action of $G$ on the hyperbolic
curve graph $\mathcal C$ is acylindrical. Thus, by
Lemma~\ref{mcg8:word}, condition \eqref{rh7:eq:sep} holds
for $H=\Sigma_c$ and $E=E_{R_0}(c)$.

Applying Proposition~\ref{rh7:prop:word}, one can find a finite
subset $F\subseteq G$ and $\delta>0$ such that
\[
 \inf_{a\in\mathscr U(C)}
 \|P_{FE_{R_0}(c)F}(a)\|_2\geq\delta.
\]
Since $FE_{R_0}(c)F\subseteq E_{R_1}(c)$, where
$R_1=R_0+2\max_{s\in F}d(c,sc)$, the conclusion follows
from Corollary~\ref{cor:mcg-escape-five}.
\end{proof}

\subsection{Intertwining of normalizers}

In this subsection we establish an analogue of
\cite[Lemma~6.3]{Vaes} for crossed products by subgroups of
mapping class groups. The main difficulty here is that curve
stabilizers need not be almost malnormal. However, using
acylindricity, we obtain a uniform bound on the displacement
of the Fourier supports of certain compressions of the
normalizing unitaries. This will allow us to apply
Corollary~\ref{cor:mcg-escape-five} to obtain the desired
intertwining result.

\begin{proposition}\label{mcg8:upgrade}
Let $G\leqslant\operatorname{Mod}(S_g)$ be a subgroup and let
$G\curvearrowright(D,\tau_D)$ be a trace-preserving action on
a finite von Neumann algebra with separable predual.
Let $R=D\rtimes G$, let $p\in R$ be a nonzero projection and
let $C\subseteq pRp$ be a von Neumann subalgebra.
Assume that $C\prec_R D\rtimes\Sigma_c$ for some
$c\in\mathcal C$ and $C\nprec_R D$. Then
$\mathcal N_{pRp}(C)''\prec_R D\rtimes\Sigma_d$
for some $d\in\mathcal C$.
\end{proposition}

\begin{proof}
We follow the proof of \cite[Lemma~6.3]{Vaes}.
Let $\Sigma=\Sigma_c$, $S=D\rtimes\Sigma$ and
$P=\mathcal N_{pRp}(C)''$.
By acylindricity \cite[Theorem~1.3]{Bow}, one can find
$L_0>0$ such that
\begin{equation}\label{mcg8:eq:almostmalnormal}
 |\Sigma\cap g\Sigma g^{-1}|<\infty
 \qquad\text{for all }g\in G\setminus E_{L_0}(c).
\end{equation}

Since $C\prec_R S$ and $C\nprec_R D$, by
\cite[Remark~3.8]{VaesComm} one can find an integer $k\geq1$,
a projection $q\in\mathbb M_k(S)$, a nonzero partial isometry
$v\in\mathbb M_{1,k}(pR)q$ and a unital normal
$\ast$-homomorphism $\theta:C\to q\mathbb M_k(S)q$ such that
$av=v\theta(a)$ for all $a\in C$ and
$\theta(C)\nprec_{\mathbb M_k(S)}\mathbb M_k(D)$.
Thus, by \cite[Theorem~2.1]{Vaes}, one can find a sequence
$(a_n)_n\subseteq\mathscr U(C)$ such that
$\|P_F(\theta(a_n))\|_2\to0$ for every finite subset
$F\subseteq\Sigma$. Here and throughout the proof we extend
the Fourier projections to matrices entrywise.

We claim that
\begin{equation}\label{mcg8:eq:normalizersupport}
 P_{E_{L_0}(c)}(v^*xv)=v^*xv
 \qquad\text{for every }x\in P.
\end{equation}
To this end, fix $g\in G\setminus E_{L_0}(c)$. We first
observe that
\begin{equation}\label{mcg8:eq:cosetvanishing}
 \lim_{n\to\infty}\|P_{g\Sigma}(\theta(a_n)y)\|_2=0
 \qquad\text{for every }y\in\mathbb M_k(R).
\end{equation}
Indeed, by linearity and $\|\cdot\|_2$-approximation, it
suffices to consider $y=bU_t$, where $b\in\mathbb M_k(D)$
and $t\in G$. Since the Fourier support of $\theta(a_n)$
is contained in $\Sigma$, we have
\begin{align*}
 \|P_{g\Sigma}(\theta(a_n)bU_t)\|_2
 =\|P_{\Sigma\cap g\Sigma t^{-1}}(\theta(a_n))bU_t\|_2\leq\|b\|_\infty
 \|P_{\Sigma\cap g\Sigma t^{-1}}(\theta(a_n))\|_2
 \to 0.
\end{align*}
Here we used that $\Sigma\cap g\Sigma t^{-1}$ is finite,
as whenever nonempty it is a right coset of
$\Sigma\cap g\Sigma g^{-1}$, which is finite by
\eqref{mcg8:eq:almostmalnormal}.

Now let $w\in\mathcal N_{pRp}(C)$ and let $y=v^*wv$.
Notice that $\theta(a)y=y\theta(w^*aw)$ for every $a\in C$.
Since $P_{g\Sigma}$ is right $\mathbb M_k(S)$-modular and
$y=yq$, using \eqref{mcg8:eq:cosetvanishing} we obtain
\begin{align*}
 \|P_{g\Sigma}(y)\|_2
 &=\|P_{g\Sigma}(y)\theta(w^*a_nw)\|_2=\|P_{g\Sigma}(y\theta(w^*a_nw))\|_2=\|P_{g\Sigma}(\theta(a_n)y)\|_2\to0.
\end{align*}
Thus $P_{g\Sigma}(v^*wv)=0$ for every
$g\in G\setminus E_{L_0}(c)$.
Since the linear span of $\mathcal N_{pRp}(C)$ is
$\|\cdot\|_2$-dense in $P$, this proves
\eqref{mcg8:eq:normalizersupport}.

Assume now by contradiction that
$P\nprec_R D\rtimes\Sigma_d$ for every $d\in\mathcal C$.
By Corollary~\ref{cor:mcg-escape-five}, one can find a
sequence $(u_n)_n\subseteq\mathscr U(P)$ such that
$\|P_{E_{L_0}(c)}(xu_ny)\|_2\to0$ for all $x,y\in R$.
Using \eqref{mcg8:eq:normalizersupport}, for every fixed
$m\geq1$ we obtain
\[
 \|v^*u_nu_m^*v\|_2
 =\|P_{E_{L_0}(c)}(v^*u_nu_m^*v)\|_2\to 0.
\]
Let $e=vv^*$ and let $z$ be a weak limit point of
$(u_n^*eu_n)_n$. Since
\begin{align*}
 \tau(u_n^*eu_nu_m^*eu_m)
 =\|v^*u_nu_m^*v\|_2^2\to 0,
\end{align*}
we have $\tau(zu_m^*eu_m)=0$ for every $m\geq1$.
Passing again to the weak limit along the same subsequence
gives $\tau(z^2)=0$, contradicting
$\tau(z)=\tau(e)>0$. This finishes the proof.
\end{proof}

\subsection{Amenable intermediate von Neumann algebras}

In this subsection we verify condition \textup{(a)} of
Corollary~\ref{cor:cartan6-criterion}. To this end, we first
establish the following intertwining result for intersections
of subequivalence relations.

Let $\mathcal R$ be the orbit equivalence relation associated
with the action $G\curvearrowright(X,\mu)$ and identify
$M=\vN(\mathcal R)$. For every subgroup $J\leqslant G$, denote
by $\mathcal R_J$ the orbit equivalence relation associated with
the restriction $J\curvearrowright(X,\mu)$. Also, for every
subequivalence relation $\mathcal S\subseteq\mathcal R$ and
$g\in G$, let $\mathcal S^g=(g\times g)(\mathcal S)$.

\begin{lemma}\label{mcg8:rows}
Let $B_0\subseteq M$ be a regular von Neumann subalgebra and
let $\mathcal S\subseteq\mathcal R$ be a subequivalence relation
such that $B_0\prec_M\vN(\mathcal S)$.

Then one can find a measurable subset $Z\subseteq X$ of positive
measure satisfying the following property. Whenever
$g_1,\ldots,g_k\in G$, $V\subseteq\bigcap_{j=1}^k g_jZ$ is a
measurable subset of positive measure and $J\leqslant G$ is a
subgroup such that
\begin{equation}\label{mcg8:eq:intersection}
 \left(\bigcap_{j=1}^k\mathcal S^{g_j}\right)|_V
 \subseteq\mathcal R_J|_V,
\end{equation}
up to null sets, we have $B_0\prec_M A\rtimes J$.
\end{lemma}

\begin{proof}
Let $P=\vN(\mathcal S)$. Since $B_0\prec_M P$, by the matrix
formulation of Theorem~\ref{corner} one can find an integer
$d\geq1$, a normal $\ast$-homomorphism
$\theta:B_0\to\mathbb M_d(P)$ and a nonzero partial isometry
$v=(v_1,\ldots,v_d)\in\mathbb M_{1,d}(M)$ such that
$bv=v\theta(b)$ for all $b\in B_0$.

Consider the closed subspace
$\mathcal K=\overline{\operatorname{span}}^{\|\cdot\|_2}
\{wv_i a\,|\,w\in\mathcal N_M(B_0),\ a\in P,\ 1\leq i\leq d\}$
of $L^2(M)$. Since $B_0$ is regular in $M$, it follows that
$\mathcal K$ is an $M$--$P$ subbimodule of $L^2(M)$. Thus
$\mathcal K=L^2(M)z$ for some nonzero projection
$z\in P'\cap M\subseteq A$. Let $Z\subseteq X$ be a measurable
subset such that $z=1_Z$.

We claim that for every measurable subset $W\subseteq Z$ and
every $\varepsilon>0$ one can find a finite subset $F\subseteq G$
such that
\begin{equation}\label{mcg8:eq:uniform}
 \sup_{u\in\mathscr U(B_0)}
 \operatorname{dist}_2\left(u1_W,
       \sum_{s\in F}u_sL^2(P)\right)<\varepsilon.
\end{equation}
Indeed, since $1_W\in\mathcal K$, we can approximate $1_W$ in
$\|\cdot\|_2$ by finite sums of elements of the form $wv_i a$
as above. Moreover, for every $u\in\mathscr U(B_0)$ we have
\[
 uwv_i a
 =w(w^*uw)v_i a
 =\sum_{j=1}^d wv_j\theta(w^*uw)_{ji}a.
\]
Since $\|\theta(w^*uw)_{ji}\|_\infty\leq1$, approximating
each $wv_j$ in $\|\cdot\|_2$ by a finite Fourier polynomial
gives \eqref{mcg8:eq:uniform}.

Notice that replacing $v$ by $vu_g^*$ in the preceding argument
replaces $P$ by $u_gPu_g^*=\vN(\mathcal S^g)$ and $Z$ by $gZ$.

Now let $g_1,\ldots,g_k$, $V$ and $J$ be as in the statement.
We identify $L^2(M)$ with $L^2(\mathcal R)$, where we write
$(y,x)\in\mathcal R$ with $x$ the source and $y$ the range.
In particular, right multiplication by $1_V$ corresponds to
restriction to $x\in V$.

Applying \eqref{mcg8:eq:uniform} to each of the subequivalence
relations $\mathcal S^{g_j}$ and $W=V$, one can find a finite
subset $F\subseteq G$ such that, for every $u\in\mathscr U(B_0)$,
the squared $L^2$-norm of $u1_V$ outside the set
\[
 \mathcal W=\bigcup_{\mathbf s\in F^k}\mathcal W_{\mathbf s},
 \qquad
 \mathcal W_{\mathbf s}
 =\{(y,x)\in\mathcal R\,|\,x\in V,\
 (s_j^{-1}y,x)\in\mathcal S^{g_j},\ 1\leq j\leq k\}
\]
is less than $\mu(V)/2$. Here we used the fact that
$u_sL^2(\vN(\mathcal S^{g_j}))$ consists of the functions
supported on
$\{(y,x)\in\mathcal R\,|\,(s^{-1}y,x)\in\mathcal S^{g_j}\}$.

Fix $\mathbf s\in F^k$. Notice that if
$(y,x),(y,x')\in\mathcal W_{\mathbf s}$, then
$(x,x')\in\bigcap_{j=1}^k\mathcal S^{g_j}$ and $x,x'\in V$.
Hence, by \eqref{mcg8:eq:intersection}, we have
$(x,x')\in\mathcal R_J$.

Enumerating $G$, for every $y$ for which the corresponding
fiber of $\mathcal W_{\mathbf s}$ is nonempty, let $t(y)$ be
the first element of $G$ such that
$(y,t(y)^{-1}y)\in\mathcal W_{\mathbf s}$. Then $y\mapsto t(y)$
is measurable and, by the preceding observation and freeness
of the action, we have
\[
 (y,h^{-1}y)\in\mathcal W_{\mathbf s}
 \quad\Longrightarrow\quad h\in t(y)J.
\]

Assume by contradiction that $B_0\nprec_M A\rtimes J$ and
let $(u_n)_n\subseteq\mathscr U(B_0)$ be a sequence given by
Theorem~\ref{corner}. For every $t\in G$ we have
\begin{align*}
 \int_{\{y\,|\,t(y)=t\}}
 \sum_{\{x\,|\,(y,x)\in\mathcal W_{\mathbf s}\}}
       |(u_n1_V)(y,x)|^2\,d\mu(y)
 \leq\|P_{tJ}(u_n1_V)\|_2^2=\|E_{A\rtimes J}(u_t^*u_n1_V)\|_2^2\to0.
\end{align*}
On the other hand, since
$\sum_{x\sim_{\mathcal R}y}|(u_n1_V)(y,x)|^2
=E_A(u_n1_Vu_n^*)(y)\leq1$, the left hand side is bounded
by $\mu(\{y\,|\,t(y)=t\})$. Thus, summing over $t\in G$
and using dominated convergence, we obtain
$\|1_{\mathcal W_{\mathbf s}}(u_n1_V)\|_2\to0$.

Since $F^k$ is finite, it follows that
$\|1_{\mathcal W}(u_n1_V)\|_2\to0$, contradicting the choice
of $\mathcal W$ and the fact that
$\|u_n1_V\|_2^2=\mu(V)$.
\end{proof}

\noindent Combining the preceding lemma with several results
of Kida on the action of the mapping class group on the space
of projective measured foliations and the boundary of the curve
graph, we obtain the following result.

\begin{proposition}\label{mcg8:amen}
Let $B_0\subseteq M$ be a Cartan subalgebra. Assume that
one can find an amenable von Neumann subalgebra
$A\subseteq P\subseteq M$ such that $B_0\prec_M P$.
Then $B_0\sim_u A$.

In particular, if $A\prec_M B\rtimes\Lambda$ for some amenable
subgroup $\Lambda\leqslant K$, then $A\sim_u B$.
\end{proposition}

\begin{proof}
Assume by contradiction that $B_0\not\sim_u A$. By Popa's
conjugacy criterion for Cartan subalgebras
\cite[Theorem~A.1]{PopaBetti}, we have $B_0\nprec_M A$.
Thus, by \eqref{mcg8:reg}, we have
$B_0\nprec_M P_c$ for every $c\in\mathcal C$.

By the correspondence between intermediate von Neumann
algebras and subequivalence relations, we have
$P=\vN(\mathcal S)$ for some amenable subequivalence relation
$\mathcal S\subseteq\mathcal R$. Let $Z\subseteq X$ be the
measurable subset given by Lemma~\ref{mcg8:rows} and let
$\rho:\mathcal R\to G$ be the canonical cocycle given by
$\rho(sx,x)=s$.

For every nonempty finite subset $F\subseteq G$, let
$Z_F=\bigcap_{s\in F}sZ$ and
$\mathcal T_F=(\bigcap_{s\in F}\mathcal S^s)|_{Z_F}$.
Also, denote by $\mathcal F(\mathcal C)$ the collection of
all nonempty finite subsets of the vertex set of $\mathcal C$.

We first claim that for every such $F$ and every measurable
subset $V\subseteq Z_F$ of positive measure, one cannot find
a measurable map $\varphi:V\to\mathcal F(\mathcal C)$ satisfying
\begin{equation}\label{mcg8:eq:field}
 \varphi(y)=\rho(y,x)\varphi(x)
 \qquad\text{for a.e.\ }(y,x)\in\mathcal T_F|_V.
\end{equation}

Indeed, since $\mathcal F(\mathcal C)$ is countable, after
restricting $V$ to a measurable subset of positive measure,
we may assume that $\varphi(x)=D$ for a.e.\ $x\in V$, for
some $D\in\mathcal F(\mathcal C)$. Let $J=\Stab_G(D)$ be
the setwise stabilizer of $D$. By \eqref{mcg8:eq:field},
we have $\mathcal T_F|_V\subseteq\mathcal R_J|_V$ and therefore
Lemma~\ref{mcg8:rows} gives $B_0\prec_M A\rtimes J$.
Since $[J:J\cap\Sigma_c]<\infty$ for every $c\in D$,
Lemma~\ref{lem:finite-index-intertwining} implies that
$B_0\prec_M P_c$, a contradiction.

Notice that the same conclusion holds if
$\mathcal F(\mathcal C)$ is replaced by
$\operatorname{Prob}(\mathcal F(\mathcal C))$. Indeed, to
every probability measure on $\mathcal F(\mathcal C)$ we
can associate the union of all its atoms of maximal mass.
This gives a $G$-equivariant Borel map from
$\operatorname{Prob}(\mathcal F(\mathcal C))$ into
$\mathcal F(\mathcal C)$.

Let $\mathcal{PMF}$ denote the space of projective measured
foliations on $S_g$ and let $\mathcal{MIN}\subseteq\mathcal{PMF}$
denote the subset of minimal foliations. Since $\mathcal S$
is amenable, by \cite[Proposition~4.14]{Kidasurvey} one can
find a measurable map $x\mapsto\nu_x$ from $X$ into
$\operatorname{Prob}(\mathcal{PMF})$ such that
$\nu_y=\rho(y,x)_*\nu_x$ for a.e.\ $(y,x)\in\mathcal S$.

Recall that by \cite[proof of Lemma~5.6]{Kidasurvey} one can
find a $G$-equivariant Borel map from
$\mathcal{PMF}\setminus\mathcal{MIN}$ into the collection of
nonempty multicurves on $S_g$. Thus, if
$\nu_x(\mathcal{PMF}\setminus\mathcal{MIN})>0$ on a measurable
subset $V\subseteq Z$ of positive measure, restricting and
normalizing these measures and then taking their pushforwards
under this map gives an $\mathcal S|_V$-equivariant measurable
map into $\operatorname{Prob}(\mathcal F(\mathcal C))$.
This contradicts our claim applied to $F=\{e\}$.

Consequently, $\nu_x(\mathcal{MIN})=1$ for a.e.\ $x\in Z$.
Using the canonical $G$-equivariant map
$\mathcal{MIN}\to\partial\mathcal C$
(see \cite[Subsection~5.2]{Kidasurvey}), we obtain a measurable
map $x\mapsto\lambda_x$ from $Z$ into
$\operatorname{Prob}(\partial\mathcal C)$ satisfying
$\lambda_y=\rho(y,x)_*\lambda_x$ for a.e.\
$(y,x)\in\mathcal S|_Z$.

Now fix a nonempty finite subset $F\subseteq G$ such that
$\mu(Z_F)>0$. For every $x\in Z_F$ let
$\lambda_x^F=|F|^{-1}\sum_{s\in F}s_*\lambda_{s^{-1}x}$.
Since $\rho(s^{-1}y,s^{-1}x)=s^{-1}\rho(y,x)s$, for a.e.\
$(y,x)\in\mathcal T_F$ we have
\begin{align*}
 \lambda_y^F
 &=\frac1{|F|}\sum_{s\in F}
 s_*\bigl(\rho(s^{-1}y,s^{-1}x)_*\lambda_{s^{-1}x}\bigr)\\
 &=\rho(y,x)_*\lambda_x^F.
\end{align*}

We claim that
\begin{equation}\label{mcg8:eq:twopoints}
 |\operatorname{supp}(\lambda_x^F)|\leq2
 \qquad\text{for a.e.\ }x\in Z_F.
\end{equation}
Indeed, let $(\partial\mathcal C)^{(3)}$ denote the set of
ordered triples of pairwise distinct points of
$\partial\mathcal C$. By \cite[Remark~5.9]{Kidasurvey}
one can find a $G$-equivariant Borel map
$(\partial\mathcal C)^{(3)}\to\mathcal F(\mathcal C)$.
If \eqref{mcg8:eq:twopoints} fails on a measurable subset
$V\subseteq Z_F$ of positive measure, then
$(\lambda_x^F)^{\otimes3}((\partial\mathcal C)^{(3)})>0$
for a.e.\ $x\in V$. Restricting and normalizing these product
measures and taking their pushforwards under the preceding
map gives a $\mathcal T_F|_V$-equivariant measurable map
into $\operatorname{Prob}(\mathcal F(\mathcal C))$,
contradicting our first claim.

Finally, for $x\in GZ$ let
\[
 D_x=\bigcup_{\{s\in G\,|\,x\in sZ\}}
             s\operatorname{supp}(\lambda_{s^{-1}x}).
\]
Since $G$ is countable and
$\operatorname{supp}(\lambda_x^F)
=\bigcup_{s\in F}s\operatorname{supp}(\lambda_{s^{-1}x})$,
by \eqref{mcg8:eq:twopoints} we have $1\leq|D_x|\leq2$
for a.e.\ $x\in GZ$. Moreover, $x\mapsto D_x$ is measurable
and, by construction, $D_{gx}=gD_x$ for every $g\in G$
and a.e.\ $x\in GZ$.

Since the action $G\curvearrowright(X,\mu)$ is ergodic and
$\mu(Z)>0$, we have $\mu(GZ)=1$. Thus, integrating the uniform
probability measures on $D_x$ against $\mu$, we obtain a
$G$-invariant probability measure on $\partial\mathcal C$.
However, by north--south dynamics, any probability measure
invariant under a pseudo-Anosov element is supported on its
two fixed points. Since $G$ contains two pseudo-Anosov elements
with disjoint fixed-point sets, we obtain a contradiction.

For the last assertion, notice that $B\rtimes\Lambda$ is
amenable. Thus, by \cite[Proposition~4.3]{Ioana}, one can
find an amenable von Neumann algebra $A\subseteq P\subseteq M$
such that $B\prec_M P$. The conclusion follows from the
first assertion.
\end{proof}

\subsection{Proof of Theorem~\ref{mcg8:main}}

We begin by verifying condition \textup{(b)} of
Corollary~\ref{cor:cartan6-criterion}.

\begin{lemma}\label{mcg8:mystery}
Suppose that $\vN(J)\prec_M P_c$ for some nonamenable
subgroup $J\leqslant K$ and some $c\in\mathcal C$.
Then $A\sim_u B$.

In particular, if $K$ contains two commuting nonamenable
subgroups, then $A\sim_u B$.
\end{lemma}

\begin{proof}
Since $J$ is nonamenable, by Lemma~\ref{cartan6:lem:group}
we have $\vN(J)\nprec_M A$. Moreover, since the unitaries
$v_j$, $j\in J$, normalize $B$, applying
Proposition~\ref{mcg8:transfer} we obtain
$B\prec_M P_d$ for some $d\in\mathcal C$.
As $B$ is regular in $M$, by \eqref{mcg8:reg} we have
$B\prec_M A$. Thus, by \cite[Theorem~A.1]{PopaBetti},
we get $A\sim_u B$.

For the second assertion, let $J_1,J_2\leqslant K$ be two
commuting nonamenable subgroups. Since
$\vN(J_2)\subseteq\vN(J_1)'\cap M$, it follows that
$\vN(J_1)'\cap M$ is nonamenable. Thus, applying
Theorem~\ref{thm:mcg-relative-five} to the diffuse von
Neumann subalgebra $\vN(J_1)\subseteq M$, we obtain
$\vN(J_1)\prec_M P_c$ for some $c\in\mathcal C$.
The conclusion follows from the first assertion.
\end{proof}

\noindent Combining Proposition~\ref{mcg8:amen} and
Lemma~\ref{mcg8:mystery} with
Corollary~\ref{cor:cartan6-criterion}, we conclude that
\begin{equation}\label{mcg8:eq:coefficient}
 \Delta(A)\prec_N D_\ell
 \quad\text{or}\quad
 \Delta(A)\prec_N D_r
 \quad\Longrightarrow\quad A\sim_u B.
\end{equation}

\noindent In fact, using the results of the preceding
subsections, we obtain the following stronger conclusion.
For every $c\in\mathcal C$, let
$S_{\ell,c}=P_c\bar\otimes M$ and
$S_{r,c}=M\bar\otimes P_c$. Notice that for every
$i\in\{\ell,r\}$ we can identify $N=D_i\rtimes G$,
where $G$ acts trivially on the $M$-coordinate.
Under this identification, $S_{i,c}=D_i\rtimes\Sigma_c$.

\begin{corollary}\label{mcg8:star}
Suppose that $\Delta(A)\prec_N S_{i,c}$ for some
$i\in\{\ell,r\}$ and $c\in\mathcal C$.
Then $A\sim_u B$.
\end{corollary}

\begin{proof}
In view of \eqref{mcg8:eq:coefficient}, we may assume that
$\Delta(A)\nprec_N D_i$. Thus, applying
Proposition~\ref{mcg8:upgrade} to the inclusion
$\Delta(A)\subseteq N=D_i\rtimes G$, we obtain
$\mathcal N_N(\Delta(A))''\prec_N S_{i,d}$ for some
$d\in\mathcal C$. Since $A$ is regular in $M$, we have
$\Delta(M)\subseteq\mathcal N_N(\Delta(A))''$ and therefore
$\Delta(M)\prec_N S_{i,d}$.

Suppose first that $i=\ell$. Since $\Delta(B)=B\otimes1$,
we have $B\otimes1\prec_N P_d\bar\otimes M$, which implies
that $B\prec_M P_d$. Thus, by \eqref{mcg8:reg} and
\cite[Theorem~A.1]{PopaBetti}, we get $A\sim_u B$.

Suppose now that $i=r$. We claim that $\vN(K)\prec_M P_d$.
Otherwise, by \cite[Theorem~2.1]{Vaes}, one can find a
sequence $(k_n)_n\subseteq K$ such that
$\|E_{P_d}(xv_{k_n}y)\|_2\to0$ for all $x,y\in M$.
Hence, for every $a,b,x,y\in M$, we have
\begin{align*}
 \|E_{M\bar\otimes P_d}
 ((a\otimes x)\Delta(v_{k_n})(b\otimes y))\|_2=
 \|av_{k_n}b\|_2\|E_{P_d}(xv_{k_n}y)\|_2\to0.
\end{align*}
By linearity and $\|\cdot\|_2$-density, it follows that
$\|E_{M\bar\otimes P_d}(X\Delta(v_{k_n})Y)\|_2\to0$
for all $X,Y\in N$, contradicting
$\Delta(M)\prec_N M\bar\otimes P_d$.

Finally, since $G$ is nonamenable, so is $M$ and hence
$K$ is nonamenable as well. The conclusion now follows
from Lemma~\ref{mcg8:mystery} applied to $J=K$.
\end{proof}

\noindent We are now ready to prove the main result of
this section.

\begin{proof}[Proof of Theorem~\ref{mcg8:main}]
Let $J_1,J_2\leqslant G$ be two commuting nonamenable
subgroups and let $Q=\Delta(\vN(J_1))$.
Since $J_2\leqslant C_G(J_1)$, by
Lemma~\ref{cartan6:lem:legs} one can find
$i\in\{\ell,r\}$ and $c\in\mathcal C$ such that
$Q\prec_N S_{i,c}$ and $Q\nprec_N D_i$.

Moreover, the unitaries $\Delta(u_j)$, $j\in J_1$,
generate $Q$ and normalize $\Delta(A)$. Thus, applying
Proposition~\ref{mcg8:transfer} in $N=D_i\rtimes G$,
we obtain $\Delta(A)\prec_N S_{i,d}$ for some
$d\in\mathcal C$. The conclusion follows from
Corollary~\ref{mcg8:star}.
\end{proof}

\subsection{$W^*$-superrigidity of actions of mapping class
groups, Torelli groups and Johnson kernels}

In this last subsection we combine Theorem~\ref{mcg8:main}
with the orbit equivalence rigidity results obtained in
\cite{KidaOE,CKactions} to derive several $W^*$-superrigidity
results for actions of mapping class groups and some of their
normal subgroups.

Recall that the \emph{Torelli group} $\mathcal I(S_g)$ is the
kernel of the canonical homomorphism
$\operatorname{Mod}(S_g)\to\operatorname{Sp}(2g,\mathbb Z)$
induced by the action on $H_1(S_g,\mathbb Z)$, while the
\emph{Johnson kernel} $\mathcal K(S_g)$ is the subgroup
generated by all Dehn twists about separating simple closed
curves on $S_g$. In particular, we have
$\mathcal K(S_g)\leqslant\mathcal I(S_g)
\leqslant\operatorname{Mod}(S_g)$.

We begin by verifying that these groups satisfy the hypotheses
of Theorem~\ref{mcg8:main}.

\begin{lemma}\label{mcg8:lem:subsurfaces}
Let $g\geq3$ and let $G\leqslant\operatorname{Mod}(S_g)$
be a subgroup such that
$[\mathcal K(S_g):G\cap\mathcal K(S_g)]<\infty$.
Then $G$ acts nonelementarily on $\mathcal C(S_g)$ and
contains two commuting nonabelian free subgroups.

In particular, the conclusion holds for every finite-index
subgroup of $\operatorname{Mod}(S_g)$ and every subgroup
$\mathcal K(S_g)\leqslant G\leqslant\operatorname{Mod}(S_g)$.
\end{lemma}

\begin{proof}
We first show that $\mathcal K(S_g)$ contains two commuting
nonabelian free subgroups. To this end, decompose
$S_g=Q_1\cup Q_2$, where $Q_1$ and $Q_2$ are connected
subsurfaces of genera $1$ and $g-2$, respectively, each
having two boundary components, and
$Q_1\cap Q_2=\partial Q_1=\partial Q_2$.

For every $i\in\{1,2\}$ choose a simple closed curve
$a_i\subseteq\operatorname{int}(Q_i)$ bounding a one-holed
torus in $Q_i$ and a simple closed curve
$c_i\subseteq\operatorname{int}(Q_i)$ such that
$\iota(a_i,c_i)=2$, where $\iota$ denotes the geometric
intersection number. Such a curve $c_i$ can be obtained by
joining two essential arcs with endpoints on $a_i$, one in
each component of $Q_i\setminus a_i$. Notice that this
construction also applies when $g=3$.

Denote by $T_c$ the Dehn twist about a simple closed curve
$c$ and let $b_i=T_{c_i}(a_i)$. Since $a_i$ is separating
in $S_g$, so is $b_i$. Moreover, by
\cite[Proposition~3.2]{FM}, we have
$\iota(a_i,b_i)=\iota(a_i,c_i)^2=4$.
Thus, by \cite[Theorem~3.14]{FM}, we obtain
\[
 J_i=\langle T_{a_i},T_{b_i}\rangle
 \cong\mathbb F_2,\qquad i=1,2.
\]
Clearly, $J_1,J_2\leqslant\mathcal K(S_g)$ and, since their
elements are supported on subsurfaces with disjoint interiors,
we have $[J_1,J_2]=\{e\}$.

On the other hand, since $\mathcal K(S_g)$ is an infinite
normal subgroup of $\operatorname{Mod}(S_g)$ and the latter
acts acylindrically and nonelementarily on $\mathcal C(S_g)$,
by \cite[Lemma~7.1]{Osin} it follows that $\mathcal K(S_g)$
acts nonelementarily on $\mathcal C(S_g)$.

Finally, since $G\cap\mathcal K(S_g)$ has finite index in
$\mathcal K(S_g)$, it contains powers of two independent
pseudo-Anosov elements. Also, $G\cap J_i$ has finite index
in $J_i$ for every $i\in\{1,2\}$. Thus $G$ acts
nonelementarily on $\mathcal C(S_g)$ and contains the two
commuting nonabelian free subgroups $G\cap J_1$ and
$G\cap J_2$.
\end{proof}

\noindent Notice that the assumption on the existence of two
commuting nonamenable subgroups in Theorem~\ref{mcg8:main}
is not automatic even for infinite normal subgroups of
$\operatorname{Mod}(S_g)$. Indeed, by
\cite[Theorem~2.31]{DGOrot}, the normal closure of a
sufficiently large power of any pseudo-Anosov element is
a free group.

Before stating our last result, we recall some terminology
from \cite[Definition~6.3]{CKactions}.

Two free ergodic p.m.p.\ actions $G\curvearrowright(X,\mu)$
and $K\curvearrowright(Y,\eta)$ are called \emph{conjugate}
if one can find a group isomorphism $\delta:G\to K$ and a
probability space isomorphism $\phi:X\to Y$ such that
$\phi(gx)=\delta(g)\phi(x)$ for every $g\in G$ and a.e.\
$x\in X$.

The two actions are called \emph{stably conjugate} if one
can find finite-index subgroups $G_0\leqslant G$ and
$K_0\leqslant K$ and finite normal subgroups
$N\lhd G_0$ and $L\lhd K_0$ such that the following
conditions hold.
\begin{enumerate}[label=\textup{(\roman*)}]
\item The actions $G\curvearrowright X$ and
$K\curvearrowright Y$ are induced from p.m.p.\ actions
$G_0\curvearrowright X_0$ and $K_0\curvearrowright Y_0$,
respectively.
\item The quotient actions $G_0/N\curvearrowright X_0/N$
and $K_0/L\curvearrowright Y_0/L$ are conjugate.
\end{enumerate}

A free ergodic p.m.p.\ action $G\curvearrowright(X,\mu)$
is called \emph{(stably) $W^*$-superrigid} if whenever
$K\curvearrowright(Y,\eta)$ is a free ergodic p.m.p.\
action of a countable group $K$ satisfying
$L^\infty(X)\rtimes G\cong L^\infty(Y)\rtimes K$,
the two actions are (stably) conjugate.

Finally, an action $G\curvearrowright(X,\mu)$ is called
\emph{aperiodic} if its restriction to every finite-index
subgroup of $G$ is ergodic.

\medskip

\noindent The following result settles the closed-surface,
single-group cases of the conjectures formulated after
\cite[Corollary~4.4]{CIK} and
\cite[Corollary~7.3]{CKactions}.

\begin{corollary}\label{mcg8:cor:superrigidity}
Let $S_g$ be a closed orientable surface of genus $g\geq3$
and let $G$ be one of the following groups.
\begin{enumerate}[label=\textup{(\alph*)}]
\item The mapping class group $\operatorname{Mod}(S_g)$
or any of its finite-index subgroups.
\item The Torelli group $\mathcal I(S_g)$.
\item The Johnson kernel $\mathcal K(S_g)$.
\end{enumerate}
Then the following assertions hold.
\begin{enumerate}[label=\textup{(\roman*)}]
\item Every free ergodic p.m.p.\ action
$G\curvearrowright(X,\mu)$ is stably $W^*$-superrigid.
\item Every free aperiodic p.m.p.\ action
$G\curvearrowright(X,\mu)$ is $W^*$-superrigid.
\end{enumerate}

Moreover, if $G=\operatorname{Mod}(S_g)$, then any two
free ergodic p.m.p.\ actions $G\curvearrowright(X,\mu)$
and $G\curvearrowright(Y,\eta)$ satisfy
\[
 L^\infty(X)\rtimes G\cong L^\infty(Y)\rtimes G
 \quad\Longleftrightarrow\quad
 G\curvearrowright X\text{ and }G\curvearrowright Y
 \text{ are conjugate}.
\]
The same conclusion holds for every
$G\leqslant\operatorname{Mod}(S_g)$ which is a finite-index
normal subgroup of the extended mapping class group
$\operatorname{Mod}^{\pm}(S_g)$.
\end{corollary}

\begin{proof}
Let $G\curvearrowright(X,\mu)$ be a free ergodic p.m.p.\
action and let $K\curvearrowright(Y,\eta)$ be a free
ergodic p.m.p.\ action of a countable group $K$ such that
one can find a $\ast$-isomorphism
$\theta:L^\infty(X)\rtimes G\to L^\infty(Y)\rtimes K$.

By Lemma~\ref{mcg8:lem:subsurfaces} and
Theorem~\ref{mcg8:main}, one can find a unitary
$u\in L^\infty(Y)\rtimes K$ such that
$(\Ad(u)\circ\theta)(L^\infty(X))=L^\infty(Y)$.
Thus, by Singer's theorem \cite{Singer55}, the actions
$G\curvearrowright X$ and $K\curvearrowright Y$ are orbit
equivalent.

Suppose first that $G$ is a finite-index subgroup of
$\operatorname{Mod}(S_g)$. Since
$[\operatorname{Mod}^{\pm}(S_g):\operatorname{Mod}(S_g)]=2$,
by \cite[Theorem~1.1]{KidaOE} the two actions are stably
conjugate. If in addition the action $G\curvearrowright X$
is aperiodic, then by \cite[Theorem~1.2(ii)]{KidaOE}
the two actions are conjugate.

When $G=\mathcal I(S_g)$ or $G=\mathcal K(S_g)$, both
assertions follow from \cite[Theorems~6.1 and~6.4]{CKactions}.

Finally, if $G=K$ is a finite-index normal subgroup of
$\operatorname{Mod}^{\pm}(S_g)$, then
\cite[Theorem~1.4]{KidaOE} implies that the two actions
are conjugate. In particular, this applies to
$G=\operatorname{Mod}(S_g)$. Conversely, conjugate actions
give rise to isomorphic crossed products.
\end{proof}

\begin{remark}
The aperiodicity assumption in
Corollary~\ref{mcg8:cor:superrigidity}\textup{(ii)} cannot
be omitted in general, even for $G=\operatorname{Mod}(S_g)$.

Indeed, let $G_0\leqslant G$ be a proper finite-index
subgroup, let $d=[G:G_0]$ and consider a free ergodic
p.m.p.\ action $G_0\curvearrowright(Z,\nu)$. Let
$G\curvearrowright(X,\mu)$ be the induced action and
consider the product action
$G_0\times\mathbb Z/d\mathbb Z\curvearrowright
Z\times\mathbb Z/d\mathbb Z$, where the second factor
acts on itself by left translations.

Choosing a set of representatives for the left cosets of
$G_0$ in $G$, we see that both actions give rise to the
product of the orbit equivalence relation of
$G_0\curvearrowright Z$ with the full equivalence relation
on $d$ points. Thus the two actions are orbit equivalent
and hence their crossed products are isomorphic.

However, $G$ has no nontrivial finite normal subgroups
by the remark following \cite[Theorem~1.1]{KidaOE},
whereas $G_0\times\mathbb Z/d\mathbb Z$ has a nontrivial
finite central subgroup. Consequently, the two groups
are not isomorphic and hence the actions are not conjugate.
\end{remark}

\end{document}